\documentclass[11pt]{amsart}
\usepackage[T1]{fontenc}
\usepackage{lmodern}
\usepackage{microtype,needspace}
\usepackage{amssymb,mathtools}
\usepackage[margin=1.15in]{geometry}
\usepackage{enumitem}
\usepackage{xcolor}
\usepackage{tikz-cd}
\usepackage[colorlinks=true,linkcolor=blue!45!black,citecolor=teal!65!black,urlcolor=blue!45!black]{hyperref}
\usepackage{comment}

\newtheorem{theorem}{Theorem}[section]
\newtheorem{lemma}[theorem]{Lemma}
\newtheorem{proposition}[theorem]{Proposition}
\newtheorem{corollary}[theorem]{Corollary}
\theoremstyle{definition}
\newtheorem{definition}[theorem]{Definition}
\newtheorem{example}[theorem]{Example}
\newtheorem{remark}[theorem]{Remark}
\theoremstyle{plain}
\newtheorem{mainthm}{Theorem}

\newtheorem{maincor}[mainthm]{Corollary}

\numberwithin{equation}{section}

\newcommand{\N}{\mathbb{N}}
\newcommand{\Z}{\mathbb{Z}}
\newcommand{\Q}{\mathbb{Q}}
\newcommand{\R}{\mathbb{R}}
\newcommand{\SSE}{\sim_{\mathrm{SSE}}}
\newcommand{\SE}{\sim_{\mathrm{SE}}}
\newcommand{\T}{\mathsf{T}}
\DeclareMathOperator{\SL}{SL}
\DeclareMathOperator{\GL}{GL}
\DeclareMathOperator{\El}{E}
\DeclareMathOperator{\tr}{tr}

\DeclareMathOperator{\Aut}{Aut}
\DeclareMathOperator{\diag}{diag}
\DeclareMathOperator{\Sym}{\mathrm{Sym}}

\newcommand{\runningtitle}[1]{\markboth{\textsc{#1}}{\textsc{#1}}}

\title[Conjugacy of mixing subshifts]{Conjugacy for mixing subshifts of finite type is decidable}
        \author[B. Bilich]{Boris Bilich}
        \address[B. Bilich]{Department of Mathematics, University of Haifa, Haifa, Israel, and Department of Mathematics, University of G\"ottingen, G\"ottingen, Germany.}
        \email{bilichboris1999@gmail.com}

        \author[K.A. Brix]{Kevin Aguyar Brix}
    \address[K.A. Brix]{Department of Mathematics and Computer Science, University of Southern Denmark, 5230 Odense, Denmark}
    \email{kabrix.math@fastmail.com}
\author[C. Bruce]{Chris Bruce}
\address[C. Bruce]{School of Mathematics, Statistics and Physics, Herschel Building, Newcastle University, Newcastle upon Tyne, NE1 7RU, UK}
\email{chris.bruce@newcastle.ac.uk}     
        \author[A. Dor-On]{Adam Dor-On}
        \address[A. Dor-On]{Department of Mathematics, University of Haifa, Mount Carmel, Haifa 3103301, Israel.}
        \email{adoron.math@gmail.com}

\thanks{K.A. Brix was partially supported by Carlsberg Foundation grant CF23–1328, C. Bruce was partially supported by the Engineering and Physical Sciences Research Council grant no. UKRI3684,
and A. Dor-On was partially supported by an ISF grant no. 2499/25, an NSF / BSF grant no. 2452324 / 2024734 (respectively), and a DFG Middle-Eastern collaboration project no. 529300231.}

        
\date{}

\allowdisplaybreaks[1]
\begin{document}
\begin{abstract}
Given two primitive nonnegative integer matrices $A$ and $B$, we show that an isomorphism of their dimension triples is induced by a conjugacy of the associated two-sided subshifts of finite type if and only if its sign-gyration numbers can be realized simultaneously by an equivariant matching of the short periodic orbits. As a consequence, we obtain a decision procedure for conjugacy of mixing subshifts of finite type, and parametrize the strong shift equivalence classes within each shift equivalence class by a computable finite abelian group. Finally, we show that Williams' conjecture holds for all pairs of primitive matrices if either one is of size at most $2$, or if both are of size at most $3$, and show this is sharp by exhibiting a primitive $4\times4$ matrix which is shift equivalent, but not strong shift equivalent, to its transpose.
\end{abstract}

\maketitle
\enlargethispage{4pt}

\section{Introduction}
\runningtitle{Introduction}

In 1967, Smale asked for a classification, up to topological
conjugacy, of the dynamics on the basic sets of an Axiom~A
diffeomorphism \cite[Problem~9.1]{Sm}. Bowen's Markov partitions
\cite{Bo} code these dynamics by shifts of finite type (SFTs), and
Williams formulated the classification of SFTs as a problem about
nonnegative integer matrices \cite{Wi71,Wi}.  The decidability problem of conjugacy for SFTs has since become a central problem in symbolic dynamics \cite[Problems~3.2 and~19.1(1)]{B} with connections to hyperbolic dynamics, coding and information theory, and operator algebras, among others.  In this paper, we give a decision procedure for mixing SFTs  (Theorem~\ref{thm:primitive}). It relies on a criterion for a given isomorphism of dimension triples to be induced by a conjugacy (Theorem~\ref{thm:mixing}). 

Let $A$ be a square matrix over $\N=\{0,1,2,\ldots\}$, and let $G_A$
be the directed graph with $A_{ij}$ distinct edges from $i$ to $j$.
We denote by $X_A$ the space of bi-infinite paths in $G_A$, equipped
with the shift map $(\sigma_A x)_i=x_{i+1}$. Up to conjugacy, every
two-sided SFT arises in this way \cite[\S2.3]{LM}, and the nonempty
mixing SFTs are precisely those presented by \emph{primitive}
matrices, that is, matrices that admit a power such that every entry is strictly positive \cite[\S4.5]{LM}. 
A conjugacy between $X_A$ and $X_B$ is a homeomorphism
$\varphi\colon X_A\to X_B$ with $\varphi\circ \sigma_A=\sigma_B\circ \varphi$. By the
Curtis--Hedlund--Lyndon theorem \cite[Theorem~3.4]{Hed},
\cite[Theorem~6.2.9]{LM}, both $\varphi$ and $\varphi^{-1}$ are given by local rules on finite windows, so if we know that a conjugacy exists, we can find one by enumerating all local rules on all finite windows. The difficulty is to know when to stop looking.

Two square matrices over $\N$ are \emph{elementary strong shift
equivalent} if they are of the form $UV$ and $VU$ for rectangular
matrices $U,V$ over $\N$. We say that $A$ and $B$ are \emph{strong
shift equivalent} (SSE), and write $A\SSE B$, if they are joined by a finite chain of elementary strong shift equivalences. Williams proved that $X_A$ and $X_B$ are conjugate if and only if $A\SSE B$
\cite[Theorem~A, p.~126, and Errata, p.~381]{Wi},  \cite[Theorem~7.2.7]{LM}, but this bounds neither the length of a
chain nor the sizes of the intermediate matrices. He also introduced the weaker relation of \emph{shift equivalence} (SE) \cite{Wi70,Wi}. We write $A\SE B$ if there exist rectangular matrices $R,S$ over $\N$ and an integer $\ell\ge1$, called the \emph{lag}, such that 
\begin{equation}\label{eq:se-intro}
 AR=RB,\qquad BS=SA,\qquad RS=A^\ell,\qquad SR=B^\ell.
\end{equation}
Kim and Roush showed that shift equivalence is decidable \cite{KR79}, \cite[Theorem~10.7]{KR88}, answering a question of Williams \cite[p.~441]{Wi71}. By Krieger's theorem \cite[Theorem~4.2]{K}, \cite[Theorem~7.5.8]{LM}, we have $A\SE B$ if and only if there is an isomorphism $D_A\to D_B$ of dimension triples, or \emph{dimension isomorphism} for short. The dimension triple $D_A$ consists of an ordered abelian group, which keeps track of the possible continuations of a past, together with the action of the shift (see Section~\ref{sec:prelim}).

Williams had claimed that shift equivalence implies strong shift
equivalence \cite[Theorem~F, p.~126]{Wi}. After Parry found an error
in the proof \cite[Errata, p.~380]{Wi}, the claim became known as the Williams conjecture, and a proof would have settled the conjugacy problem. Kim and Roush disproved it, first for reducible SFTs \cite[Theorem, pp.~213--214]{KRred} and later for mixing SFTs
\cite{KR97}, \cite[Section~7, pp.~553--555]{KR99}. Wagoner developed
the underlying strategy independently and detected such counterexamples by an invariant in $K_2(\Z[t]/(t^2))$
\cite[p.~121 and Section~2]{Wa00}. This left the conjugacy problem
open, even for matrices of size two and for primitive matrices with a single nonzero eigenvalue \cite[p.~19]{Bo13}. In particular, it was not known for any $n\ge2$ whether every matrix shift equivalent to the one-by-one matrix $[n]$ is strong shift equivalent to it
\cite[Section~4.2.10, p.~281]{BS}. We refer to \cite{B,Bo13,Br,BS,KRW99,Wa99} for surveys.

Several related problems are decidable, namely conjugacy of one-sided SFTs \cite[Corollary~H, p.~126]{Wi}, shift equivalence of sofic shifts \cite[Theorem~5]{KR90}, isomorphism of simple stationary dimension groups \cite{BJKR}, and flow equivalence of SFTs (see \cite{Fr} for the irreducible case and \cite[Corollary~2.4]{BSt} for the general case). In contrast, conjugacy of SFTs is undecidable in dimension at least two \cite{JV}. Over a ring $R$, the strong shift equivalence classes within a shift equivalence class are classified by a quotient of $NK_1(R)$ \cite[Theorem~6.5]{BSK}. For strictly positive rational matrices, Boyle conjectured that shift equivalence over the nonnegative rationals implies strong shift equivalence \cite[Conjecture~5.1]{B}.

A conjugacy $X_A\to X_B$ induces a dimension isomorphism
$D_A\to D_B$. We ask whether a \emph{given} dimension isomorphism
$h\colon D_A\to D_B$ is induced by a conjugacy, in which case we say
that $h$ is \emph{realized}. The known restrictions concern the way in which a conjugacy matches the periodic orbits and rotates along them. For automorphisms, this was studied by Boyle and Krieger
\cite[pp.~125--127]{BK} and by Kim and Roush \cite[p.~3]{KR91a}. For
each $j\ge2$, Kim, Roush, and Wagoner \cite[pp.~193--194]{KRW} combined the signs of the induced permutations with the rotations into a \emph{sign-gyration number} in $\Z/j$, which depends only on the induced dimension automorphism. Kim and Roush
\cite[Lemma~6.1 and Factorization Theorem~6.2]{KR99} extended this to conjugacies between different shifts. By Wagoner's description of
strong shift equivalence over $\Z$ \cite{Wa90}, \cite[Theorem~1.13(C)]{Wa00}, we obtain a number $s_j(h)\in\Z/j$ for
every dimension isomorphism $h$, realized or not, once we have ordered the orbits of each length and fixed an origin on each orbit. For instance, if a conjugacy inducing $h$ matches the fixed points by a permutation $\pi$, then
\[
             s_2(h)=\sum_C q_C+\operatorname{parity}(\pi)\pmod 2 ,
\]
where $q_C$ is $0$ or $1$ according to whether or not the origin of
the two-cycle $C$ is sent to that of its image. If there are neither
fixed points nor two-cycles, the right-hand side is zero, so $h$
cannot be realized when $s_2(h)=1$. In the counterexample to the Williams conjecture of \cite[Section~7]{KR99}, this is the case for every $h$.

More generally, sign-gyration numbers are defined for every
shift-equivariant bijection between the periodic points of $X_A$ and
$X_B$. Rotating the image of an orbit of least period $j\ge2$ by one
step changes the $j$th number by one and leaves the others unchanged. Interchanging the images of two orbits of least period $d$ changes the $2^ad$-th number by $2^{a-1}d$ for each $a\ge1$. A nontrivial mixing SFT admits orbits of every sufficiently high least period, so only finitely many least periods cannot occur. Let $N(A)$ be the largest missing least period $j\ge2$, or $1$ if none is missing. We let $F(A)$ be the quotient of $\bigoplus_{j=2}^{N(A)}\Z/j$ by a particular subgroup generated by rotations and interchanges, and we let $\Omega(h)\in F(A)$ be the class of
$(s_j(h))_{2\le j\le N(A)}$ in this quotient (Sections~\ref{sec:obstruction} and~\ref{sec:edge-invariant}) for a dimension isomorphism $h$. The group $F(A)$ is finite and depends only on the numbers of periodic orbits, so $F(A)=F(B)$ if $A\SE B$. The condition $\Omega(h)=0$ means that some shift-equivariant bijection between the points of least period at most $N(A)$ has $j$th number equal to $s_j(h)$ simultaneously for all $2\le j\le N(A)$. For the one-point shift, we set $F([1])=0$ and $\Omega(\mathrm{id})=0$. By a \emph{polynomial multiplier} for $h$, we mean a matrix over $\Z[t]$ that describes $h$ on generators (Lemma~\ref{lem:maps}).

\begin{mainthm}\label{thm:mixing}
Let $A,B$ be primitive. For an isomorphism $h\colon D_A\to D_B$
of dimension triples, the following are equivalent.
\begin{enumerate}[label=\normalfont(\roman*)]
\item Some conjugacy $X_A\to X_B$ induces $h$.
\item The map $h$ is induced by a strong shift equivalence.
\item $\Omega(h)=0$.
\end{enumerate}
The class is computable from a polynomial multiplier for $h$.
For a further isomorphism $h'\colon D_B\to D_C$ with $C$ primitive we have $\Omega(h'\circ h) =\Omega(h')+\Omega(h)$ in $F(A)=F(B)=F(C)$.
\end{mainthm}

Thus, for mixing SFTs, the sign-gyration numbers give the only
obstruction to a dimension isomorphism being induced by a conjugacy. The Inert Action Theorem of Kim, Roush, and Wagoner
\cite[Part~I, p.~568]{KRW2} is the analogous statement for extending a shift-equivariant permutation of the points of small period to an automorphism that acts trivially on $D_A$.

Let $\Aut^+(D_A,t)$ denote the group of automorphisms of the dimension triple $D_A$. For $A=B$, the theorem identifies the image of the dimension representation $\Aut(\sigma_A)\to\Aut^+(D_A,t)$ with the kernel of $\Omega$, answering a question of Boyle
\cite[Problem~4.1]{B}, \cite[Problem~4.8.19]{BS}. Boyle, Lind, and
Rudolph realized each dimension automorphism on every sufficiently
high power of the shift \cite[Proposition~6.3]{BLR} (see also
\cite[Theorem~3.12]{HKS}) and asked whether the dimension
representation is always onto \cite[Question~6.1]{BLR}. Kim, Roush,
and Wagoner gave a counterexample \cite[Example~(4.1)]{KRW}. Since
$F(A)$ is finite, the image always has finite index, which answers a
question of Wagoner \cite[Section~9, Number~5, p.~292]{Wa99}. It need not be finitely generated, since $\Aut^+(D_A,t)$ need not be
\cite[Example~6.9]{BLR}. This answers the second question in
\cite[Problem~4.8.30]{BS}.

To decide whether $A\SSE B$, we may assume that $A\SE B$ and fix a
dimension isomorphism $h_0\colon D_A\to D_B$. Every other one is of
the form $u\circ h_0$ for a unique $u\in\Aut^+(D_B,t)$. Putting
\[
 H(B)=\{\Omega(u):u\in\Aut^+(D_B,t)\},
\]
we obtain from Theorem~\ref{thm:mixing} that
\begin{equation}\label{eq:intro-coset}
              A\SSE B
   \quad\Longleftrightarrow\quad
              \Omega(h_0)\in H(B).
\end{equation}
See also the relative sign-gyration coset of Kim and Roush \cite[p.~553]{KR99} and Wagoner's construction \cite[Equation~(1.17), p.~124]{Wa00}. Although $F(B)$ is finite, we
cannot compute $H(B)$ simply by enumerating automorphisms, since we
would not know when all of $H(B)$ has been found. In Subsection~\ref{sec:primitive-decision}, we use algorithms of Grunewald and Segal \cite[Algorithm~B]{GS}, Bley, Hofmann and Johnston \cite{BHJ} and Sch\"onnenbeck \cite{Sch} to find finitely many dimension automorphisms whose images under $\Omega$ generate $H(B)$.

\begin{mainthm}\label{thm:primitive}
For a primitive matrix $B$ over $\N$, one can compute $F(B)$ and
$H(B)$. Given primitive matrices $A,B$ over $\N$, one can decide
whether $A\SSE B$ and produce a chain of elementary strong shift
equivalences in the affirmative case. Equivalently, conjugacy of
mixing two-sided shifts of finite type is decidable.
\end{mainthm}

The conjugacy problem for irreducible SFTs reduces easily to the mixing case \cite[p.~73]{B}. For reducible SFTs, Kim and Roush showed that a shift equivalence is induced by a conjugacy if and only if this holds on each irreducible component \cite[Theorem~3.14]{KR92a}, so one is again led to the question for a given isomorphism.

We can also determine exactly how many conjugacy classes
are contained in a given shift equivalence class of mixing
SFTs. In fact, we obtain a parametrization of these classes
by a finite abelian group. This answers, for primitive
representatives, a question asked by Dennis Sullivan in the
1970s and later by Doug Lind. As recorded by Wagoner
\cite[Section~9, Number~1, p.~292]{Wa99}, they asked whether
the strong shift equivalence class over $\Z$ of a primitive
matrix contains only finitely many strong shift equivalence
classes over $\N$. Recall that for primitive matrices,
strong shift equivalence over $\Z$ is equivalent to shift
equivalence over $\N$ \cite[p.~276]{Wa99},
\cite[p.~547]{KR99}.

\begin{maincor}\label{cor:class-bijection}
Let $A$ be a primitive matrix over $\N$, and denote by
$\mathcal S(A)$ the set of strong shift equivalence classes
of primitive matrices shift equivalent to $A$. For each
such matrix $B$, choose a dimension isomorphism
$h_B\colon D_B\to D_A$. Then the map $\Theta_A\colon\mathcal S(A)\longrightarrow F(A)/H(A)$ given by $[B]\longmapsto\Omega(h_B)+H(A)$, is a well-defined \emph{bijection} taking $[A]$ to zero.
\end{maincor}

It follows from Corollary~\ref{cor:class-bijection} that
every primitive matrix shift equivalent to $A$ is strong
shift equivalent to $A$ precisely when $H(A)=F(A)$.
What if we also require that every prescribed dimension
isomorphism be realized? Taking $B=A$, we see from
Theorem~\ref{thm:mixing} that we must additionally have
$H(A)=0$. Thus, we are led to ask when $F(A)$ itself
vanishes. It turns out that this can be characterized
entirely in terms of the periodic orbits of $X_A$.

\begin{maincor}\label{cor:all-periods}
Let $A\ne[1]$ be primitive. The following are equivalent.
\begin{enumerate}[label=\normalfont(\roman*)]
\item $F(A)=0$.
\item For every primitive matrix $B$, every dimension
isomorphism $D_A\to D_B$ is realized.
\item Every least period $j\ge3$ occurs in $X_A$, and
there is a two-cycle or a pair of fixed points.
\end{enumerate}
In this case, $A\SE B$ implies $A\SSE B$ for every
primitive matrix $B$.
\end{maincor}

With the exception of the one-point shift, every mixing
SFT presented by a graph with at most two vertices admits
periodic points of every least period. We therefore obtain
the following consequence of Corollary~\ref{cor:all-periods}.

\begin{maincor}\label{cor:size-two}
Let $A$ and $B$ be primitive matrices, at least one of size at most two. Then every dimension isomorphism $D_A\to D_B$ is realized. In particular, $A\SE B$ implies
$A\SSE B$.
\end{maincor}

For primitive $2\times2$ matrices, sufficient conditions for
strong shift equivalence were previously given by Cuntz and
Krieger \cite{CK80}, Baker \cite{Ba,Ba87}, Williams
\cite{Wi92}, and Choe and Shin \cite{CS} (see also
\cite[p.~281]{BS} and \cite[Theorem~1]{J}).
Corollary~\ref{cor:size-two} answers both questions in
\cite[Problems~2 and~3]{J}, including the one concerning
Baker's matrices \cite{Ba}. More recently, Jeandel obtained
explicit chains of elementary strong shift equivalences for
several of Baker's pairs \cite[Theorem~2]{J}. In
Example~\ref{ex:baker-mark} we use Baker's matrices to
illustrate one of the main difficulties in the proof of
Theorem~\ref{thm:mixing}.

Applying Corollary~\ref{cor:size-two} to the one-by-one
matrix $[n]$ presenting the full shift on $n$ symbols,
we obtain a characterization of the primitive matrices
presenting a full shift in terms of their determinant
polynomials.

\begin{maincor}\label{cor:full-shift}
For every primitive matrix $A$ over $\N$ and every $n\ge1$,
\[
 A\SSE[n]\quad\Longleftrightarrow\quad A\SE[n]
 \quad\Longleftrightarrow\quad\det(I-tA)=1-nt .
\]
\end{maincor}

The first equivalence proves the little shift equivalence
conjecture \cite[Conjecture~3.1]{B},
\cite[Problem~4.9.5]{BS}, since a matrix over $\N$ whose
only nonzero eigenvalue is simple is strong shift equivalent
to a primitive matrix \cite[Remark~4.3.47]{BS}. The second
equivalence goes back to Williams' proof of
\cite[Theorem~B, Section~8, p.~148]{Wi} (see also
\cite[Theorem~7]{Marcus}). Jeandel recently obtained an
explicit chain of elementary strong shift equivalences
between Ashley's $8\times8$ presentation of the full
two-shift and $[2]$ \cite[Theorem~5]{J}.

It is natural to ask how far we can extend
Corollary~\ref{cor:size-two}. Already for primitive
$3\times3$ matrices the group $F(A)$ need not vanish.
Nevertheless, when both matrices are $3\times 3$ conjugacy can
be obtained directly by matching first returns.

\begin{mainthm}\label{thm:three-by-three}
Let $A$ and $B$ be primitive $3\times3$ matrices.
If $A\SE B$, then $A\SSE B$.
\end{mainthm}

In their work on the graded classification of Leavitt path algebras, Hazrat and Pacheco \cite[Theorem~1.1]{HP} established Williams' conjecture for a class of three-vertex graphs without parallel edges, which they call \emph{small graphs}. In particular, their result applies to all pairs of primitive $3\times3$ matrices with entries in $\{0,1\}$. Their approach consists of computing the graded Grothendieck groups of the associated Leavitt path algebras and exhibiting explicit
sequences of graph moves between graphs with isomorphic invariants. Theorem~\ref{thm:three-by-three} removes the restriction on the number of parallel edges in the primitive case.

One may therefore ask how small a pair of primitive matrices giving a counterexample to Williams' conjecture can be. The original counterexample of Kim and Roush \cite[Section~7]{KR99} consists of two $7\times7$ matrices and relies on the sign-gyration number at period two. By considering instead the gyration number at period three, we obtain in Example~\ref{ex:four-by-four} a pair of $4\times4$ primitive matrices which are shift equivalent over $\N$ with lag eight, but are not strong shift equivalent over $\N$. Together with Corollary~\ref{cor:size-two} and Theorem~\ref{thm:three-by-three}, this shows that four is the smallest $n$ for which Williams' conjecture fails
for a pair of primitive $n\times n$ matrices.

Theorem~\ref{thm:primitive} also gives two algebraic applications. For primitive $A,B$ and any field $k$, graded Morita equivalence of the Leavitt path algebras $L_k(G_A)$ and $L_k(G_B)$ is decidable, since it is equivalent to $A\SSE B$ by Bilich and Dor-On \cite[Theorem~A]{BD}. For nontrivial mixing SFTs, isomorphism and abstract commensurability of the automorphism groups of $\sigma_A$ and $\sigma_B$ are decidable, since each is equivalent to flip conjugacy of $\sigma_A$ and $\sigma_B$,
that is, to $A\SSE B$ or $A\SSE B^{\mathsf T}$, see \cite[Theorem~A]{BB} by Brix and Bruce.

Some of the main results in this paper have recently appeared as AI-generated solutions in a couple of repositories online since December 22nd 2026 (see \cite[equation~(3.2) and Theorem~3.1]{Cl} and \cite[Theorems~1.2 and~18.3]{Wang}). Although we had obtained such a solution to the decidability problem for general SFTs on December 6th 2026, our goal has been to pave the way towards a \emph{human understanding} of these findings by providing accessible proofs for them here.

\subsection*{Overview of the paper}
This paper has twelve sections, including this introduction section, as well as preliminaries in Section~\ref{sec:prelim}. In Sections~\ref{sec:obstruction} and~\ref{sec:edge-invariant}, we
prove that the condition $\Omega(h)=0$ in Theorem~\ref{thm:mixing} is necessary. Conversely, suppose that $\Omega(h)=0$. In
Section~\ref{sec:markers}, we recode the two shifts and use $h$ to
distinguish a vertex in each graph, called the \emph{mark}, so that
the two marks have the same number of first returns of each length.
Matching first returns of equal length need not give a conjugacy,
since their lengths are unbounded and a path may never visit the mark (Example~\ref{ex:labels}). In Section~\ref{sec:separation}, we
therefore recode further, allowing edges that take several units of
time, until the two graphs agree through a prescribed duration $N$.
This adapts the loop removal of Boyle, Buzzi, and G\'omez
\cite[Lemma~5.1 and proof of Lemma~6.1]{BBGloops}. Since $\Omega(h)=0$, we can choose the recodings so that the sign-gyration
numbers of the transported isomorphism $h'$ vanish through period $N$.

Let $P$ and $Q$ be the presentation matrices of the two graphs over
$\Z[t]$, where $t^j$ records an edge of duration $j$. In
Section~\ref{sec:frame}, we adapt a stabilization of Fitting and
Warfield \cite[proof of Theorem~5.9, p.~88]{BSK} to represent $h'$ by invertible matrices $X,Y$ over $\Z[t]$ with $PX=YQ$. Both agree with the identity through degree $N$ and tend to it in a weighted norm as $N$ grows. In order to factor them into elementary matrices
$I\pm t^be_{ij}$ with $b$ large, we need their classes $[X]_N,[Y]_N$ in the relative group $K_1(\Z[t],(t^N))$ to vanish. For $Y$, this holds by construction. In Section~\ref{sec:detect}, we show that the sign-gyration numbers of $h'$ through period $N-1$ are the image of $[X]_N-[Y]_N$ under a homomorphism whose kernel has order $N$. Since the numbers vanish through period $N$, we may also apply this at level $N+1$ and pass to level $N$. It follows that $[X]_N-[Y]_N$ is annihilated by both $N$ and $N+1$, and hence that $[X]_N=0$. The connection with relative $K$-theory goes back to Wagoner \cite[Theorem~5.1]{Wa00}, and the order of the kernel follows from the computation of Geller and Roberts
\cite[Section~7, Theorem~4, p.~272]{RG}.

It remains to implement the two factorizations by graph moves. An
elementary operation may require us to subtract an edge which is
absent from the graph. We then use a path of the same duration through the mark instead, as there are many such paths of every sufficiently large duration. In Sections~\ref{sec:positive}--\ref{sec:mixproof}, we keep all partial products close to the identity, so that there are enough of these paths at every step. For this, we build on the positive elementary moves of Boyle and Wagoner \cite{BW} and the positive matrix paths of Kim, Roush, and Boyle \cite{KR91,BKR}. In Section~\ref{sec:examples}, we prove Theorem~\ref{thm:primitive}
and Corollary~\ref{cor:class-bijection}. To prove surjectivity
of $\Theta_A$, we use the polynomial units of
Lemma~\ref{lem:cal} to change the multiplicities of long edges
in a recoding of $X_A$ while preserving the dimension triple.
In this way we obtain every element of $F(A)$ as the obstruction
of a dimension isomorphism $D_B\to D_A$ with $B$ primitive.
We then prove Corollaries~\ref{cor:all-periods}--\ref{cor:full-shift}
and Theorem~\ref{thm:three-by-three}, and conclude with
Example~\ref{ex:four-by-four}.

\subsection*{AI disclosure} GPT-6.2 Astra from OpenAI was used to discover an initial proof on December 6th 2026. We subsequently employed GPT-6.2 and GPT-6.3 Astra from OpenAI, as well as Claude Opus 5.5 and Opus 5.6 and Claude Fable 5.2 from Anthropic to suggest simplifications and improvements to the proofs, produce several drafts of the paper, and to proofread the final manuscript. The authors subsequently checked and rewrote the arguments to make them more accessible and take full responsibility for the validity of all claims and proofs in the manuscript.

Kevin Aguyar Brix is supported by a ChatGPT for Academic Researchers plan; Chris Bruce is supported by a ChatGPT for Academic Researchers plan and a Claude Team plan for Scientists.

\section{Preliminaries}\label{sec:prelim}
\runningtitle{Preliminaries}

As we are interested in realizing a given isomorphism of
dimension triples, we will need to keep track of the maps
induced by the various changes of presentation. We begin by
describing these maps in terms of paths in the graph and then
pass to presentations over $\Z[t]$. This will allow us to use
the same variable to record the duration of a path and the
action of the shift on the dimension group.

We recall our conventions for edge shifts, paying particular attention to the time at which two paths are concatenated. We take as our alphabet for $X_A$ the set of edges $\mathcal E_A=\{(i,r,j):1\le r\le A_{ij}\}$, where $r$ indexes the edges from $i$ to $j$. By a \emph{word} we mean a finite string of edges for which the terminal vertex of each edge is the initial vertex of the next. For $x\in X_A$ we write $x_{[a,b)}=x_a\cdots x_{b-1}$, so that a code $\varphi$ with memory $u\ge0$ and anticipation $v\ge0$ is given by a local rule $F$ via $(\varphi x)_i=F(x_{[i-u,i+v+1)})$.

We use row vectors so that paths, matrix products and actions on
generators are all read from left to right. We denote by $e_i$
the $i$th coordinate column and let $e_{ij}=e_ie_j^{\mathsf T}$.

We give the alphabet the discrete topology and $X_A$ the
relative product topology. Prescribing a word on a finite
interval gives a clopen set called a \emph{cylinder}. The edge
$x_i$ goes from the vertex at time $i$ to that at time $i+1$,
and $(A^n)_{ij}$ counts paths of length $n$ from $i$ to $j$,
with parallel edges distinguished.

A vertex with no incoming edges is a \emph{source} and one
with no outgoing edges is a \emph{sink}. We say that a graph
is \emph{essential} if it has neither sources nor sinks.
A matrix is \emph{irreducible} if for each $i,j$ there is an
$n\ge1$ such that $(A^n)_{ij}>0$, and is primitive if the same
$n$ works for all $i,j$. Throughout, inequalities between
matrices are understood entrywise.

We would like to see how interchanging the factors of an
elementary strong shift equivalence affects the induced map
on the dimension group.

For $A=UV$ and $B=VU$ we identify the edges of $A$ and $B$
with pairs of consecutive edges $uv$ and $vu$, respectively,
in the bipartite graph with adjacency matrix
$\left(\begin{smallmatrix}0&U\\ V&0\end{smallmatrix}\right)$.
In these coordinates the \emph{bipartite code} $X_A \to X_B$ is
\begin{equation}\label{eq:code}
              (u_i v_i)_{i\in\Z}\longmapsto
                   (v_i u_{i+1})_{i\in\Z}.
\end{equation}
Here $(I,A)$ gives the identity, while $(A,I)$ gives the shift.
More generally, following the code for $(U,V)$ by the one for
$(V,U)$ gives $(u_{i+1}v_{i+1})_{i\in\Z}$. Thus, to obtain the
inverse we must also translate back by one step.

For a square integral matrix $A$ of size $d$ and $n\ge0$ we put
\[
 D_A=\varinjlim(\Z^{1\times d},\,v\mapsto vA),\qquad
 [v,n]=[vA,n+1],\qquad t[v,n]=[v,n+1].
\]
Here $[v,n]$ denotes the class of $v$ at stage $n$, so that
\[
 [v,n]=[w,m]\quad\Longleftrightarrow\quad
 vA^{k-n}=wA^{k-m}\ \text{for some } k\ge\max\{m,n\}.
\]
Since $t^{-1}[v,n]=[vA,n]$, we may regard $D_A$ as a module
over $\Z[t,t^{-1}]$ and write $[v,n]=t^n[v,0]$ even for
negative $n$. For $A\ge0$ the classes having
a nonnegative representative form the cone $D_A^+$ of the
dimension triple $(D_A,D_A^+,t^{-1})$ \cite[\S7.4]{BS}. In the
column notation of Effros \cite[pp.~35--37]{Eff}, we have
$D_A=G(A^{\mathsf T})$ and $t$ is the stationary shift. We call an
isomorphism commuting with $t$ and carrying $D_A^+$ onto $D_B^+$
a \emph{dimension isomorphism}, whereas a
\emph{module isomorphism} commutes with $t$ but need not preserve
the order.

Whenever $AR=RB$, the formula $h_R[v,n]=[vR,n]$ defines a module
map from $D_A$ to $D_B$. If $(R,S)$ is a shift equivalence of lag
$\ell$, then $h_S\circ h_R$ and $h_R\circ h_S$ are given by
multiplication by $A^\ell$ and $B^\ell$, respectively, so that $h_R^{-1}=t^\ell h_S$. In particular, the lag $1$ edge $A=UV\longrightarrow VU=B$ induces $h_U$ in the forward direction and $t h_V$ in the reverse direction.

We will say that $h$ is \emph{realized}, or \emph{induced by an SSE},
if it is induced by a path of such lag $1$ edges with matrices over $\N$, each may be traversed in either direction. Equivalently, we have
\begin{equation}\label{eq:path-action}
                 h=t^q h_P,\qquad P=U_1\cdots U_r,\quad q\ge0,
\end{equation}
for a forward chain from $A$ to $B$. Indeed, interchanging
$U$ and $V$ at each backward step contributes one factor of $t$
per interchange. Conversely, since $(B,I)$ acts by $t^{-1}$,
we may traverse this loop backwards $q$ times to obtain $h$.
Even for the $1 \times 1$ matrix $[2]$ the distinction matters, as $t$ acts by multiplication by $1/2$ on $\Z[1/2]$.

Suppose that the graph of $A$ is essential. A \emph{ray}
consists of all continuations of a fixed past $(x_k)_{k<n}$
ending at a vertex $i$ at time $n$. Its class is
$[e_i^{\mathsf T},n]$, so that partitioning by the next edge
gives the direct limit relation. Under a conjugacy the image
of a ray is a finite disjoint union of rays, and the induced
map sends its class to the sum of their classes. We use the
following formulation of this result (see \cite[\S7.4 and
Proposition~7.11.10]{BS}).

\begin{proposition}\label{prop:krieger}
The assignment of a dimension triple to an edge shift is
functorial for conjugacies. The dimension isomorphism induced
by the bipartite code for $(U,V)$ is $h_U$.
\end{proposition}

To see how the choice of cut enters the formula for $h_U$,
fix a past ending at $i$ at time $n$. In \eqref{eq:code} the choice
of $u_n$ determines the output past before time $n$ and allows
every continuation from the terminal vertex of $u_n$. Thus the
image is a disjoint union of rays of total class
$[e_i^{\mathsf T}U,n]$.

Deleting sources and sinks preserves the shift and the dimension
module, since a sink class vanishes and a source class is the sum
of its successor classes at the next stage. This also preserves
the row action in an intermediate bipartite graph. Indeed, a
$U$-edge from a surviving vertex has an infinite past, so if
its terminal vertex is deleted, it has no infinite future and
its class vanishes.

By Nasu's decomposition theorem \cite[Theorem~2.4]{N},
\cite[Remark~1.11.20]{BS}, every conjugacy is a composition
of bipartite codes and their inverses. We therefore obtain the
following characterization of the maps in \eqref{eq:path-action}.

\begin{corollary}\label{cor:conj}
A map of dimension triples is realized exactly when it is induced
by a conjugacy. Realized maps are closed under composition and
inversion.
\end{corollary}

We will frequently add a vertex while retaining the cut time
at the old vertices. Listing the new index last, we use the
following orientations, also over $\Z$,
\begin{equation}\label{eq:insertions}
\begin{aligned}
 A &\xrightarrow{\ ((I\ \ 0),\,\binom AC)\ }
      \begin{pmatrix}A&0\\ C&0\end{pmatrix},
 &\qquad
 A &\xrightarrow{\ (\binom I0,\,(A\ \ B))^{-1}\ }
      \begin{pmatrix}A&B\\0&0\end{pmatrix}.
\end{aligned}
\end{equation}
Indeed, the first equivalence is traversed forwards, while the
second is obtained by traversing a deletion backwards. Both
send $[w,0]$ to $[(w,0),0]$, as in the second case we have
$[w(A\ \ B),1]=[(w,0),0]$. Had we reversed the deletion with
forward factor $\binom AC$ in the first case, we would have
introduced an extra factor of $t$.

In applying Krieger's theorem \cite[Theorem~4.2]{K} we will
need to know which map is implemented by the shift equivalence.
We refer to the proof of \cite[Theorem~6.4]{Eff}, in particular \cite[equation (6.6) on p.~39 and the identities on p.~40]{Eff}. To obtain the formulation below one transposes the matrices and takes
$q=m+k-2$ in Effros' notation.

\begin{lemma}\label{lem:dirlim}\label{lem:stationary}
Given a module isomorphism $h\colon D_A\to D_B$, we may choose
$q\ge1$ and integral matrices $R,S$ such that $h=t^qh_R$,
$h^{-1}=t^qh_S$ and
\[
      AR=RB,\quad BS=SA,\qquad RS=A^{2q},\quad SR=B^{2q}.
\]
If $h$ is a dimension isomorphism we may take $R,S\ge0$, and
if in addition $A,B$ are primitive we may take $R,S>0$.
\end{lemma}

Effros considers order isomorphisms. For the assertion about
module isomorphisms one simply drops the nonnegativity requirement
on the representatives in \cite[equation (6.6)]{Eff} and its analogue for the inverse. In the primitive ordered case we may take strictly positive representatives by increasing the common stage $q$.

For a primitive matrix $A$ with Perron eigenvalue $\lambda_A$,
choose strictly positive right and left Perron vectors $r_A$ and
$\ell_A^{\mathsf T}$ with $\ell_A^{\mathsf T}r_A=1$. We will use
Perron--Frobenius convergence $\lambda_A^{-n}A^n\to r_A\ell_A^{\mathsf T}$
\cite[Chapter~4]{LM} and the description of the order
in \cite[Proposition~7.11.8]{BS} (see also \cite[Theorem~6.1
and equation (6.2)]{Eff}), which in our convention reads
\[
             D_A^+=\{0\}\cup\{[v,j]:vr_A>0\}.
\]
If $A,B$ are primitive and $t^qh_R$ is a module isomorphism,
then $Rr_B=c\,r_A$ for some $c\ne0$. We call $\operatorname{sgn}(c)$
the \emph{Perron sign} of the map. Since $(vR)r_B=c\,vr_A$,
the map is a dimension isomorphism precisely when $c>0$.

The power of the shift appearing in the previous lemma
can be incorporated into the matrix representing the map by
working over $\Z[t]$. For a square polynomial matrix
$P$ of size $d$ with $\det P\in 1+t\Z[t]$, we write
\[
              D(P)=\Z[t]^{1\times d}/\Z[t]^{1\times d}P.
\]
Since the relations $[v]=[tvA]$ are precisely the direct limit
relations, we identify $D_A$ with $D(I-tA)$ via
$[v,n]\mapsto[t^nv]$ \cite[Proposition~2.8.1]{BS}. In these
coordinates $h_R[v]=[vR]$. Since $P$ and $Q$ have nonzero determinants, the two presentations are free resolutions of length one. The first part of the following Lemma thus follows from \cite[Proposition~A3.13]{Eis}, upon writing out the
condition that two lifts be chain homotopic. The last assertion of the following Lemma follows from \cite[Corollary--Definition~20.4]{Eis}, since both determinants have constant coefficient one.

\begin{lemma}\label{lem:maps}
A module map $h\colon D(P)\to D(Q)$ lifts to a commutative
diagram of free presentations
\[
\begin{tikzcd}[column sep=3.2em,row sep=1.7em,ampersand replacement=\&]
 \Z[t]^{1\times d}\arrow[r,"P"]\arrow[d,"Y"']
  \&\Z[t]^{1\times d}\arrow[r]\arrow[d,"X"']
      \&D(P)\arrow[d,"h"]\\
 \Z[t]^{1\times e}\arrow[r,"Q"']
  \&\Z[t]^{1\times e}\arrow[r]\&D(Q).
\end{tikzcd}
\]
In particular, $PX=YQ$ and $h[v]=[vX]$. The lifts of $h$ are
exactly $(X+TQ,Y+PT)$ for polynomial matrices $T$.
Isomorphic modules have the same normalized determinant.
\end{lemma}

For $Q=I-tB$ the only possible solution of $X'-X=TQ$ is
$T=(X'-X)Q^{-1}$. Thus the multipliers $X$ and $X'$ induce the
same map exactly when
\begin{equation}\label{eq:compare}
 \det(I-tB)\ \mid\ (X'-X)\operatorname{adj}(I-tB)
                   \qquad\text{entrywise in }\Z[t].
\end{equation}

If $Q=LPR$ with $L,R$ invertible over $\Z[t]$, then
$PR=L^{-1}Q$, so the induced map is $[v]\mapsto[vR]$. In
particular, multiplication by $E_{ij}(f)=I+fe_{ij}$, $i\ne j$,
on the right adds $f$ times column $i$ to column $j$, while on
the left it adds $f$ times row $j$ to row $i$. Adjoining an
identity summand to $P$ adds generators killed by their own
relations, identifying $[v]$ with $[(v,0)]$.

In replacing a path of length $r$ by a single edge, we will
need to retain the $r$ units of time it occupies. To this end,
a \emph{timed graph} $G$ is a finite directed graph with a
positive integer duration $a(e)$ assigned to each edge $e$.
For $\xi=e_1\cdots e_s$ we let $a(\xi)=\sum_{j=1}^s a(e_j)$,
and for a list $\mathcal L$ of labeled edges or paths we write
\[
             \mathcal L(t)=\sum_{\xi\in\mathcal L}t^{a(\xi)}.
\]
Thus, paths of equal duration are counted with multiplicity.
Moreover, if every path in $\mathcal L_1$ ends at a vertex
$v$ and every path in $\mathcal L_2$ begins at $v$, then
\[
    \mathcal L_1(t)\mathcal L_2(t)
    =\sum_{\substack{\xi\in\mathcal L_1\\
                     \eta\in\mathcal L_2}}
                     t^{a(\xi\eta)}.
\]
The \emph{order} of a series is its first nonzero degree, with
the convention that zero has order $\infty$. Agreement
\emph{through degree $q$} means equality modulo $t^{q+1}$.

Let $G$ be a timed graph with vertex set $\{1,\ldots,d\}$.
We would like to associate to $G$ an ordinary edge shift in
such a way that traversing an edge $e$ of $G$ takes precisely
$a(e)$ iterations of the shift. To this end, we subdivide
each edge $e$ from $i$ to $j$ of duration $a=a(e)$ into a
path of $a$ edges
\[
 i=v_0(e)\xrightarrow{(e,1)}v_1(e)
 \xrightarrow{(e,2)}\cdots
 \xrightarrow{(e,a)}v_a(e)=j,
\]
where the intermediate vertices $v_1(e),\ldots,v_{a-1}(e)$
are new vertices introduced separately for each edge $e$.
In particular, edges of duration one are left unchanged.
We denote by $\widehat G$ the resulting graph and by $X_G$
its two-sided edge shift \cite[p.~1 and \S\S2--5]{BW}.

We can describe the dimension module of $X_G$ directly in
terms of the original timed graph $G$, without having to
introduce a generator for each of the intermediate vertices.
Indeed, let $A$ be the adjacency matrix of $\widehat G$ and
write $[v]=[e_v^{\mathsf T}]$ for the generator of $D(I-tA)$
corresponding to a vertex $v$ of $\widehat G$. Recall that
the relation at $v$ is given by
\[
                  [v]=t\sum_w A_{vw}[w].
\]
Now, for an edge $e$ from $i$ to $j$ as above, each of the
intermediate vertices has a unique outgoing edge, so that
\[
 [v_k(e)]=t[v_{k+1}(e)]=\cdots=t^{a-k}[j],
 \qquad 1\leq k<a.
\]
Consequently, the contribution of $e$ to the relation at
$i$ is $t[v_1(e)]=t^{a(e)}[j]$. Substituting in this way
for all the intermediate vertices, the relations at the
original vertices of $G$ become
\[
 [i]=\sum_j\left(\sum_{e:i\to j}t^{a(e)}\right)[j].
\]

This motivates the definition of the \emph{timed adjacency
matrix} $M$ of $G$ given by
\[
                 M_{ij}=\sum_{e:i\to j}t^{a(e)}.
\]
Since all edges have strictly positive duration, we have $M\in M_d(t\N[t])$, so that $M(0)=0$. We write $P=I-M$ for the presentation matrix of $G$ and $D(G)=D(P)$ for its dimension module. The above calculation yields an isomorphism $D(G)\cong D(I-tA)$ which identifies the generators corresponding to the original vertices of $G$. Since both presentation matrices evaluate to the identity at zero, it follows from
Lemma~\ref{lem:maps} that
\[
               \det(I-M)=\det(I-tA).
\]

Another advantage of working with the timed adjacency
matrix is that it allows us to count paths according to
their duration. Indeed, the $(i,j)$ entry of $M^k$ is the
sum of $t^{a(\xi)}$ over all paths $\xi$ from $i$ to $j$
consisting of exactly $k$ edges of $G$. Since $M(0)=0$,
the geometric series
\[
                (I-M)^{-1}=\sum_{k=0}^\infty M^k
\]
is well defined over $\Z[[t]]$, and we obtain $[t^n]\bigl((I-M)^{-1}\bigr)_{ij} =\#\{\xi:i\to j,\ a(\xi)=n\}$, where $[t^n]$ denotes the coefficient of $t^n$ in the expression that follows. Indeed, a path of duration $n$ consists of at most $n$ edges, so that only the terms $I,M,\ldots,M^n$ contribute to this coefficient, with $I$ accounting for the empty paths.

We will need to specify which degrees may occur in an elementary addition for our graph moves to make sense. We recall the distinction between being congruent to the identity and admitting an elementary factorization with a prescribed congruence.

Let $R$ be a commutative ring with identity and $J$ an ideal
in $R$. We write $\GL_d(R)$ for the group of invertible matrices,
$\SL_d(R)$ for the subgroup of determinant one and $\El_d(R)$
for the subgroup generated by the $E_{ij}(f)$ for $f\in R$.
A matrix in $\GL_d(\Z[t])$ will be called a \emph{polynomial
unit}. We put
\[
\begin{aligned}
 \GL_d(R,J)&=\ker\bigl(\GL_d(R)\longrightarrow\GL_d(R/J)\bigr),\\
 \El_d(R,J)&=\big\langle W E_{ij}(f)W^{-1}: i\ne j,\
                 f\in J,\ W\in\El_d(R)\big\rangle.
\end{aligned}
\]
In particular, the parameter of the middle factor belongs to
$J$, whereas there is no such restriction on the factors of $W$.

We omit $d$ when we take the union under the inclusion maps $U\mapsto U\oplus1$.
For the ideal $(t^N)$ in $\Z[t]$ we will use the
relative group
\[
K_1(\Z[t],(t^N))
     =\GL(\Z[t],(t^N))/\El(\Z[t],(t^N)).
\]
We denote by $[U]_N$ the class in $K_1(\Z[t],(t^N))$ of a polynomial unit $U$ satisfying $U\equiv I\pmod{t^N}$. Both multiplication and block sum induce the operation of addition in $K_1(\Z[t],(t^N))$, and conjugation by a polynomial unit leaves the class unchanged \cite[III.1.3.3 and III.2.1--2.2]{W}.
Thus, $[U]_N=0$ means that for some $r\ge0$ the matrix $U\oplus I_r$ belongs to $\El_{d+r}(\Z[t],(t^N))$. The size matters here, since additional coordinates in a presentation may require additional vertices to be added to the graph. We use stabilization in Section~\ref{sec:control} to have sufficiently many vertices to work with.

For the computation of the order of $K_1(\Z[t],(t^N))$ in
Section~\ref{sec:detect} we will also use the identification
of this group with the kernel of evaluation at zero on
$K_2(\Z[t]/(t^N))$. We recall the exact sequence giving this
identification at the end of the proof of Lemma~\ref{lem:cal}.

\section{Matching periodic orbits}\label{sec:obstruction}
\runningtitle{Matching periodic orbits}

When two shifts have the same number of orbits of each period,
their periodic points can be matched equivariantly in a variety
of ways. Here we determine the possible sign-gyration vectors
of such matchings, which we will compare with the sign-gyration vector of a
given dimension isomorphism in Section~\ref{sec:edge-invariant}.

Recall that a closed word is \emph{primitive} if it is not a proper
power. Upon identifying closed words up to cyclic rotation, the
number $a_j=a_j(A)$ of orbits of least period $j$ is precisely the
number of primitive cyclic words of length $j$. Since each such
orbit contributes $j$ fixed points to $\sigma_A^k$ whenever $j\mid k$,
we obtain the first equality below. The second is the Bowen--Lanford
formula for the zeta function \cite{BoL}, \cite[Theorem~6.4.6]{LM}.
\begin{equation}\label{eq:zeta}
 \tr(A^k)=\sum_{j\mid k}j\,a_j,\qquad
 \zeta_A(t):=\exp\left(\sum_{k\ge1}\frac{\tr(A^k)}k t^k\right)
   =\frac1{\det(I-tA)}=\prod_{j\ge1}(1-t^j)^{-a_j}.
\end{equation}
Indeed, taking formal logarithms in the product formula recovers
the trace identity. In particular, by Lemma~\ref{lem:maps} an
isomorphism of dimension triples preserves the numbers $a_j$.

In matching the periodic points we have to specify both the orbit
to which a given orbit is sent and where a single point on it is
sent. We recall how these two choices enter the definition of the
sign-gyration numbers.

Suppose that $X_A$ and $X_B$ have the same zeta function,
and denote by $\operatorname{Per}_{\le m}(X_A)$ the set of points in $X_A$ of
least period at most $m$. By a \emph{matching} through
$m$ we mean a shift-equivariant bijection
$\beta\colon \operatorname{Per}_{\le m}(X_A)\to \operatorname{Per}_{\le m}(X_B)$. Such a matching exists
by \eqref{eq:zeta}, since $X_A$ and $X_B$ have the same
number of orbits of each least period. Thus, for each $1\leq j\leq m$, we may pair up the orbits of least period $j$, choose representatives $x$ and $y$ of each pair,
and define
\[
       \beta(\sigma_A^k x)=\sigma_B^k y,
       \qquad k\in\Z.
\]
Since $x$ and $y$ have the same least period, this gives
a well-defined shift-equivariant bijection.

For each length we choose an ordered list of orbit representatives
as in \cite[(2.10)--(2.13)]{KRW}. Namely, after ordering the
vertices and the parallel edges, we compare vertex itineraries
first and edge labels second, representing each orbit by its least
rotation. Let $x_1,\ldots,x_a$ and $y_1,\ldots,y_a$ be the resulting
ordered lists of representatives of the orbits of least
period $j$ in $X_A$ and $X_B$, respectively. Since $\beta$
is a shift-equivariant bijection, it maps each orbit onto
an orbit of the same least period. Denoting the symmetric
group on $a$ letters by $\Sym_a$, we obtain a unique
permutation $\pi\in\Sym_a$ such that $\beta(x_i)$ belongs to
the shift orbit of $y_{\pi(i)}$. Moreover, since $y_{\pi(i)}$
has least period $j$, there is a unique $q_i\in\Z/j$ such
that
\[
              \beta(x_i)=\sigma_B^{q_i}y_{\pi(i)}.
\]
We define the \emph{gyration} and the \emph{sign} of
$\beta$ at period $j$ by
\[
 G_j(\beta)=\sum_{i=1}^a q_i\in\Z/j,\qquad
 S_j(\beta)=\operatorname{parity}(\pi)\in\Z/2,
\]
respectively, with both quantities taken to be zero when
$a=0$.

The gyration alone can detect even a change of labels.
Indeed, interchanging the two symbols of the full two-shift
rotates its unique two-cycle. However, this also interchanges the
two fixed points, so adding the parity of the interchange cancels
the contribution of the rotation. Accounting for the analogous
phenomenon at successive doublings of a period leads to the
sign-gyration numbers of Kim, Roush and Wagoner
\cite[equations (1.1), (2.2)--(2.6)]{KRW}, \cite{KRW2},
\begin{equation}\label{eq:sg-coordinate}
 s_j(\beta)=G_j(\beta)+
   \sum_{\substack{a\ge1\\2^a\mid j}}\frac j2\,S_{j/2^a}(\beta)
       \quad\text{in }\Z/j ,
\end{equation}
where the sum is empty for odd $j$. Since phases are added under
composition up to a permutation of the indices, and parities
are added modulo two, the sign-gyration vector $s_{\le m}=(s_j)_{2\le j\le m}$ is additive with values in $V_m=\bigoplus_{j=2}^m\Z/j$.

We now determine the effect of changing the matching on the
sign-gyration vector $s_{\le m}$. It suffices to do this for rotations of individual orbits and interchanges of orbits of equal length.

Denote by $\Aut_\sigma \operatorname{Per}_{\le m}(X_A)$ the group of permutations
of $\operatorname{Per}_{\le m}(X_A)$ commuting with the shift. Recall that for
each $1\leq j\leq m$ we have chosen ordered lists of
representatives of the orbits of least period $j$ in
$X_A$ and $X_B$. By sending the $i$th representative in
the first list to the $i$th representative in the second
and extending equivariantly, we obtain a matching
$\beta_0\colon \operatorname{Per}_{\le m}(X_A)\to \operatorname{Per}_{\le m}(X_B)$ for which
$s_{\leq m}(\beta_0)=0$. Since every other matching $\beta$ is of the form $\beta=\alpha\circ\beta_0$ for some
$\alpha\in\Aut_\sigma \operatorname{Per}_{\le m}(X_B)$, by additivity we have
\[
 s_{\leq m}(\beta)
 =s_{\leq m}(\alpha)+s_{\leq m}(\beta_0)
 =s_{\leq m}(\alpha).
\]
Thus, the collection of sign-gyration vectors arising
from matchings is precisely the image of the previous
homomorphism. We call this the \emph{matching subgroup}
of $V_m$ and put
\begin{equation}\label{eq:matching-quotient}
 \mathcal M_m(B)
 =s_{\le m}\bigl(\Aut_\sigma
       \operatorname{Per}_{\le m}(X_B)\bigr),
 \qquad
 F_m(B)=V_m/\mathcal M_m(B).
\end{equation}

Observe that changing the representatives or their
orderings in $\operatorname{Per}_{\le m}(X_B)$ amounts to conjugating each
$\alpha\in\Aut_\sigma \operatorname{Per}_{\le m}(X_B)$ by a fixed element of
this group. Since $s_{\leq m}$ is a homomorphism into
an abelian group, it is invariant under conjugation.
Hence, $F_m(B)$ is independent of these choices.

Write $a_j=a_j(A)$ and let $\rho_j$ be the standard generator of
the $j$th summand of $V_m=\bigoplus_{j=2}^m\Z/j$.

\begin{lemma}\label{lem:periodic-symmetries}\label{lem:Dn}
The matching subgroup $\mathcal M_m(A)$ is generated
by the $\rho_j$ for $2\le j\le m$ with $a_j\ge1$,
together with the following sign-gyration vectors
for $1\le d\le m$ with $a_d\ge2$,
\begin{equation}\label{eq:sdef}
 \iota_d=\sum_{\substack{a\ge1\\2^a d\le m}}2^{a-1}d\,\rho_{2^a d}.
\end{equation}
\end{lemma}

\begin{proof}
Since an equivariant permutation of $\operatorname{Per}_{\le m}(X_A)$ preserves
least periods, it suffices to consider those permutations
which fix all points except possibly those of a given
least period $d$. Let $x_1,\ldots,x_{a_d}$ be our chosen
representatives of the orbits of least period $d$.

Recall that any such shift-equivariant permutation $\beta$ is determined by a permutation $\pi\in\Sym_{a_d}$ and elements $q_1,\ldots,q_{a_d}\in\Z/d$ such that for $1\leq i\leq a_d$, and $k\in\Z$ we have $\beta(\sigma^k x_i)=\sigma^{k+q_i}x_{\pi(i)}$. Thus, we may obtain $\beta$ by first rotating each orbit by $q_i$ steps and then sending $\sigma^k x_i$ to $\sigma^k x_{\pi(i)}$. Since every permutation is a product of transpositions, it follows that
$\Aut_\sigma \operatorname{Per}_{\le m}(X_A)$ is generated by one-step rotations of individual orbits and interchanges of pairs of orbits of the same least period which preserve the chosen
representatives.

Suppose first that $a_d\geq1$ and let $\alpha$ rotate
a single orbit of least period $d$ by one step, fixing
all other points. Since $\alpha$ leaves every orbit
invariant, we have $S_j(\alpha)=0$ for every $j$.
Moreover, $G_d(\alpha)=1$ in $\Z/d$ and
$G_j(\alpha)=0$ for $j\ne d$. Hence, by equation \eqref{eq:sg-coordinate}, $s_{\leq m}(\alpha) = \rho_d$ if $d\geq 2$, and $s_{\leq m}(\alpha) = 0$ if $d = 1$.

Now suppose that $a_d\geq2$ and let $\tau$ interchange
the orbits of $x_1$ and $x_2$ by setting for $k\in\Z$ that $\tau(\sigma^k x_1)=\sigma^k x_2$ and $\tau(\sigma^k x_2)=\sigma^k x_1$, while fixing all other points. Since $\tau$ introduces
no rotations, we have $G_j(\tau)=0$ for every $j$.
On the other hand, the permutation induced by $\tau$
on the orbits of least period $d$ is a transposition,
so that $S_d(\tau)=1$ and $S_j(\tau)=0$ for $j\ne d$.
It follows from \eqref{eq:sg-coordinate} that $s_j(\tau) = 2^{a-1}d$ if $j=2^ad$ for some $a\geq 1$, and is zero otherwise. Thus,
\[
 s_{\leq m}(\tau)
 =\sum_{\substack{a\geq1\\2^ad\leq m}}
      2^{a-1}d\,\rho_{2^ad}
 =\iota_d,
\]
and the result now follows from the additivity of $s_{\leq m}$.
\end{proof}

\begin{example}\label{ex:one-parity}
Let $A$ be the adjacency matrix of a directed five-cycle
with a loop added at each of two distinct vertices.
Since any closed walk traversing an edge of the five-cycle
has length at least five, the only periodic orbits of
least period at most four are the two fixed points.
The two possible matchings therefore have sign-gyration
vectors $(0,0,0)$ and $(1,0,2)$ in $\Z/2\oplus\Z/3\oplus\Z/4$. Thus, although each coordinate of $(1,0,0)$ can be obtained separately, no matching gives this sign-gyration vector, since interchanging the two fixed points changes both the first and the last coordinate. In fact, given $(x_2,x_3,x_4)\in V_4$, we have that
\[
 (x_2,x_3,x_4)-x_2(1,0,2)
       =(0,x_3,x_4-2x_2),
\]
so that every element of $F_4(A)$ has a unique representative
whose first coordinate vanishes, and we get that $F_4(A)$ is identified with $\Z/3\oplus\Z/4$.
\end{example}

We will often want to label parallel edges in a way that is
convenient for a given factorization. The following observation
of Kim and Roush \cite[pp.~550--551]{KR99} allows us to do so
without changing the sign-gyration vector even before passing to the quotient. A permutation of parallel edges induces what Nasu
calls an elementary simple automorphism \cite[p.~548]{KR99}. The following lemma therefore follows from the vanishing of the sign-gyration numbers on simple automorphisms \cite[equation (1.3)]{KRW}.

\begin{lemma}\label{lem:labels}
A matching induced by a permutation of parallel edges has zero sign-gyration vector.
\end{lemma}

By Lemma~\ref{lem:periodic-symmetries}, whenever there is an
orbit of least period $j\geq2$, we can account for the entire
$j$th coordinate of a sign-gyration vector by rotating this
orbit. Since every sufficiently large period occurs in a
nontrivial mixing shift of finite type, we should therefore
expect the groups $F_m(A)$ to stabilize as $m$ increases.

In order to compute the resulting group, we will need to
determine how far we must go before every period occurs.
We record a slightly more precise estimate on the number
of periodic orbits, which will also be useful in
Section~\ref{sec:separation}. The first assertion of the following lemma follows from the prime graph theorem for directed graphs \cite[Theorem~3.7]{Pol}, applied to the edge transition matrix of $A$, and the second follows from the construction in the proof of \cite[Theorem~3.8]{DP}, since the conductor of a numerical semigroup given by a finite set of generators is computable.

\begin{lemma}\label{lem:N}
Let $A\ne[1]$ be primitive with Perron eigenvalue $\lambda$.
Then $a_n(A)\sim\lambda^n/n$ as $n$ tends to infinity.
Moreover, there is a computable integer $C(A)\geq1$ such that
$a_n(A)\geq1$ for every $n>C(A)$.
\end{lemma}

\begin{definition}\label{def:F}\label{def:stable-sg}
For primitive $A\ne[1]$ put
\[
 N(A)=\max\bigl(\{1\}\cup\{j\ge2:a_j(A)=0\}\bigr),\ \ \ \text{and} \ \ \
 F(A)=F_{N(A)}(A).
\]
We use $V_1=0$. For the one-point shift we put $F([1])=0$.
\end{definition}

By Lemma~\ref{lem:N}, the integer $N(A)$ is well defined
and satisfies $N(A)\leq C(A)$ whenever $A\ne[1]$.
For $n\ge m$ the projection $V_n\to V_m$ maps $\mathcal M_n(A)$ onto $\mathcal M_m(A)$, since any shift-equivariant permutation of the periodic points of least period at most $m$ extends by fixing the additional orbits. When $m\ge N(A)$, the kernel of this projection is generated by the sign-gyration vectors of rotations of these additional orbits. Hence the induced map on the quotients is an isomorphism
\begin{equation}\label{eq:stabilize}
      F_n(A)\xrightarrow{\ \cong\ } F_m(A)
                     \ \ \text{for} \ \ n\ge m\ge N(A).
\end{equation}
The one-point shift requires a separate convention, as the groups
$F_m([1])=V_m$ continue to grow with $m$. However, its dimension
triple $(\Z,\N,\mathrm{id})$ admits only the identity automorphism,
and any primitive matrix with this dimension module has Perron
value one and is therefore $[1]$.

By Lemma~\ref{lem:periodic-symmetries}, upon dividing out
the available rotations we are left with
\[
              \bigoplus_{j\in J_m}\Z/j,\ \ \text{where} \ \
      J_m=\{j:2\leq j\leq m,\ a_j=0\}.
\]
In particular, we get $|F_m(A)|\leq\prod_{j\in J_m}j$. The remaining relations are precisely those arising from interchanges of periodic orbits. We now determine when
these trivialize the quotient.

\begin{proposition}\label{prop:Fstructure}\label{prop:vanishing-by-orbits}
For primitive $A\ne[1]$, the group $F(A)$ vanishes exactly when
every least period $j\ge3$ occurs and there is either a two-cycle
or a pair of fixed points.
\end{proposition}
\begin{proof}
Put $m=N(A)$. By equation \eqref{eq:matching-quotient}, $F(A)=0$ if and only if every vector in $V_m$ is of the form $s_{\le m}(\alpha)$
for some $\alpha\in\Aut_\sigma \operatorname{Per}_{\le m}(X_A)$.

Suppose that $a_j=0$ for some $j\ge3$. Then $j\le m$, and
$G_j(\alpha)=0$ for every $\alpha\in\Aut_\sigma \operatorname{Per}_{\le m}(X_A)$ since there is no orbit of least period $j$ to rotate. In equation \eqref{eq:sg-coordinate} the sum is empty for odd $j$, and for even $j$ each summand is either $0$ or $j/2$. In either case,
$2s_j(\alpha)=0$ in $\Z/j$. The $j$th coordinate of $\rho_j$
is $1$, which has order $j>2$. Thus $\rho_j$ lies outside the
matching subgroup and represents a nonzero element of $F(A)$.

Suppose now that every least period $j\ge3$ occurs. If there is
a two-cycle, then $m=1$ and $V_1=0$, so $F(A)=0$. Otherwise,
$m=2$ and $V_2=\Z/2$. Since $G_2(\alpha)=0$, equation
\eqref{eq:sg-coordinate} gives $s_2(\alpha)=S_1(\alpha)$.
If there are at least two fixed points, interchanging two of them
gives $s_2(\alpha)=1$, so $F(A)=0$. If there is at most one
fixed point, then $S_1(\alpha)=0$ for every $\alpha$, so
$F(A)=\Z/2$.
\end{proof}

\section{The sign-gyration obstruction of a dimension map}\label{sec:edge-invariant}
\runningtitle{The sign-gyration obstruction}

To decide whether a periodic matching is compatible with a given
dimension isomorphism $h$, we need to know the sign-gyration
vector required of the matching before we have a conjugacy
inducing $h$. Following Kim and Roush, we factor $h$ over $\Z$
and use the extension of the sign-gyration numbers to integral
factorizations. The resulting sign-gyration vector depends only on $h$ and the two presentations.

Following Wagoner, it is convenient to regard strong shift
equivalences over $\Z$ as paths in a space $RS(\Z)$
\cite[Definition~3.1]{KR99}. The vertices of this space are square integral matrices, and its edges are elementary equivalences $(R,S)$ over $\Z$, that come together with a fixed orientation
\[
             A=RS\xrightarrow{(R,S)}SR=B.
\]
We may traverse an edge in either direction,
obtaining the module isomorphism $h_R$ when traversing
it forwards and $h_R^{-1}=t h_S$ when traversing it
backwards. For our purposes it suffices to describe the two-skeleton of this space. Three edges
\[
\begin{tikzcd}[column sep=large,row sep=large]
 & B \arrow[dr,"{(R_2,S_2)}"] & \\
 A \arrow[ur,"{(R_1,S_1)}"]
   \arrow[rr,"{(R_3,S_3)}"']
 & & C
\end{tikzcd}
\]
form a triangle whenever
\[
       R_1R_2=R_3,\qquad R_2S_3=S_1,\qquad S_3R_1=S_2.
\]
These are known as the \emph{triangle identities}.
Thus, traversing the two upper edges of the
triangle induces the same module isomorphism as traversing
the lower edge, since $h_{R_2}\circ h_{R_1}=h_{R_3}$. Two paths in $RS(\Z)$ from $A$ to $B$ are said to be \emph{homotopic relative to their endpoints} if one can be continuously deformed into the other, while keeping $A$ and $B$ fixed throughout the deformation. For paths consisting of edges, this amounts to saying that we can pass from one to the other in finitely many
steps, where at each step, we may insert an identity edge,
insert an edge followed immediately by its reverse,
replace two sides of a triangle by the third side, or undo any of these operations.

By Lemma~\ref{lem:stationary}, the existence of a module
isomorphism $h\colon D_A\to D_B$ implies that $A$ and $B$
are shift equivalent over $\Z$, and hence strong shift
equivalent over $\Z$ \cite[p.~547]{KR99}. Thus, there is
a path in $RS(\Z)$ from $A$ to $B$. Although this path
may induce a different module isomorphism $g\colon D_A\to D_B$,
we can always correct for this by composing with the
automorphism $h\circ g^{-1}$ of $D_B$. Indeed, by a theorem
of Wagoner \cite{Wa90}, the map from $\pi_1(RS(\Z),B)$ to the
group of module automorphisms of $D_B$ is an isomorphism
(see also \cite[\S4, p.~550]{KR99}). By surjectivity, we may
append to our path a loop based at $B$ inducing $h\circ g^{-1}$.
On the other hand, if two paths induce $h$, traversing the
first backwards and then the second gives a loop at $B$ inducing
the identity. By injectivity, this loop is homotopic to the
constant loop at $B$, keeping the base point fixed. We thus
obtain the following.

\begin{lemma}\label{lem:integral-prescribed}
Let $A,B$ be integral matrices. Every module isomorphism
$h\colon D_A\to D_B$ is induced by a path in $RS(\Z)$
from $A$ to $B$. Moreover, any two such paths are homotopic
relative to their endpoints.
\end{lemma}

The intermediate matrices in the preceding lemma may have negative entries, in which case there is no corresponding bipartite code. The key observation is that the contribution of an edge to the sign-gyration vector can be expressed as a polynomial in its two factors. We recall the formula of Kim, Roush and Wagoner \cite[pp.~196--198]{KRW} and its extension to integral matrices by Kim and Roush \cite[pp.~550--553]{KR99}.

Consider an edge $A\xrightarrow{(R,S)}B$ in $RS(\Z)$, and suppose first that $R,S$ are nonnegative. For each $j\geq2$ we denote by $\operatorname{sgc}_j(R,S)$ the sign-gyration number $s_j$ of the associated bipartite code \eqref{eq:code}, using the ordered representatives of Section~\ref{sec:obstruction}.

Recall that in defining this bipartite code we identify
the edges of $A=RS$ and $B=SR$ with paths of length two
in the bipartite graph determined by $R$ and $S$. Following \cite[equations (2.15)--(2.18)]{KRW}, for each
pair of endpoints we order these paths first by their
intermediate vertex and then lexicographically by the
labels of their two edges. By Lemma~\ref{lem:labels},
any other choice of bijections respecting the endpoints
gives rise to the same sign-gyration numbers.

We would like to extend the definition of
$\operatorname{sgc}_j$ to all edges of $RS(\Z)$.
Of course, when either $R$ or $S$ has negative entries,
we no longer have a bipartite code at our disposal.
The key observation of Kim, Roush and Wagoner is that
$\operatorname{sgc}_j(R,S)$ can be expressed as the
reduction modulo $j$ of a polynomial in the entries of
$R$ and $S$ with rational coefficients whose denominators
divide $(2j)!$ \cite[\S2]{KRW}, \cite[p.~551]{KR99}.
Following Kim and Roush, we use this same polynomial to
define $\operatorname{sgc}_j(R,S)$ for arbitrary integral
matrices $R,S$, without adjusting the signs of the factors
according to the Perron sign
\cite[\S8, Remarks~1--2]{KR99}.

An advantage of this description is that we can compute
the sign-gyration numbers of an integral edge without
having to write down the polynomials in question.
Indeed, by \cite[p.~551]{KR99}, the value of
$\operatorname{sgc}_j(R,S)$ depends only on the entries
of $R$ and $S$ modulo $[j(2j)!]$. Thus, by replacing $R$
and $S$ with suitable nonnegative matrices, we can
compute all the sign-gyration numbers through a given
$m\geq2$ using a single bipartite code.

To see this, let $L$ be the least positive multiple of
$[m!(2m)!]$ greater than twice the absolute value of every
entry of $R$ and $S$. For an integral matrix $C$ we
define $\widetilde C$ by $\widetilde C_{ik} = C_{ik}$ if $C_{ik}\geq0$ and $\widetilde C_{ik} = C_{ik}+L$ if $C_{ik}<0$. 
Since for $2\leq j\leq m$ we have $j(2j)!\mid m!(2m)!\mid L$, we obtain
\begin{equation}\label{eq:nonnegative-edge}
   \operatorname{sgc}_j(R,S)
   =\operatorname{sgc}_j(\widetilde R,\widetilde S)
   \ \ \ \text{for all} \ \ \  2\leq j\leq m .
\end{equation}
When considering several edges at once, we choose a
common $L$ as above with respect to the entries of all
their factors. Observe that replacing each matrix $C$
by $\widetilde C$ leaves zeros and ones unchanged.
Moreover, two entries, possibly belonging to different
matrices, agree after this replacement if and only if
they agreed beforehand. Indeed, we add the same integer
$L$ to all negative entries, and the resulting entries
are greater than $L/2$, whereas all originally
nonnegative entries are less than $L/2$.

Now let $h\colon D_A\to D_B$ be a module isomorphism.
By Lemma~\ref{lem:integral-prescribed}, we may choose a
path in $RS(\Z)$ from $A$ to $B$ inducing $h$, say
\[
       \mathcal P=(R_1,S_1)^{\varepsilon_1}\cdots
                  (R_k,S_k)^{\varepsilon_k},
\]
where $\varepsilon_i=1$ or $-1$ according as the $i$th
edge is traversed forwards or backwards.
Although replacing each $(R_i,S_i)$ by
$(\widetilde R_i,\widetilde S_i)$ need not yield a path, equation
\eqref{eq:nonnegative-edge} allows us to compute the
contribution of each edge separately.

By Lemma~\ref{lem:integral-prescribed},
any two integral paths inducing $h$ are homotopic relative
to their endpoints in $RS(\Z)$. The cocycle lemma of Kim and
Roush \cite[Lemma~6.1, pp.~552--553]{KR99} ensures that the
signed sum of the edge values is unchanged under such a
homotopy (see also \cite[Lemma~8.4.1]{BS}). We may therefore
define
\begin{equation}\label{eq:edge-sum}
   s_j(h)=\sum_i\varepsilon_i\operatorname{sgc}_j(R_i,S_i)
        \quad\text{in }\Z/j,\ \ \text{and} \ \ 
   s_{\le m}(h)=(s_j(h))_{2\le j\le m}.
\end{equation}
We emphasize that no positivity assumption
is made, and that the endpoint presentations matter even when
both modules vanish. We will make use of this last observation in
Section~\ref{sec:detect}.

We can now compare the sign-gyration vector associated to a dimension
isomorphism with those of the periodic matchings. In passing
to the quotient by the matching subgroup we remove the
dependence on the origins and orderings chosen at either end.
Indeed, a change of ordered representatives at an intermediate
nonnegative presentation contributes with opposite signs to the two
adjacent steps. At either endpoint, the change amounts to
reordering the orbits and rotating their representatives.
The change in the sign-gyration vector therefore belongs to the
subgroup in \eqref{eq:matching-quotient}, which is the same at
both endpoints by Lemma~\ref{lem:periodic-symmetries}.

\begin{definition}\label{def:discrepancy}
Let $A$ and $B$ be primitive matrices and let
$h\colon D_A\to D_B$ be a dimension isomorphism. For $m\geq1$ put
\[
          \Omega_m(h)=[s_{\le m}(h)]\in F_m(B).
\]
If $A\ne[1]$, we denote this class at $m=N(A)=N(B)$ by
$\Omega(h)$. For the one-point shift put
$\Omega(\mathrm{id})=0$.
\end{definition}

By the definition of the matching subgroup we have
\begin{equation}\label{eq:joint-matching}
 \Omega_m(h)=0
 \quad\Longleftrightarrow\quad
 s_{\le m}(h)=s_{\le m}(\beta)\quad\text{for some matching }\beta .
\end{equation}
Suppose $A\ne[1]$ and put $N=N(A)=N(B)$. For $m\leq N$, the
natural projection $F_N(B)\to F_m(B)$ carries
$\Omega(h)$ to $\Omega_m(h)$,
while for $m\geq N$ the isomorphism of \eqref{eq:stabilize}
carries $\Omega_m(h)$ to
$\Omega(h)$. Consequently,
$\Omega(h)=0$ if and only if, for every
$m\geq1$, there exists a matching
$\beta_m\colon \operatorname{Per}_{\le m}(X_A)\to \operatorname{Per}_{\le m}(X_B)$ such that $s_{\leq m}(h)=s_{\leq m}(\beta_m)$.

\begin{proof}[Proof of $(i) \implies (ii) \implies (iii)$ in Theorem~\ref{thm:mixing}]
Suppose $\varphi$ is a conjugacy inducing $h$. By Nasu's
decomposition theorem \cite[Theorem~2.4]{N}, we may decompose
$\varphi$ into bipartite codes and their inverses. By
Proposition~\ref{prop:krieger}, the resulting path induces $h$.
For each forward step the sign-gyration vector of the edge is,
by definition, that of the matching induced by the code on
the periodic points. For an inverse step both sign-gyration
vectors change sign. Thus, using the same
ordered representatives at each intermediate presentation, we
obtain by additivity
\[
 s_{\le m}(h)=s_{\le m}(\varphi|_{\operatorname{Per}_{\le m}(X_A)}).
\]
Hence the restriction of $\varphi$ itself provides the desired
matching in \eqref{eq:joint-matching} for every $m$.
\end{proof}

\begin{proposition}\label{prop:sg-additivity}\label{lem:discrepancy}
Let $A,B,C$ be primitive and let
$D_A\xrightarrow{h} D_B\xrightarrow{h'} D_C$
be dimension isomorphisms. For every $m\geq1$, under the
identifications by orbit counts, we have
\[
 \Omega_m(h'\circ h)
   =\Omega_m(h')+\Omega_m(h).
\]
Thus, the same formula holds for $\Omega$. In particular, conjugating an automorphism of $D_A$ by $h$ preserves its class.
\end{proposition}
\begin{proof}
Using the same ordered lists of orbit representatives
at $B$, we obtain by concatenating paths and applying equation
\eqref{eq:edge-sum} that $s_{\leq m}(h'\circ h) =s_{\leq m}(h')+s_{\leq m}(h)$. Since $A,B$ and $C$ have the same number of orbits of each least period, Lemma~\ref{lem:periodic-symmetries} gives $\mathcal M_m(A)=\mathcal M_m(B)=\mathcal M_m(C)$. Passing to the quotient of $V_m$ by this common subgroup gives the desired equality. Thus, $F_m(A),F_m(B)$ and $F_m(C)$ are all quotients of $V_m$ by the same subgroup. Passing to this quotient gives the equality at $m$. For $A\ne[1]$ we now take $m=N(A)=N(B)=N(C)$. The assertion for the one-point shift is immediate. The last assertion follows from additivity and the equality $\Omega(h^{-1})=-\Omega(h)$.
\end{proof}

So far we have considered the obstruction to realizing a prescribed dimension isomorphism. To determine whether two shifts are conjugate, we must also account for the freedom to choose the dimension isomorphism itself. By Proposition~\ref{prop:sg-additivity}, restricting $\Omega$ to dimension automorphisms gives a homomorphism into $F(B)$.

\begin{definition}\label{def:H}
For a primitive matrix $B$, we put
\[
 H(B)=\{\Omega(u):u\in\Aut^+(D_B,t)\}\le F(B).
\]
\end{definition}

Given a dimension isomorphism $h_0\colon D_A\to D_B$,
every other dimension isomorphism $h\colon D_A\to D_B$
is of the form $h=u\circ h_0$ for a unique
$u\in\Aut^+(D_B,t)$. Thus, by additivity,
\begin{equation}\label{eq:obstruction-coset}
 \{\Omega(h):h\colon D_A\to D_B
       \text{ is a dimension isomorphism}\}
       =\Omega(h_0)+H(B).
\end{equation}
Moreover, conjugation by $h_0$ identifies the dimension
automorphism groups of $D_A$ and $D_B$ and preserves
their obstructions by Proposition~\ref{prop:sg-additivity}.
Consequently, $H(A)=H(B)$ under the identification
$F(A)=F(B)$. Moreover, if $\varphi_A,\varphi_B$ recode the two shifts by primitive matrices, necessity and additivity give $\Omega_m\bigl((\varphi_B)_*h(\varphi_A)_*^{-1}\bigr) =\Omega_m(h)$. This will allow us in Section~\ref{sec:separation} to change
the sign-gyration vector by recoding the shifts while keeping its class fixed.

We first explain how to compute $F(A)$ and the
obstruction of a given dimension isomorphism. The
computation of $H(A)$ is considerably more involved
and will be taken up in Section~\ref{sec:examples}.

\begin{proposition}\label{prop:sg-computable}\label{prop:fixed-map-computation}
For primitive $A,B$ and a polynomial multiplier $X$ inducing a
dimension isomorphism $h\colon D_A\to D_B$, one can compute
$F(A)$ and $\Omega(h)$.
\end{proposition}
\begin{proof}
We may assume $A\ne[1]$, as otherwise both the group and the
class are trivial. By Lemma~\ref{lem:N}, in order to determine
$N(A)$ it suffices to compute the number of orbits of each
least period up to $C(A)$. Indeed, by equation \eqref{eq:zeta} we can compute these numbers recursively for $1\leq j\leq C(A)$ from
\[
       j\,a_j=\tr(A^j)-\sum_{\substack{i\mid j\\i<j}}i\,a_i,
\]
and then take $m=N(A)=\max\bigl(\{1\}\cup \{2\leq j\leq C(A):a_j=0\}\bigr)$.
If $m=1$ there is nothing further to compute.
Let $g_1,\ldots,g_r$ be the generators of $\mathcal M_m(A)$ given in
Lemma~\ref{lem:periodic-symmetries}, and let $n_i$ be the order of $g_i$ in $V_m$. Then,
\[
 \mathcal M_m(A)
 =\left\{\sum_{i=1}^r k_i g_i:
             0\le k_i<n_i\right\}.
\]
Since each $n_i$ can be computed in the finite group
$V_m$, we can enumerate this subgroup, and hence compute
both $F_m(A)$ and the quotient map $V_m\to F_m(A)$.

By Lemma~\ref{lem:integral-prescribed}, there is a path
of elementary equivalences over $\Z$ inducing $h$. To find
such a path, for each $b=1,2,\ldots$ we enumerate all paths
from $A$ to $B$ of length at most $b$, all of whose matrices
and elementary factors have dimensions at most $b$ and
entries of absolute value at most $b$.

Given such a path $\gamma$ consisting of elementary
equivalences $(R_1,S_1),\ldots,(R_\ell,S_\ell)$, put
\[
 X_\gamma=X_1\cdots X_\ell,\ \ \text{where} \ \ 
 X_i=
 \begin{cases}
 R_i,  & \text{if the $i$th edge is traversed forwards},\\
 tS_i, & \text{if the $i$th edge is traversed backwards}.
 \end{cases}
\]
Indeed, since $h_{R_i}^{-1}=th_{S_i}$, the map induced
by $\gamma$ is given by $[v]\mapsto[vX_\gamma]$.
Hence, by \eqref{eq:compare}, this map agrees with $h$
precisely when
\[
 \det(I-tB)\mid
 (X_\gamma-X)\operatorname{adj}(I-tB)
 \ \ \text{entrywise in } \ \Z[t].
\]
As there are only finitely many paths to consider for each
$b$, and every integral path occurs for some $b$, this
procedure eventually produces a path inducing $h$.

For each edge $(R,S)$ of the path we compute the
sign-gyration vector through $m$ of the bipartite code
associated to $(\widetilde R,\widetilde S)$. By equation
\eqref{eq:nonnegative-edge} this gives all the required
coordinates for $(R,S)$. Summing with the signs in equation
\eqref{eq:edge-sum} and applying the quotient map that we computed above yields $\Omega(h)$.
\end{proof}

Observe that once we know that $h$ is realized, we can
also find a path over $\N$ inducing it. Indeed, we simply
carry out the preceding search with the additional
requirement that all matrices and elementary factors
have nonnegative entries.

\section{Matching the marks}\label{sec:markers}
\runningtitle{Matching the marks}

To prove sufficiency in Theorem~\ref{thm:mixing}, we first produce a vertex in each graph so that the numbers of first returns agree at every length. Throughout Sections~\ref{sec:markers}--\ref{sec:mixproof}
we fix a dimension isomorphism $h$ between primitive shifts of
positive entropy. Whenever we recode the two shifts by conjugacies
$\varphi_A$ and $\varphi_B$, we continue to denote the resulting
map $\varphi_{B*}h\varphi_{A*}^{-1}$ by $h$. The following
example illustrates the difficulty in passing from a matching
of returns to a conjugacy.

\begin{example}\label{ex:labels}
Let $A=UV$ and $B=VU$, where $U=\begin{pmatrix}1&0\\0&2\end{pmatrix}$ and $V=\begin{pmatrix}0&1\\1&1\end{pmatrix}$. Ordering the vertices as $p,y$ and labeling parallel edges by $0$ and $1$, the graphs of $A$ and $B$ are given, respectively, by
\[
\begin{tikzpicture}[>=stealth,baseline=-.6ex,
   every node/.style={font=\normalsize},line width=.48pt]
 \foreach \x/\i/\j in {0/y/p,5.5/p/y} {
  \begin{scope}[xshift=\x cm]
   \node (p) at (0,0) {$p$};
   \node (y) at (2.4,0) {$y$};
   \draw[->] (\i) -- node[above] {$0$} (\j);
   \draw[->] (\i) to[bend left=38] node[midway,auto]
       {$1$} (\j);
   \draw[->] (\j) to[bend left=38] (\i);
   \draw[->] (y) edge[loop above] node {$0$} (y);
   \draw[->] (y) edge[loop below] node {$1$} (y);
  \end{scope}
 }
\end{tikzpicture}
\]
In either graph, a first return to $p$ traversing $n$ loops
at $y$ is determined by a word of $n+1$ binary labels.
Thus, there are precisely $2^{n+1}$ first returns to $p$ of length $n+2$ in each graph.

Since the loops at $y$ are the same in both graphs, it is
tempting to match first returns by retaining these loops
and using the label of the last edge on the left to determine
the first edge on the right. However, to determine the image
of an edge leaving $p$, we would have to look ahead to the next visit to $p$, which may be arbitrarily far away. Thus, this matching cannot be implemented by a sliding block code, which only looks at a finite window.

Instead, observe that every edge leaving $y$ on the left
carries a label, while every edge entering $y$ on the right
requires one. Hence, we may simply retain the vertex
sequence and move each label one edge to the left.
The inverse moves each label one edge to the right, and
both rules make sense even on paths which never visit $p$.
This is precisely the bipartite code $\varphi$ associated
to $(U,V)$, since in \eqref{eq:code} the labels are
carried by the edges of $U$.

Thus, even though a matching implemented by a sliding block code exists from the bipartite code $\varphi$ associated to $(U,V)$, not every choice of matching arises from a conjugacy.

We can also see the role of the periodic points which never visit
$p$. On each of the two orbits of least period two passing through
$p$, the bipartite code takes the point starting at $p$ to the
point starting at $p$. On the full two-shift at $y$, however, it
acts as the shift, fixing both fixed points and rotating the orbit
of $01$. Thus $S_1=0$ and $G_2=1$, so that $s_2(h_U)=1$, with
the entire contribution coming from the orbit which avoids $p$.
\end{example}

In Example~\ref{ex:labels}, we counted first returns to $p$
by considering the paths in the graph obtained by deleting
$p$, together with the possible ways of entering and leaving
this graph. We now carry out the same computation for an
arbitrary timed graph.

\begin{definition}\label{def:first-return}
Fix a vertex $p$, called the \emph{mark}, and call the graph
obtained by deleting $p$ the \emph{exterior}. We let $T$ count
nonempty returns to $p$ by duration, and $H$ count the
\emph{first returns}, those with no intermediate visit to $p$.
\end{definition}

Ordering the vertices with $p$ first, we obtain the following
block decomposition of $M$, where each arrow in the diagram
represents the corresponding list of edges.
\[
 M=\begin{pmatrix}a&b\\c&C\end{pmatrix}
 \qquad\qquad
 \begin{tikzpicture}[>=stealth,baseline=(current bounding box.center),line width=.6pt]
   \node[circle,draw,inner sep=2pt] (p) at (0,0) {$p$};
   \node[rounded corners=2pt,draw,minimum height=.8cm,inner xsep=8pt] (s) at (3.2,0) {exterior};
   \draw[->,teal!65!black] (p) to[out=30,in=150]
       node[midway,above,inner sep=2.3pt,text=black] {$b$} (s);
   \draw[->,teal!65!black] (s) to[out=-150,in=-30]
       node[midway,below,inner sep=2.3pt,text=black] {$c$} (p);
   \draw[->] (p) to[out=145,in=215,looseness=6]
       node[midway,left,inner sep=2pt] {$a$} (p);
   \draw[->] (s) to[out=18,in=-18,looseness=3.2]
       node[midway,right,inner sep=2pt] {$C$} (s);
 \end{tikzpicture}
\]
We call an edge joining the mark to an exterior vertex, in either
direction, a \emph{leg}. Thus $b$ counts departures from the mark
and $c$ counts arrivals at the mark.
A first return is either a loop at $p$ or a departure along $b$
followed by an exterior walk and an arrival along $c$. Since each
return decomposes uniquely into first returns, we obtain the first
two identities below. The last follows since the Schur complement
of $I-C$ in $I-M$ is $1-H$.
\begin{equation}\label{eq:first-return-prelim}
 H=a+b(I-C)^{-1}c,\qquad 1+T=(1-H)^{-1},\qquad
 \det(I-M)=(1-H)\det(I-C).
\end{equation}

For instance, in Example~\ref{ex:labels} we have $a=0$ and $C=2t$
in both graphs, whereas $b=t,c=2t$ in the first and $b=2t,c=t$
in the second. Hence, for both graphs we obtain
\[
       H=\frac{2t^2}{1-2t},\ \ \text{and} \ \ \det P=1-2t-2t^2.
\]

We describe moves on timed graphs where we combine edges, move cuts and split vertices. This allows us to compute the induced row maps in order to keep track of the prescribed dimension isomorphism.

In the diagrams heavier arrows indicate the changes, and reading
backwards gives the inverse recoding. In moves~\ref{move:successors}--\ref{move:eliminate}
a pair of labels denotes one edge. The labels and elapsed time
recover both the original path and the origin. We write $a,b_s,c_s$
for the durations of $e,h_s,g_s$, respectively, and $M_{i\bullet},M_{\bullet j}$ for row $i$ and column $j$ of $M$.

For the first two moves we select edges from $i$ to $j\ne i$,
putting $f=\sum_e t^{a(e)}$ over these edges and $E=I+fe_{ij}$.
In both moves we remove each selected edge $e$ from $i$
to $j$, replacing it by a new edge for each path $eh$
with $h$ leaving $j$, or for each path $ge$ with $g$
entering $i$, respectively, and retaining all other edges. The following two moves correspond to the positive shears of Boyle and Wagoner
\cite[Lemmas~3.3, 3.6 and equations (5.11)--(5.14)]{BW},
\cite[p.~60]{KRW97}.

\begingroup
\tikzset{
 move/.style={x=1cm,y=1cm,>=stealth,baseline=(current bounding box.center),
              line width=.5pt},
 point/.style={inner sep=1.6pt,font=\normalsize},
 retained/.style={midway,fill=white,inner sep=1pt,font=\small},
 edgetext/.style={midway,inner sep=1pt,font=\small},
 changed/.style={->,draw=teal!65!black,line width=.83pt},
 same/.style={->,draw=black!80}
}
\begin{enumerate}[label=\normalfont(\arabic*),ref=(\arabic*),leftmargin=2.05em,itemsep=.75em]
\item\label{move:successors} \emph{Group with successors.}
We replace $e$ by the edges $eh_s$, retaining each $h_s$ as an
edge out of $j$.
\[
\begin{tikzpicture}[move]
 \foreach \x/\n in {0/a,6.45/b}{
  \begin{scope}[xshift=\x cm]
   \node[point] (i\n) at (0,0) {$i$};
   \node[point] (j\n) at (2.12,0) {$j$};
   \node[point] (u\n) at (4.42,.60) {$y_1$};
   \node[point] (v\n) at (4.42,-.60) {$y_2$};
   \draw[same] (j\n) -- node[retained] {$h_1$} (u\n);
   \draw[same] (j\n) -- node[retained] {$h_2$} (v\n);
  \end{scope}}
 \draw[changed] (ia) -- node[edgetext,above] {$e$} (ja);
 \node at (5.45,0) {$\longmapsto$};
 \draw[changed] (ib) .. controls +(1.0,1.04) and +(-1.7,.35) ..
                  node[edgetext,above] {$e h_1\ (a+b_1)$} (ub);
 \draw[changed] (ib) .. controls +(1.0,-1.04) and +(-1.7,-.35) ..
                  node[edgetext,below] {$e h_2\ (a+b_2)$} (vb);
\end{tikzpicture}
\]
If a past ends in $e$, we lose the cut at $j$ and cut after the
next edge instead. Partitioning the futures gives
$\sum_{h:j\to y}t^{a(h)}[y]=[j]$ since the exits at $j$ are
unchanged. Thus, only row $i$ changes and
\[
 M'_{i\bullet}=M_{i\bullet}-fe_j^{\mathsf T}+fM_{j\bullet},
 \qquad P'=EP,\qquad [v]\longmapsto[v].
\]

\item\label{move:predecessors} \emph{Group with predecessors.}
Here we replace $e$ by the edges $g_se$, retaining each $g_s$ as
an edge entering $i$.
\[
\begin{tikzpicture}[move]
 \foreach \x/\n in {0/a,6.45/b}{
  \begin{scope}[xshift=\x cm]
   \node[point] (u\n) at (0,.60) {$x_1$};
   \node[point] (v\n) at (0,-.60) {$x_2$};
   \node[point] (i\n) at (2.30,0) {$i$};
   \node[point] (j\n) at (4.42,0) {$j$};
   \draw[same] (u\n) -- node[retained] {$g_1$} (i\n);
   \draw[same] (v\n) -- node[retained] {$g_2$} (i\n);
  \end{scope}}
 \draw[changed] (ia) -- node[edgetext,above] {$e$} (ja);
 \node at (5.45,0) {$\longmapsto$};
 \draw[changed] (ub) .. controls +(1.7,.35) and +(-1.0,1.04) ..
                   node[edgetext,above] {$g_1 e\ (c_1+a)$} (jb);
 \draw[changed] (vb) .. controls +(1.7,-.35) and +(-1.0,-1.04) ..
                   node[edgetext,below] {$g_2 e\ (c_2+a)$} (jb);
\end{tikzpicture}
\]
In this case, among the old futures at $i$, those beginning with a
selected edge $e$ are read at $j$ after $a(e)$ units of time.
Together they contribute $f[j]$ in addition to the new futures at
$i$, which accounts for the right multiplication by $E$ below.
\[
 M'_{\bullet j}=M_{\bullet j}-fe_i+M_{\bullet i}f,
 \qquad P'=PE,\qquad [v]\longmapsto[vE].
\]

\item\label{move:eliminate} \emph{Eliminate or insert a loopless vertex.}
We replace each pair $g_rh_s$ through $p$ by an edge of duration
$c_r+b_s$. With a single entrance and exit the inverse is subdivision.
\[
\begin{tikzpicture}[move]
 \node[point] (p) at (2.21,0) {$p$};
 \foreach \j/\h in {1/.63,2/-.63}{
   \node[point] (l\j) at (0,\h) {$x_{\j}$};
   \node[point] (r\j) at (4.42,\h) {$y_{\j}$};
   \node[point] (u\j) at (6.45,\h) {$x_{\j}$};
   \node[point] (v\j) at (10.87,\h) {$y_{\j}$};}
 \draw[changed] (l1) -- node[edgetext,above] {$g_1$} (p);
 \draw[changed] (l2) -- node[edgetext,below] {$g_2$} (p);
 \draw[changed] (p) -- node[edgetext,above] {$h_1$} (r1);
 \draw[changed] (p) -- node[edgetext,below] {$h_2$} (r2);
 \node at (5.45,0) {$\longmapsto$};
 \draw[changed] (u1) -- node[edgetext,above] {$g_1h_1$} (v1);
 \draw[changed] (u2) -- node[edgetext,below] {$g_2h_2$} (v2);
 \draw[changed] (u1) -- node[font=\small,pos=.23,below=1pt] {$g_1h_2$} (v2);
 \draw[changed] (u2) -- node[font=\small,pos=.77,below=1pt] {$g_2h_1$} (v1);
\end{tikzpicture}
\]
Ordering $p$ last and writing $u,v$ for its entrance column and
exit row gives
\[
 M=\begin{pmatrix}M_0&u\\v&0\end{pmatrix}
 \longmapsto M_0+uv,\qquad [(w,z)]\longmapsto[w+zv].
\]

\item\label{move:cut} \emph{Move a cut.}
Provided the nonloop exits have duration at least two, we can
delay each visit to $p$ by one unit. This increases each nonloop entrance duration to $p$ by one, decreases each nonloop exit duration from $p$ by one and preserves all loop durations.
\[
\begin{tikzpicture}[move]
 \foreach \x/\n in {0/a,6.45/b}{
  \begin{scope}[xshift=\x cm]
   \node[point] (i\n) at (0,0) {$i$};
   \node[point] (p\n) at (2.21,0) {$p$};
   \node[point] (j\n) at (4.42,0) {$j$};
   \draw[same] (p\n) edge[loop above,looseness=6] node[font=\small,above] {$t^c$} (p\n);
  \end{scope}}
 \draw[changed] (ia) -- node[edgetext,above] {$t^a$} (pa);
 \draw[changed] (pa) -- node[edgetext,above] {$t^b$} (ja);
 \node at (5.45,0) {$\longmapsto$};
 \draw[changed] (ib) -- node[edgetext,above] {$t^{a+1}$} (pb);
 \draw[changed] (pb) -- node[edgetext,above] {$t^{b-1}$} (jb);
\end{tikzpicture}
\]
Since the old cut precedes the new one by one unit, we have
\[
 D=I+(t-1)e_{pp},\qquad PD=DP',\qquad
 [v]\mapsto[vD],\qquad [p]_{\rm old}\mapsto t[p]_{\rm new}.
\]
More generally, we may delay every visit to $p$ by
$s\geq1$ units of time, provided that every nonloop edge
leaving $p$ has duration greater than $s$. In the diagram
above, this amounts to replacing the durations $a$ and $b$
by $a+s$ and $b-s$, respectively, leaving the duration
$c$ of the loop unchanged.

In Example~\ref{ex:labels} we could undo the rotation on the
two-shift at $y$ by delaying the target cut at $y$ by one unit,
except that the edge from $y$ to $p$ would then have duration
zero. In Section~\ref{sec:separation} we will arrange for the
legs to be long enough to allow such changes of cut.

\item\label{move:out} \emph{Split by exits (out-splitting).}
We partition the exits at $p$ into two subsets, introducing one copy $p_s$ for each part and duplicating each entrance. The next edge determines
the copy.
\[
\begin{tikzpicture}[move]
 \node[point] (x) at (0,0) {$x$};
 \node[point] (p) at (2.21,0) {$p$};
 \node[point] (xx) at (6.45,0) {$x$};
 \foreach \j/\h in {1/.54,2/-.54}{
   \node[point] (y\j) at (4.42,\h) {$y_{\j}$};
   \node[point] (p\j) at (8.66,\h) {$p_{\j}$};
   \node[point] (z\j) at (10.87,\h) {$y_{\j}$};}
 \draw[changed] (x) -- node[edgetext,above] {$g$} (p);
 \draw[same] (p) -- node[edgetext,above] {$h_1$} (y1);
 \draw[same] (p) -- node[edgetext,below] {$h_2$} (y2);
 \node at (5.45,0) {$\longmapsto$};
 \draw[changed] (xx) -- node[edgetext,above] {$g_1$} (p1);
 \draw[changed] (xx) -- node[edgetext,below] {$g_2$} (p2);
 \draw[same] (p1) -- node[edgetext,above] {$h_1$} (z1);
 \draw[same] (p2) -- node[edgetext,below] {$h_2$} (z2);
\end{tikzpicture}
\]
An old loop in part $s$ runs from $p_s$ to every $p_j$ with its
original duration. Partitioning the futures accordingly gives the map
\[
         [p]\longmapsto\sum_s[p_s],\qquad
         [i]\longmapsto[i]\quad(i\ne p).
\]
The inverse code forgets the copy indices. However, the
futures at $p_s$ correspond precisely to those futures at
$p$ whose first edge belongs to the set $E_s$ of exits
assigned to $p_s$. Thus the inverse on row classes fixes
$[i]$ for $i\ne p$ and satisfies
\[
 [p_s]\longmapsto\sum_j\sum_{\substack{e\in E_s\\e\colon p\to j}}
                            t^{a(e)}[j],
\]
where the terminal vertex $j$ is taken in the original graph.
Summing over $s$ gives $[p]$. Conversely, applying the forward
map to this sum for a fixed $s$ gives the relation at $p_s$,
since each old loop in $E_s$ gives an edge to every copy.

\item\label{move:in} \emph{Split by entrances (in-splitting).}
Partitioning the entrances at $p$ into two subsets and duplicating the exits instead, we let the preceding edge determine the copy.
\[
\begin{tikzpicture}[move]
 \node[point] (y) at (4.42,0) {$y$};
 \node[point] (p) at (2.21,0) {$p$};
 \node[point] (yy) at (10.87,0) {$y$};
 \foreach \j/\h in {1/.54,2/-.54}{
   \node[point] (x\j) at (0,\h) {$x_{\j}$};
   \node[point] (p\j) at (8.66,\h) {$p_{\j}$};
   \node[point] (z\j) at (6.45,\h) {$x_{\j}$};}
 \draw[same] (x1) -- node[edgetext,above] {$g_1$} (p);
 \draw[same] (x2) -- node[edgetext,below] {$g_2$} (p);
 \draw[changed] (p) -- node[edgetext,above] {$h$} (y);
 \node at (5.45,0) {$\longmapsto$};
 \draw[same] (z1) -- node[edgetext,above] {$g_1$} (p1);
 \draw[same] (z2) -- node[edgetext,below] {$g_2$} (p2);
 \draw[changed] (p1) -- node[edgetext,above] {$h_1$} (yy);
 \draw[changed] (p2) -- node[edgetext,below] {$h_2$} (yy);
\end{tikzpicture}
\]
Thus, an old loop in part $s$ gives an edge from every $p_j$ to
$p_s$. As all the copies have the same exit row, their classes
agree, so that the map
\[
        [p]\longmapsto[p_s]\quad\text{for any }s,\qquad
        [i]\longmapsto[i]\quad(i\ne p),
\]
is well-defined. The inverse of this map simply forgets the copy indices.
\end{enumerate}
\endgroup

\begin{remark}
We could in fact dispense with the first two moves, as
each can be obtained by a splitting followed by an
elimination. We have chosen to single them out since
they correspond precisely to elementary row and column
additions on the presentation matrix, a fact which will
play a central role in Section~\ref{sec:positive}.

Indeed, to obtain move~\ref{move:successors}, we in-split
$j$, assigning the selected edges to a new copy of $j$.
Since every old loop at $j$ enters the other copy, the
new copy is loopless and can be eliminated by
move~\ref{move:eliminate}. As the two copies represent
the same class in the dimension module, the resulting
map on row classes is the identity.

Dually, to obtain move~\ref{move:predecessors}, we out-split
$i$, assigning the selected edges to a new copy of $i$.
Since its only exits are the selected edges to $j$, we
may eliminate this copy, whose class is $f[j]$, giving
$[i]\mapsto[i]+f[j]$. In either splitting, an empty
complementary part can be retained as a source or sink
and subsequently trimmed.
\end{remark}

We will often want to group several edges with their successors,
or several edges with their predecessors, in one move. To this
end, let $F$ count the selected edges by their endpoints and
durations. Suppose that $0\le F\le M$ coefficientwise and
$F^2=0$. Since all the coefficients are nonnegative, the latter
condition simply says that no two of the selected edges can be
consecutive. Thus, either move~\ref{move:successors} or
move~\ref{move:predecessors} can be applied simultaneously to
all the selected edges. Putting $E=I+F$, we obtain
\begin{equation}\label{eq:positive}
 \begin{array}{c|c|c}
 \text{Group each selected edge with}&
 \text{new presentation}&\text{map on rows}\\ \hline
 \text{its successor}&EP&[v]\longmapsto[v]\\
 \text{its predecessor}&PE&[v]\longmapsto[vE].
 \end{array}
\end{equation}
Indeed, the sets of initial and terminal vertices of the selected
edges are disjoint, so the elementary matrices for the individual
pairs of endpoints multiply to $I+F$. This is the generalized
positive shear of Boyle and Wagoner
\cite[(3.5), Lemmas~3.6--3.7 and Proposition~5.14]{BW}.

A frequent use of move~\ref{move:successors} will be to follow
all departures from a vertex $x$ until they first return to $x$
or reach a prescribed duration. At each stage we group each
unfinished path, now a single edge from $x$ to a vertex other
than $x$, with all its possible successors. Since each grouping
increases the duration by at least one, this takes only finitely
many moves. We call this \emph{expanding from} $x$. Similarly,
we may \emph{expand backwards into} $x$ by grouping arrivals
with their predecessors.

Recall that if $P=I-M$ is the presentation matrix of a
timed graph with marked vertex $p$, then the series
counting returns to $p$ is given by $1+T=e_p^{\mathsf T}P^{-1}e_p$. Thus, in comparing the return series of two marked graphs, it is natural to keep track of both the row and the column corresponding to the marked vertex. While the row class
$[e_p^{\mathsf T}]$ describes the possible futures at $p$,
the corresponding row class for the reversed graph describes
the possible pasts at $p$. Since the reversed graph has
presentation matrix $P^{\mathsf T}$, transposing the latter
gives a column class for $P$.

\begin{definition}\label{def:two-marked-classes}
For a presentation $P$ of size $d$ we let
$D^\vee(P)=\Z[t]^{d\times1}/P\Z[t]^{d\times1}$.
The \emph{marked row} and \emph{marked column} at $p$ are the
classes $[e_p^{\mathsf T}]\in D(P)$ and $[e_p]\in D^\vee(P)$,
respectively. If $PX=YQ$ is a lift of $h\colon D(P)\to D(Q)$,
then $Y$ sends columns of relations for $Q$ to columns of
relations for $P$. We thus obtain the \emph{dual} map
\[
 h^\vee\colon D^\vee(Q)\longrightarrow D^\vee(P),\qquad
 h^\vee[z]=[Yz].
\]
\end{definition}

By Lemma~\ref{lem:maps}, changing the lift replaces $Y$ by
$Y+PT$, so this map depends only on $h$. Multiplying lifts
gives $(h'\circ h)^\vee=h^\vee\circ(h')^\vee$.

We would like to choose the lift so that the marked row and
column correspond before passing to the quotients. The only compatibility we need for these two choices is precisely
the equality of the return counts.

\begin{lemma}\label{pointed}\label{lem:two-marked-classes}
Let $P,Q$ be the presentation matrices of two marked timed
graphs presenting mixing shifts, and let $e_P,e_Q$ be the
coordinate columns of their marks. An isomorphism
$h\colon D(P)\to D(Q)$ admits a lift $PX=YQ$ satisfying
\begin{equation}\label{eq:pointed}
       e_P^{\mathsf T}X=e_Q^{\mathsf T},\qquad Ye_Q=e_P
\end{equation}
if and only if $h$ takes the marked row to the marked row,
$h^\vee$ takes the marked column to the marked column, and
the two first-return series agree. This property is preserved
under composition and inversion.
\end{lemma}
\begin{proof}
Choose any lift $PX=YQ$. The two marked classes correspond
under $h$ and $h^{\vee}$ exactly when there are a polynomial row $u$ and a polynomial column $v$ with
\[
 e_P^{\mathsf T}X-e_Q^{\mathsf T}=uQ,\qquad Ye_Q-e_P=Pv.
\]
Since we have $XQ^{-1}=P^{-1}Y$, we get that
\[
 \begin{aligned}
 ue_Q-e_P^{\mathsf T}v
 = (e_P^{\mathsf T}X-e_Q^{\mathsf T})Q^{-1}e_Q
     -e_P^{\mathsf T}P^{-1}(Ye_Q-e_P)
 = e_P^{\mathsf T}P^{-1}e_P-e_Q^{\mathsf T}Q^{-1}e_Q .
 \end{aligned}
\]
By equation \eqref{eq:first-return-prelim}, this vanishes exactly when the first-return series agree. In particular, equation \eqref{eq:pointed} gives both assertions by taking $u=v=0$.

Conversely, if the first-return series agree, we have that $ue_Q=e_P^{\mathsf T}v$, and, because of this, we may take a matrix $K$ with marked row $u$, marked column $v$ and zeros elsewhere. Then, $(X-KQ,Y-PK)$ is a lift of the same map by
Lemma~\ref{lem:maps} and satisfies equation \eqref{eq:pointed}.
The last assertion then follows since the conditions on the classes
and series are preserved under composition and inversion.
\end{proof}

We now explain which of our moves allow us to retain equation
\eqref{eq:pointed} once the marks have been chosen. By
Lemma~\ref{pointed}, it suffices to exhibit, for each such
move, a lift satisfying equation \eqref{eq:pointed}, as the same
will then hold for their inverses and compositions.

We may group two consecutive edges provided that the
vertex at which they meet is not the mark. Indeed, in
the notation of equation \eqref{eq:positive}, the lifts for
moves~\ref{move:successors} and~\ref{move:predecessors}
are $(I,E^{-1})$ and $(E,I)$, respectively. In the first
case no selected edge ends at the mark, while in the
second no selected edge starts there. Thus, writing
$E=I+F$, we have $E^{-1}e_P=(I-F)e_P=e_P$ and $e_P^{\mathsf T}E=e_P^{\mathsf T}(I+F)=e_P^{\mathsf T}$, respectively.

We may also eliminate an exterior vertex or move the
cut at such a vertex. Indeed, in the notation of
move~\ref{move:eliminate}, a lift for the elimination
is given by $X=\binom{I}{v}$ and $Y=\binom{I}{0}$. Since the eliminated vertex is distinct from the mark, the marked row of $X$ and the marked column of $Y$ are unchanged. Similarly, the lift $(D,D)$ for move~\ref{move:cut} satisfies equation \eqref{eq:pointed}, since the diagonal entry of $D$ at the mark is one.

Finally, suppose we out-split an exterior vertex by
move~\ref{move:out}. Let $U_{ij}=1$ if $j$ is a copy
of $i$ and zero otherwise, regarding each unsplit vertex
as its own copy. Let $V_{ji}$ count, by duration, the
exits assigned to the copy $j$ which originally ended
at $i$. The old and new timed adjacency matrices are
then $UV$ and $VU$, respectively, so that $(I-UV)U=U(I-VU)$. Thus $(U,U)$ is a lift, and since the mark has a single copy, we have $e_P^{\mathsf T}U=e_Q^{\mathsf T}$ and $Ue_Q=e_P$. For an in-splitting by move~\ref{move:in}, reversing the edges and transposing the above identity gives the lift $(U^{\mathsf T},U^{\mathsf T})$ for the inverse move, and the conclusion follows from Lemma~\ref{pointed}.

To obtain exact agreement of the return counts, the idea
is to introduce the marks as new vertices by applying
move~\ref{move:eliminate} in reverse. By
Lemma~\ref{lem:stationary}, up to a power of the shift,
our prescribed dimension isomorphism is given by a
positive integral matrix $R$ satisfying $AR=RB$.

We will use a column of $R$ to prescribe the multiplicities
of the edges entering the first mark and a row of $R$
to prescribe the multiplicities of the edges leaving the
second mark. We will see that this allows us to arrange
for the marked classes to correspond, while equality of
the return counts will follow from the identities
$A^nR=RB^n$ for $n\geq0$.

\begin{lemma}\label{lem:markers}
Let $A,B$ be primitive with Perron value $\lambda>1$, and let
$h\colon D_A\to D_B$ be a dimension isomorphism.
For every $L_0$ we can recode $X_A$ and $X_B$ by conjugacies
$\varphi_A$ and $\varphi_B$ to timed graphs with respective
marks $p_A,p_B$ so that
\begin{enumerate}
\item the map $(\varphi_B)_*h(\varphi_A)_*^{-1}$ takes the
marked row at $p_A$ to that at $p_B$, and its dual takes
the marked column at $p_B$ to that at $p_A$,

\item the marks have a common first-return series $H$ of
order greater than $L_0$,

\item the subdivisions of the two exteriors have
primitive adjacency matrices $C^{(A)},C^{(B)}$ satisfying $\det(I-tC^{(A)})=\det(I-tC^{(B)})$, with common Perron value $1<\mu<\lambda$, and each exterior contains at least $\min\{2,a_j(A)\}$ orbits of every least
period $j\geq1$.
\end{enumerate}

Moreover, in each graph we may arrange for an exterior
vertex $v$ to have precisely the same entrances and exits
as the mark $p$, with the same multiplicities and durations.
More explicitly, for some common $k\geq1$, ordering $p$
and $v$ first, the timed adjacency matrix of either graph
is of the form
\begin{equation}\label{eq:mark-and-v}
              \begin{pmatrix}
                0&0&t^ku_0\\
                0&0&t^ku_0\\
                t^kw_0&t^kw_0&tE
              \end{pmatrix},
\end{equation}
where $u_0$ and $w_0$ are a nonzero nonnegative integral
row and column, respectively, and $E$ is the adjacency
matrix of a primitive graph of positive entropy.
\end{lemma}

\begin{proof}
We first choose the vertices $s$ and $z$ in such a way
that we can find arbitrarily many paths of a prescribed
sufficiently large length ending at $s$ or beginning at
$z$, respectively, without intermediate visits to these
vertices.

On either side, writing $X$ for the corresponding shift,
it follows from \cite[Lemma~3.1]{BBGBorel}, applied with
$\varepsilon=\frac12\log\lambda$, that $X$ contains a
proper mixing SFT $Y$ of positive entropy. Choose $m$
sufficiently large so that $Y$ is determined by its
allowed words of length $m$ and some word of length $m$
in $X$ does not occur in $Y$.

Passing to the presentation of $X$ whose vertices are
words of length $m$ and whose edges are words of length
$m+1$, the vertices and edges occurring in $Y$ form a
primitive subgraph of positive entropy which misses at
least one vertex. This change of presentation is obtained
by $m$ successive rounds of out-splitting, using
move~\ref{move:out}, where in each round we distinguish
the outgoing edges at every vertex.

Denote the resulting subgraphs in the two graphs by
$P_A$ and $P_B$, respectively. By strong connectivity,
there is an edge leaving $P_A$ and an edge entering
$P_B$, which we denote by
\[
       x\xrightarrow{g_A}s,\qquad
       z\xrightarrow{g_B}y,
\]
where $x$ belongs to $P_A$, $y$ belongs to $P_B$, and
$s$ and $z$ lie outside the respective subgraphs.

By move~\ref{move:in}, we in-split $s$, assigning $g_A$
to its own copy, which we continue to denote by $s$.
Similarly, by move~\ref{move:out}, we out-split $z$,
assigning $g_B$ to its own copy, which we continue to
denote by $z$. We omit either splitting if unnecessary.
Thus, we may now assume that $g_A$ is the unique entrance
to $s$ and that $g_B$ is the unique exit from $z$, while
both $P_A$ and $P_B$ remain unchanged.

Retaining the notation $A,B,h$ for the recoded data,
by Lemma~\ref{lem:stationary} we may write $h=t^qh_R$,
where $R>0$ and $AR=RB$. Since the shift induces
multiplication by $t^{-1}$, composing the recoding of
the second shift with $\sigma_B^q$ replaces $h$ by $t^{-q}h=h_R$.

To see how many paths we should choose on either side,
consider the $(s,z)$ entry of $A^nR=RB^n$, given by
\[
       \sum_i(A^n)_{si}R_{iz}
          =\sum_jR_{sj}(B^n)_{jz}.
\]
Suppose that for some $k\geq1$ we can choose $R_{iz}$
paths of length $2k$ from each $i$ to $s$ in the graph
of $A$, and $R_{sj}$ paths of length $2k$ from $z$ to
each $j$ in the graph of $B$. The left hand side then
counts the closed paths of length $n+2k$ at $s$ whose
last $2k$ edges form one of the chosen paths. Similarly,
the right hand side counts the closed paths of length
$n+2k$ at $z$ whose first $2k$ edges form one of the
chosen paths.

We will choose two disjoint lists of paths of this kind
on each side. The first list will be used to introduce
the mark $p$, while the second will allow us to introduce
the additional vertex $v$ with precisely the same
entrances and exits as $p$.

For each vertex $i$ in the first graph, choose a simple
path from $i$ to $x$ of length $d_i$, taking the empty
path when $i=x$. Since the only entrance to $s$ is
from $x$, such a path cannot visit $s$ after leaving
$i$. Similarly, for each vertex $j$ in the second graph,
choose a simple path from $y$ to $j$ of length $d'_j$,
taking the empty path when $j=y$. Since the only exit
from $z$ is to $y$, such a path cannot visit $z$ before
reaching $j$.

We can now construct the required paths. Indeed, for
$L=2k$ consider paths of the form
\[
\begin{array}{ccccccc}
 i&\xrightarrow{\ d_i\ }&x
  &\xrightarrow{\ L-d_i-1\ }&x
  &\xrightarrow{\ g_A\ }&s\\[6pt]
 z&\xrightarrow{\ g_B\ }&y
  &\xrightarrow{\ L-d'_j-1\ }&y
  &\xrightarrow{\ d'_j\ }&j,
\end{array}
\]
where the middle paths are arbitrary closed walks
in $P_A$ and $P_B$, respectively. In particular, none
of these paths has an intermediate visit to $s$ or $z$,
respectively.

Writing $P_A$ and $P_B$ also for their adjacency
matrices, choose $k\geq1$ sufficiently large so that,
with $L=2k$, we have
\[
           L>\max\{L_0,\max_i d_i,\max_j d'_j\}
\]
and
\begin{equation}\label{eq:marker-length-choice}
\begin{aligned}
 (P_A^{L-d_i-1})_{xx}&>2R_{iz}
                         &&\text{for every }i,\\
 (P_B^{L-d'_j-1})_{yy}&>2R_{sj}
                         &&\text{for every }j,\\
 a_n(P_A),a_n(P_B)&\geq2
                         &&\text{for every }n\geq L.
\end{aligned}
\end{equation}
This is possible by Perron--Frobenius convergence and
Lemma~\ref{lem:N}, since both $P_A$ and $P_B$ are
primitive of positive entropy.

In the first graph we choose two disjoint lists, each
consisting of $R_{iz}$ paths from each $i$ to $s$, and
in the second graph we choose two disjoint lists, each
consisting of $R_{sj}$ paths from $z$ to each $j$.
Here we require the paths to be distinct, although they
may share edges. The strict inequalities in equation
\eqref{eq:marker-length-choice} allow us to leave at least
one path from $x$ to $s$ and one from $z$ to $y$ outside
both lists.

We next turn the chosen paths into single edges.
In the first graph we apply move~\ref{move:predecessors}
to every nonloop edge entering $s$ of duration less
than $L$, grouping it with each of its predecessors.
We repeat this procedure until every nonloop edge
entering $s$ has duration $L$, leaving loops at $s$
unchanged throughout. Since the edges being grouped
all end at $s$, their predecessors are still edges
of duration one. Thus, at each stage the duration of
every edge being extended increases by one.

Consequently, the edges of duration $L$ entering $s$
correspond precisely to the original paths of length
$L$ ending at $s$ with no intermediate visit to $s$.
In particular, each of the paths in our two lists now
appears as a single edge. Similarly, in the second graph
we repeatedly apply move~\ref{move:successors} to every
nonloop edge leaving $z$ of duration less than $L$,
grouping it with each of its successors, until every
nonloop edge leaving $z$ has duration $L$.

We now use the first list on either side to introduce
our marks $p_A$ and $p_B$ by applying the inverse of
move~\ref{move:eliminate} once in each graph, as follows,
with durations above the arrows and multiplicities below.
\[
\begin{array}{ccc}
 i\xrightarrow[\quad R_{iz}\quad]{2k}s
 &\quad\longmapsto\quad&
 i\xrightarrow[\quad R_{iz}\quad]{k}p_A
  \xrightarrow[\quad 1\quad]{k}s\\[12pt]
 z\xrightarrow[\quad R_{sj}\quad]{2k}j
 &\quad\longmapsto\quad&
 z\xrightarrow[\quad 1\quad]{k}p_B
  \xrightarrow[\quad R_{sj}\quad]{k}j.
\end{array}
\]
Here all the selected edges in the first graph share
the same second half, while all the selected edges in
the second graph share the same first half. We retain
the labels of the selected edges on the other halves,
leaving all remaining edges unchanged. Since $p_A$
has a unique exit and $p_B$ has a unique entrance,
eliminating either vertex recovers precisely the edges
we started with.

To verify that the marked classes correspond, recall
that in move~\ref{move:predecessors}, applied to edges
from $i$ to $s$ with $i\ne s$, the only row generator
which changes is $[e_i^{\mathsf T}]$, while the dual
map is the identity on columns. Consequently, throughout
the expansion into $s$, the row class $[e_s^{\mathsf T}]$
and all column classes remain unchanged.

Similarly, in move~\ref{move:successors}, applied to
edges from $z$ to $j$ with $j\ne z$, the row map is
the identity, while the only column generator which
changes is $[e_j]$. Hence, throughout the expansion
from $z$, the column class $[e_z]$ and all row classes
remain unchanged.

In view of these observations, we may carry out the
following calculations in the coordinates before
the expansions. Since the only exit from $p_A$ is an
edge of duration $k$ to $s$, the marked row at $p_A$
is $t^k[e_s^{\mathsf T}]$. On the other hand, for each
$j$ there are precisely $R_{sj}$ edges of duration $k$
from $p_B$ to $j$. Thus, the marked row at $p_B$ is
\[
 \sum_j R_{sj}t^k[e_j^{\mathsf T}]
 =t^k[e_s^{\mathsf T}R]
 =h_R\bigl(t^k[e_s^{\mathsf T}]\bigr).
\]

Similarly, since the only entrance to $p_B$ is an edge
of duration $k$ from $z$, the marked column at $p_B$
is $t^k[e_z]$. On the other hand, for each $i$ there
are precisely $R_{iz}$ edges of duration $k$ from $i$
to $p_A$. Hence, the marked column at $p_A$ is
\[
 \sum_i R_{iz}t^k[e_i]
 =t^k[Re_z]
 =h_R^\vee\bigl(t^k[e_z]\bigr),
\]
where the last equality follows from the definition
of the dual map, since $(I-tA)R=R(I-tB)$.

We now count all nonempty returns to $p_A$, allowing
intermediate visits to $p_A$. A return of duration
$2k+n$ consists of the unique edge from $p_A$ to $s$,
a walk of duration $n$ from $s$ to some $i$, and one
of the $R_{iz}$ edges from $i$ to $p_A$.

To count the possible walks from $s$ to $i$, we collapse
each intermediate passage through $p_A$ by
move~\ref{move:eliminate}, preserving its duration.
This gives a bijection with the walks of duration $n$
from $s$ to $i$ in the graph immediately preceding the
insertion of $p_A$.

There are precisely $(A^n)_{si}$ such walks. Indeed,
the expansion into $s$ simply replaces the final
$\min\{\ell,L\}$ edges of each first return to $s$
of length $\ell$ by a single edge of the same total
duration, leaving the portion following the last
visit to $s$ unchanged.

Applying the same argument to the second graph,
where the expansion from $z$ groups the initial
edges of each first return to $z$, we obtain for
every $n\geq0$,
\begin{equation*}
\begin{aligned}
 [t^{2k+n}]T_A
 &=\sum_i(A^n)_{si}R_{iz}
   =(A^nR)_{sz} 
 &=(RB^n)_{sz}
   =\sum_jR_{sj}(B^n)_{jz}
   =[t^{2k+n}]T_B.
\end{aligned}
\end{equation*}
Since every return must traverse two edges of duration
$k$ incident to the mark, and $R_{sz}>0$, the shortest
return on either side has duration $2k>L_0$. Thus,
$T_A=T_B$, and by equation \eqref{eq:first-return-prelim}
both marks have the same first-return series $H$.

We now use the second list of edges in each graph.
Applying the inverse of move~\ref{move:eliminate} exactly
as we did for the first list, with $v_A$ and $v_B$ in
place of $p_A$ and $p_B$, respectively, we introduce
a new vertex in each exterior. Thus, in the first graph
we have $R_{iz}$ edges from each $i$ to $v_A$ and a
single edge from $v_A$ to $s$, while in the second graph
we have a single edge from $z$ to $v_B$ and $R_{sj}$
edges from $v_B$ to each $j$, all of duration $k$.

Finally, by repeated applications of the inverse of
move~\ref{move:eliminate} with a single entrance and
a single exit, we subdivide every edge incident to
neither $p$ nor $v$ into edges of duration one.
Since these moves and the insertion of $v$ take place
entirely within the exterior, they preserve both the
marked classes and the times of visits to the mark.

Denote by $E_A,E_B$ the ordinary graphs obtained by
deleting both $p$ and $v$ on the respective sides.
Writing $E$ also for the adjacency matrix of either
of these graphs, we obtain precisely equation
\eqref{eq:mark-and-v}, where $u_0$ and $w_0$ count
the exits from $p$ into $E$ and the entrances to $p$
from $E$, respectively.

We claim that $E_A$ is strongly connected. To see this,
it suffices to show that every vertex can both reach
and be reached from $s$. Recall that in expanding
backwards into $s$ by move~\ref{move:predecessors},
we only replaced edges entering $s$. Thus, for any
vertex $i$ of the graph of $A$, a simple path from $s$
to $i$ remains unchanged throughout the construction,
since it does not re-enter $s$.

Conversely, our chosen simple path from $i$ to $x$
does not pass through $s$ after leaving $i$, and hence
also remains unchanged. Moreover, we deliberately
left an edge of duration $L$ from $x$ to $s$ outside
both lists. Following our path from $i$ to $x$ by the
subdivision of this edge gives a path
\[
                 i\longrightarrow x\longrightarrow s
\]
entirely contained in $E_A$.

This proves strong connectivity, also for the subdivision
vertices, since each of them lies on a path between two
of the original vertices. The same argument with the
directions reversed applies to $E_B$. Since $E_A,E_B$
still contain $P_A,P_B$, respectively, both are primitive
of positive entropy.

Adjoining $v$ and subdividing its entrances and exits
into edges of duration one gives the ordinary subdivision
of the exterior of $p$. Since $v$ has both an entrance
from and an exit to $E$, this graph is again strongly
connected and contains $E$, so its adjacency matrix
is primitive with Perron value greater than one.

By equation \eqref{eq:first-return-prelim} and invariance of the
determinant under subdivision, we have
\[
\begin{aligned}
 \det(I-tC^{(A)})
    &=(1+T_A)\det(I-tA) 
    &=(1+T_B)\det(I-tB)
     =\det(I-tC^{(B)}).
\end{aligned}
\]
Thus, the two exteriors have a common Perron value $\mu$.
The full subdivided graphs are also strongly connected
and have Perron value $\lambda$, since all the recodings
were conjugacies. Deleting the mark and the intermediate
vertices of its legs strictly decreases the Perron value
by strict Perron comparison
\cite[p.~34, after Exercise~2.11.5]{BS}. Hence,
$1<\mu<\lambda$.

Every orbit visiting a mark has least period at least
$2k$, so all orbits of smaller least period remain
in the corresponding exterior. For $j\geq2k$,
the last condition in equation \eqref{eq:marker-length-choice}
guarantees two orbits of least period $j$ in each of
$P_A$ and $P_B$, and so also in the exteriors of
$p_A$ and $p_B$.
\end{proof}

\section{Matching the graphs through a finite duration}\label{sec:separation}
\runningtitle{Matching the graphs through a finite duration}

Let $h\colon D_A\to D_B$ be as in Lemma~\ref{lem:markers}. We apply the lemma with $L_0=3$, denoting either mark by $*$. The marked classes correspond and their first-return series
agree, so Lemma~\ref{pointed} gives a lift satisfying equation \eqref{eq:pointed}. Moreover, the exterior determinants agree, so by comparing coefficients of the zeta functions and applying the left equation \eqref{eq:zeta} inductively, we get that the two shifts have the same number of orbits of each least period avoiding $*$. We will use these two counts to make the timed adjacency matrices agree through a prescribed time degree $N$ (that is, modulo $t^{N+1}$), retaining enough freedom to make the sign-gyration vector of the transported map vanish through $N$ whenever $\Omega(h)=0$.

We would like to give each exterior vertex just one leg
from $*$ and one back, both of duration $\ell$. Adjoining
the two legs at the endpoints of an exterior walk of duration
$j$ then gives a first return of duration $2\ell+j$. In particular, we need at least as many first returns of duration $2\ell$ as there are exterior vertices, one for each empty walk at that vertex. To see how large we take $\ell$, we first compare the growth rates of the numbers of first returns and of
arbitrary returns to the mark.

\begin{proposition}\label{prop:return-growth}
Let $G$ be a timed graph with mark $p$ whose ordinary
subdivision has primitive adjacency matrix $A$. Suppose
that the exterior of $p$ is an ordinary graph with
primitive adjacency matrix $E$. Denote the Perron values
of $A$ and $E$ by $\lambda$ and $\mu$, respectively.
Then there are constants $c_H,c_T>0$ such that
\begin{equation}\label{eq:growth}
       [t^j]H\sim c_H\mu^j,\qquad
       [t^j]T\sim c_T\lambda^j.
\end{equation}
\end{proposition}

\begin{proof}
Recall that $H$ counts first returns to $p$, whereas
$T$ counts all nonempty returns to $p$. Thus, passing
to the ordinary subdivision of $G$, we have for all $j\geq1$ that $[t^j]T=(A^j)_{pp}$ and the second assertion follows immediately from Perron--Frobenius convergence.

To count first returns, write the timed adjacency
matrix of $G$, with $p$ listed first, as
\[
                  M=\begin{pmatrix}
                       a&b\\
                       c&tE
                     \end{pmatrix}.
\]
By equation \eqref{eq:first-return-prelim}, we have $H=a+b(I-tE)^{-1}c$. Writing $b=\sum_u b_ut^u$ and $c=\sum_v c_vt^v$,
we obtain, for all sufficiently large $j$ that,
\[
                 [t^j]H=\sum_{u,v}b_uE^{j-u-v}c_v.
\]
Since this is a finite sum, Perron--Frobenius
convergence gives
\[
 \begin{aligned}
 \lim_{j\to\infty}\mu^{-j}\cdot [t^j]H
   &=\sum_{u,v}\mu^{-u-v}b_ur_E\ell_E^{\T}c_v 
   &=b(\mu^{-1})r_E\ell_E^{\T}c(\mu^{-1})>0,
 \end{aligned}
\]
where the last inequality follows since the Perron
vectors $r_E$ and $\ell_E^{\T}$ are strictly positive and both $b$ and $c$ are nonzero.
\end{proof}

To apply Proposition~\ref{prop:return-growth} to the
graphs of Lemma~\ref{lem:markers}, we consider their
presentations obtained by subdividing the edges incident
to $v$ into edges of duration one. This leaves the two
return series at $*$ unchanged and gives precisely
$C^{(A)}$ and $C^{(B)}$ as the adjacency matrices of
the respective exteriors. Since $1<\mu<\lambda$, we define
\begin{equation*}
         \alpha=\frac12\left(\frac1\lambda+\frac1\mu\right),
\end{equation*}
so that $\alpha\mu<1<\alpha\lambda$. Thus, $H(\alpha)<\infty$, whereas $\alpha^j \cdot [t^j]T\to\infty$.
By assigning weight $\alpha^j$ to each path of
duration $j$, we can make the total weight of sufficiently
long exterior walks arbitrarily small, while the total
weight of returns to the mark of duration $j$ tends to
infinity.

\begin{definition}\label{def:weighted-norm}
Denote $\mathbb{Z}[[t]]$ the formal power series in $t$ with integer coefficients. For $f=\sum_{j\ge0} f_jt^j \in \mathbb{Z}[[t]]$, we write $\|f\|_\alpha=\sum_j |f_j|\alpha^j$ and define 
\[
 \mathcal A_\alpha=\{f\in\Z[[t]]:\|f\|_\alpha<\infty\}.
\]
For a matrix $M$ with values in $\mathbb{Z}[[t]]$, we put $\|M\|_\alpha=\sum_{i,j}\|M_{ij}\|_\alpha$. We also denote $[f]_{<q}=\sum_{j<q}f_jt^j$, $[f]_{\leq q}=\sum_{j\leq q}f_jt^j$ and $[f]_{\geq q}=\sum_{j\geq q}f_jt^j$ the appropriate truncations.
\end{definition}

We often omit the subscript $\alpha$. The norms above are
submultiplicative and invariant under transposition. Truncations converge in $\mathcal A_\alpha$, and if $\|f\|<\alpha^j$ then $[f]_{\le j}=0$, since a nonzero integer coefficient in this range up to $j$ contributes at least $\alpha^j$ to the norm.

We would like to recode our two marked graphs so that their timed adjacency matrices agree modulo $t^{N+1}$, while keeping the number of vertices independent of $N$. Recall that we have two counts at our disposal. The exteriors have the same number of orbits of each least period, and the marks have the same number of first returns of each duration. We will use the first count to pair the loops away from the mark and the second to pair the loops at the mark.

Suppose for the moment that every exterior edge of duration at most $N$ is a loop. If there were just one exterior vertex on each side, we could recover the numbers of loops of each duration through $N$ from the periodic orbit counts. Indeed, suppose we have already paired the loops of duration less than $j$. We have then also paired all the orbits of least period $j$ which traverse two or more loops in a single period, since each of these loops necessarily has duration less than $j$. The remaining orbits of least period $j$ are in bijection with the loops of duration $j$. Indeed, upon subdivision, each such loop becomes a directed cycle of length $j$ with its own disjoint set of intermediate vertices, and hence determines a unique orbit of least period $j$. Thus, equality of the orbit counts allows us to pair the loops of duration $j$ as well.

With more vertices the difficulty is that we can only concatenate loops at the same vertex. Our idea is to pair the
lists of loops at all but one vertex on either side. Subtracting the orbits accounted for by the paired lists will then leave us in precisely the same situation where we can automatically pair the number of loops at the last remaining vertices of each exterior.

Once we have paired the short exterior walks, we will arrange for each exterior vertex to have a unique entrance from $*$ and a unique exit to $*$ of a prescribed duration $\ell$. Thus, adjoining these two legs to an exterior walk of duration $j$ gives a first return to $*$ of duration $2\ell+j$.

We will arrange that, in the range duration $N$, every first return to $*$ is either obtained in this way or consists of a single loop at $*$. Since the two marks have the same numbers of first returns of each duration, pairing the exterior walks will therefore allow us to pair the loops at the marks on top of the pairing of loops in the exteriors achieved up to that point.

To pair all the lists of loops, except possibly at one vertex on each side, we will use the first returns to a single vertex $v$ in each exterior to make copies of the lists of loops at the other vertices of the opposite exterior. It is here that we make use of the last assertion of Lemma~\ref{lem:markers}. Indeed, the vertex $v$ in equation \eqref{eq:mark-and-v} has precisely the same entrances and exits as $*$, with the advantage that we are free to split $v$ while leaving the mark unchanged.

Denote by $E_A,E_B$ the ordinary graphs obtained by
deleting both $*$ and $v$ on the respective sides,
and write $E$ for either of these graphs as well as
its adjacency matrix. Recall that both graphs are
primitive of positive entropy.

\begin{lemma}\label{lem:count-at-v}
The number $f_j$ of first returns to $v$ of duration $j$ avoiding
$*$ is the same on both sides. We may fix an integer $J\geq3$
such that for $j\geq J$ and $E=E_A,E_B$ we have
\begin{equation}\label{eq:exterior-orbit-bounds}
       f_j\geq a_j(E)+j-1
\end{equation}
\end{lemma}

\begin{proof}
Put $F=\sum_{j\geq1}f_jt^j$. A first return to $v$ avoiding
$*$ has all its intermediate vertices in $E$. Since the
entrances and exits of $*$ and $v$ correspond with the same
multiplicities and durations, we may replace either or both
endpoints by $*$. Thus, for any pair of endpoints
in $\{*,v\}$, the nonempty paths between them with all
intermediate vertices in $E$ have generating series $F$.

Consider a first return to $*$. If it avoids $v$, it is counted
by $F$. Otherwise cut at its first visit to $v$. The initial
path from $*$ to $v$ is counted by $F$. The remaining path
runs from $v$ to $*$ without an intermediate visit to $*$.
Replacing its initial $v$ by $*$ gives a bijection with first
returns to $*$, even if the path visits $v$ again. Since we may concatenate any such pair,
\[
                    H=F+FH,\qquad F=\frac{H}{1+H}.
\]
In particular, as $H$ is common to both graphs, so is $F$. Writing $\nu>1$ for the Perron value of $E$, we have for $j\geq2k$ and $u_0,w_0$ as in equation \eqref{eq:mark-and-v},
\[
 f_j=u_0E^{j-2k}w_0\sim c\nu^j,\qquad
 a_j(E)\sim\frac{\nu^j}{j},
\]
by Perron--Frobenius convergence and Lemma~\ref{lem:N}. Here
$c>0$ since $u_0,w_0$ are nonzero and nonnegative. Thus
$(a_j(E)+j-1)/f_j\to0$ for each of the two graphs, as required.
\end{proof}

To see why we compare $f_j$ in each graph, recall that we would like to use the first returns to $v$ in the first exterior to copy the lists of loops at the vertices of $E_B$. Since each loop of duration $j$ to be copied accounts for a distinct orbit of least period $j$ in $E_B$, we will need at most $a_j(E_B)$ of the $f_j$ first returns of duration $j$ to $v$ in the first exterior. Thus, for $j\geq J$, equation \eqref{eq:exterior-orbit-bounds} leaves us with at least $j-1$ additional loops of duration $j$, which we will use to adjust the $j$-th coordinate of the sign-gyration vector. We will handle the finitely many smaller periods $j< J$ individually.

Fix $N\geq J$. We first decide which paths should become loops,
before making any further changes in the marked graphs.
Order the exterior vertices on each side, placing $v$ first. Inductively at vertex $i$, list the first returns to
$i$ of duration at most $N$ which avoid $*$ and all vertices
preceding $i$. Denote this list by $\mathcal L_i$ and regard
each of its paths as a loop at $i$. We call such a list of loops at one vertex a \emph{bouquet}.

Each exterior orbit of least period $j\leq N$ belongs to exactly one of these bouquets. Indeed, let $i$ be the smallest vertex in our ordering visited by the orbit. Cutting the periodic path at every visit to $i$ and nowhere else, we obtain a sequence of first returns to $i$, each of duration at most $j$. Since the orbit avoids every vertex preceding $i$, all these first returns belong to $\mathcal L_i$. Conversely, concatenating any sequence of paths in $\mathcal L_i$ gives a path in the exterior for which $i$ is the smallest vertex visited. Moreover, we recover the original sequence of paths by cutting at successive visits to $i$, since none of them visits $i$ in their interiors. This correspondence clearly preserves least periods.

It follows from definition that for $j\leq N$, the bouquet $\mathcal L_v$ has $f_j$ loops of duration $j$. Since $v$ comes first in our order, every other list consists of paths entirely in $E$. These other bouquets together account for precisely the $a_j(E)$ orbits of least period $j$ in $E$.

Suppose we wish to separate some of the loops in a bouquet and put them at a vertex of their own. While this clearly preserves the periodic orbits which use only the separated loops, we must also account for those which use both the loops we separate and those we leave behind. To this end, we make use of the loop removal construction of Boyle, Buzzi and G\'omez \cite[Lemma~5.1 and proof of Lemma~6.1]{BBGloops}. Partition the loops at $i$ into two lists $L$ and $G$. The idea is to out-split $i$ by move~\ref{move:out}, assigning the exits belonging to $G$ to a new vertex $w$ and retaining those belonging to $L$ at $i$. Since this duplicates entrances, each loop of $L$ now gives an edge from $i$ to each of $i$ and $w$, and similarly each loop of $G$ gives an edge from $w$ to each of $i$ and $w$.

By repeatedly applying move~\ref{move:successors}, first from $i$ and then from $w$, we can turn the first returns to $i$ of duration at most $N$ into loops, leaving the loops of $G$ at $w$ through duration $N$ untouched. Note that each first return to $i$ consists of one edge of $L$ followed by any number of edges of $G$.

We first describe the effect of this procedure on
the periodic orbit counts, postponing its implementation
in the marked graphs until we have provided the
necessary legs.

\begin{lemma}\label{lem:separate-bouquet}
Partition a bouquet into two lists $L$ and $G$. At the old
vertex take as loops the words of duration at most $N$ consisting
of one loop of $L$ followed by any number of loops of $G$.
Put $G$ at a new vertex. This preserves the number of orbits of
each least period $j\leq N$.
\end{lemma}

\begin{proof}
An orbit using only loops of $G$ is now read at the new vertex.
On any other orbit, cut just before every loop of $L$. Between
successive cuts we read one loop of $L$ followed by loops of
$G$, possibly none. If the orbit has least period $j\leq N$,
each piece has duration at most $j$, since the cut recurs
after $j$ steps. Conversely, concatenating the pieces recovers
the orbit, and the loops of $L$ recover the cuts. Thus, the least period is preserved in both directions.
\end{proof}

We call this procedure \emph{separating} $G$. Each word of the form $LG^a$ of duration at most $N$ is now a single loop at the
old vertex. Writing the same symbols for lists and their generating polynomials, we have
\begin{equation}\label{eq:bouquet-separation}
 L+G\quad\longmapsto\quad
 \left(L+LG+LG^2+\cdots,\,G\right)\pmod{t^{N+1}}.
\end{equation}
The term $L$ is particularly useful, since every loop
we did not select remains available at $i$. Thus, we
may choose disjoint lists in advance and separate them
one after the other.

We call a bouquet consisting of a single loop a
\emph{singleton}. If the loop has duration $j$, its
ordinary subdivision is a directed cycle of length $j$,
and hence carries precisely one orbit of least period
$j$. The advantage of separating such a loop is that
we can then rotate this orbit independently of the
other exterior orbits of least period at most $N$. We will
arrange for the nonloop exits from $w$ to have sufficient duration to perform the desired rotations. As we are working only through duration $N$, this needs to be done carefully because the vertex $w$ may still carry loops of duration greater than $N$.

We start with the periods below $J$, where we have no supply
of loops guaranteed by \eqref{eq:exterior-orbit-bounds}.
Write $q_j$ for the common number of exterior orbits of least
period $j$. By Lemma~\ref{lem:markers} we have
$q_j\geq\min\{2,a_j(A)\}$.

\begin{lemma}\label{lem:many-loops}
We may separate $q_j$ singletons of duration $j$ on each side
for $1\leq j<J$, leaving no loops of duration less than $J$
at the original vertices.
\end{lemma}

\begin{proof}
Proceed in order of increasing duration, including the bouquet
at $v$. Suppose we have dealt with all durations below $j$.
Each singleton already separated accounts for just one orbit,
of least period less than $j$. Thus, all $q_j$ orbits of least
period $j$ are still at their original vertices. Since there are no shorter loops left there, each of these orbits consists of a single loop of duration $j$ repeated.

Separate these $q_j$ loops one at a time by applying Lemma~\ref{lem:separate-bouquet}. At each separation, all the
other loops remain available, and every new loop at the old
vertex has duration at least $2j$, since it uses at least two
of the previous loops.
\end{proof}

In particular, each of the $f_j$ original loops at $v$ of
duration $J\leq j\leq N$ is still available, since we have
only separated shorter loops. We can now pair the singletons by duration. Denote the chosen vertices (according to Lemma \ref{lem:markers}, and after doing the procedure so far) on the two sides by $v_A,v_B$. We will copy at $v_A$ each list left at a vertex of $E_B$, and at $v_B$ each list left at a vertex of $E_A$. In pairing two lists we pair their loops by duration, so that reading the same words in paired loops also pairs their orbits. 

Once we have paired the bouquets remaining at $v_A$
and $v_B$, we will separate one further bouquet $G$
from each of them, choosing corresponding loops on
both sides. The freedom to prescribe the number of
loops of each duration in $G$ will allow us to adjust
the remaining coordinates of the sign-gyration vector
by a single application of move~\ref{move:cut} at the
vertex carrying $G$ on the second side.

\begin{lemma}\label{lem:match-bouquets}
Let $n_A,n_B$ be the numbers of vertices of $E_A,E_B$,
respectively. By separating bouquets at $v_A$ and $v_B$ we may
obtain
\[
               n=n_A+1+\sum_{j=1}^{J-1}q_j+n_B+1
\]
paired bouquets, including the singletons. Moreover, given any integers $0\leq g_j<j$ for $J\leq j\leq N$, we may arrange that one of these $n$ pairs of bouquets consists, on either side, of precisely $g_j$ loops of duration $j$ for each $J\leq j\leq N$, and no other loops of duration at most $N$.
\end{lemma}

\begin{proof}
For each vertex $w$ of $E_B$, write $m_j(w)$ for the number of loops of duration $j$ remaining at $w$. Recall that the bouquets indexed by the vertices of $E_B$ originally accounted for precisely the periodic orbits of $E_B$ of least period at most $N$.

By Lemma~\ref{lem:separate-bouquet}, each separation preserves the number of orbits of each least period through $N$. Since the singletons we have separated account only for orbits of least period less than $J$, the remaining bouquets still account for precisely $a_j(E_B)$ orbits of least period $j$ whenever $J\leq j\leq N$.

Each loop of duration $j$ in these bouquets determines
a distinct orbit of least period $j$, since its
subdivision is a directed cycle of length $j$. As
there may also be orbits of least period $j$ traversing
several shorter loops, we obtain for $J\leq j\leq N$ that
\[
             \sum_{w\in V(E_B)}m_j(w)\leq a_j(E_B)
\]
Moreover, all loops of duration less than $J$ have already been separated.

We now wish to produce, for each vertex $w$ of $E_B$,
a bouquet in the first exterior having precisely $m_j(w)$ loops of duration $j$ for every $J\leq j\leq N$. Recall that the original $f_j$ loops of duration $j$ at $v_A$ are still available. Thus, by equation \eqref{eq:exterior-orbit-bounds},
\[
 f_j-\sum_{w\in V(E_B)}m_j(w)
       \geq f_j-a_j(E_B)\geq j-1.
\]
Consequently, for each $w\in V(E_B)$ we may choose a list $G_w$ of loops at $v_A$ consisting of precisely $m_j(w)$ loops of duration $j$ for each $J\leq j\leq N$, with the lists for distinct vertices $w$ pairwise disjoint. Separate the lists $G_w$ from $v_A$ one at a time by moves~\ref{move:out} and~\ref{move:successors}, as in Lemma~\ref{lem:separate-bouquet}. Since each separation retains all unselected loops at $v_A$, the subsequent lists remain available, and at the end at least $j-1$ loops of each duration $J\leq j\leq N$ remain at $v_A$. By construction, the bouquet $G_w$ in the first exterior and the bouquet remaining at $w$ in the second exterior have precisely the same number of loops of each duration through $N$. We may therefore pair their loops by duration.

Interchanging the roles of $A$ and $B$, we similarly produce at $v_B$ a copy of each bouquet remaining at a vertex of $E_A$ and pair their loops by duration. Only the bouquets left at $v_A$ and $v_B$ remain to be paired. For each $j\leq N$ they account for equal numbers of orbits of least period $j$, since the two exteriors had equal counts and we have removed equal counts in the paired bouquets.

It remains to pair the loops at $v_A$ and $v_B$ by duration. To this end, we proceed by induction on $J\leq j\leq N$, recalling that neither vertex carries a loop of duration less than $J$.

Suppose we have already paired all loops of duration less than $j$. Any orbit of least period $j$ traversing two or more loops in a single period necessarily uses only loops of duration less than $j$. Thus, replacing each of these loops by its partner gives a bijection between such orbits at $v_A$ and $v_B$.

Since the two bouquets account for the same number of orbits of least period $j$, they must also have the same number of orbits traversing a single loop in one period. These are in bijection with the loops of duration $j$, so we may pair the latter as well. This completes the induction.

Finally, recall that we have retained at least $j-1$ loops of each duration $J\leq j\leq N$ at both $v_A$ and $v_B$. Thus, given the prescribed integers $0\leq g_j<j$, we may select $g_j$ pairs of loops of duration $j$ for each $J\leq j\leq N$. On either side, denote the list of all selected loops by $G$ and the list of remaining loops by $L$.

We separate $G$ as a single bouquet on each side by moves~\ref{move:out} and~\ref{move:successors}, as in Lemma~\ref{lem:separate-bouquet}. Since we selected corresponding loops on both sides, the two new bouquets pair by construction. Moreover, the bouquets left at $v_A$ and $v_B$ still pair, since each word of the form $LG^a$ in equation \eqref{eq:bouquet-separation} has a corresponding word of the same duration on the opposite side.

Counting the bouquets in the first exterior, we started with $n_A+1$ vertices, separated $\sum_{j<J}q_j$ singletons, and then separated from $v_A$ a copy of the bouquet remaining at each of the $n_B$ vertices
of $E_B$. Finally, we reserved one further vertex for $G$. Thus, the total number of bouquets is
\[
          n=n_A+1+\sum_{j=1}^{J-1}q_j+n_B+1,
\]
and interchanging $A$ and $B$ gives the same count in the second exterior.
\end{proof}

It remains to carry out the preceding separations in the marked graphs. Although the lists of loops depend on $N$, the number $n$ of bouquets does not.

Suppose that we have prescribed $r$ successive separations at an exterior vertex $i$. Each separation involves out-splitting $i$ by move~\ref{move:out}, followed by the expansions of move~\ref{move:successors}, as described above. At each stage we retain the name $i$ for the copy carrying the remaining loops, and perform the next separation at this vertex. Thus, starting with $i$, we end up with $r+1$ vertices, one for each of the $r$ separated bouquets and one for the bouquet remaining at $i$.

Since out-splitting by move~\ref{move:out} duplicates entrances but partitions exits, we must provide $i$ with at least $r+1$ distinct exits to $*$ \emph{before} performing any of the separations. At each separation we assign one of these exits to the newly introduced vertex, even if its bouquet is empty, leaving the remaining exits at $i$.

We would like every leg to have the same duration $\ell$ in the end. However, in order to adjust the sign-gyration vector, we will need the freedom to apply move~\ref{move:cut} at certain exterior vertices after we have separated the bouquets.

More precisely, on the second side, for each $j<J$ for which a singleton of duration $j$ is available, we may wish to apply move~\ref{move:cut} at the vertex carrying one such singleton anywhere from $0$ to $j-1$ times. We may also wish to apply move~\ref{move:cut} once at the vertex carrying $G$. Denote by $s_w$ the prescribed number of applications of move~\ref{move:cut} at $w$, putting $s_w=0$ at all remaining vertices, including those on the first side. Thus $0\leq s_w<J$.

Since each application of move~\ref{move:cut} at $w$ increases the duration of each nonloop entrance by one and decreases the duration of each nonloop exit by one, we must provide $w$ with
legs of durations $\ell-s_w$ and $\ell+s_w$, respectively, as follows, and before performing the out-splittings of move~\ref{move:out}
\[
 \begin{tikzcd}[column sep=2.1em,ampersand replacement=\&]
 *\arrow[r,"\ell-s_w"]\& w\arrow[r,"\ell+s_w"]\& *
    \& \longmapsto
    \& *\arrow[r,"\ell"]\& w\arrow[r,"\ell"]\&*
 \end{tikzcd}
\]

Thus, at each original exterior vertex $i$, we must prepare one pair of legs for each bouquet we intend to separate from $i$, as well as one pair for the bouquet remaining at $i$. Consider one such bouquet, and suppose that we wish to apply move~\ref{move:cut} precisely $s$ times at the vertex which will eventually carry it. Our task is therefore to produce an edge from $*$ to $i$ of duration $\ell-s$ and an edge from $i$ to $*$ of duration $\ell+s$.

The idea is to take $\ell=2b$ and first produce $n$
edges in each direction between $*$ and $v$, all of
duration $b$, using moves~\ref{move:successors}
and~\ref{move:predecessors}, respectively. This allows
us to assign a distinct pair of such edges to each
of our $n$ bouquets.

For the bouquet under consideration, we then extend
its edge from $*$ to $v$ forwards by
move~\ref{move:successors} along an exterior path from
$v$ to $i$ of duration $b-s$, and its edge from $v$
to $*$ backwards by move~\ref{move:predecessors} along
an exterior path from $i$ to $v$ of duration $b+s$.
This gives the required durations, since
\[
          b+(b-s)=\ell-s,\qquad
          (b+s)+b=\ell+s.
\]
We leave the final choice of $b$ until we count the
direct loops at $*$.

Recall that, so far, we have determined which bouquets
we wish to separate and which loops they should contain.
We have yet to carry out these separations in the marked
graphs by moves~\ref{move:out} and~\ref{move:successors}.
Before doing so, we must prepare the legs required for
the resulting vertices.

\begin{lemma}\label{lem:provide-legs}
We may choose $\ell=2b$ independently of $N$ and
provide, at each original exterior vertex $i$, a
distinct pair of legs for each bouquet to be separated
from $i$, as well as for the bouquet remaining at $i$.
For a bouquet with prescribed delay $s$, these legs
have durations $\ell-s$ from $*$ to $i$ and $\ell+s$
from $i$ to $*$.
\end{lemma}

\begin{proof}
By Lemma~\ref{lem:markers}, the ordinary subdivision
of either exterior is primitive. Thus, we may choose
$b>\max\{n,J\}$ sufficiently large so that, in each
exterior, there is a path between any two vertices of
every duration at least $b-J$. Notice also that by
equation \eqref{eq:exterior-orbit-bounds} we have
\[
                  f_b\geq b-1\geq n.
\]

Recall that $f_b$ counts the first returns to $v$ of
duration $b$ avoiding $*$. Since $*$ and $v$ have
identical entrances and exits by equation
\eqref{eq:mark-and-v}, replacing the initial or terminal
vertex of each such return by $*$ gives precisely $f_b$
paths of duration $b$ in each direction between $*$
and $v$ with all intermediate vertices in $E$.

We first turn these paths into single edges. By move~\ref{move:successors}, extend each leg leaving $*$
along all its successors until it returns to $*$ or reaches duration at least $b$. Each of the $f_b$ paths from $*$ to $v$ now appears as a single edge, since every proper initial segment has duration less than $b$ and does not return to $*$. Since we have only changed the row of $*$, all the paths from $v$ to $*$ through $E$ are still present. Applying move~\ref{move:predecessors} backwards into $*$ with the same stopping rule, we likewise obtain an edge for each of the $f_b$ paths from $v$ to $*$.

As $f_b\geq n$, we may assign to each of our $n$
bouquets a distinct edge in each direction between
$*$ and $v$. Fix an original exterior vertex $i$
and consider any one of the bouquets to be separated
from $i$, or the bouquet remaining at $i$. Denote
its prescribed delay by $s$.

Since $0\leq s<J$, we have $b\pm s\geq b-J$. Hence,
by our choice of $b$, we may choose an exterior path
of duration $b-s$ from $v$ to $i$ and an exterior
path of duration $b+s$ from $i$ to $v$.

By move~\ref{move:successors}, extend the edge from
$*$ to $v$ assigned to this bouquet forwards along
the first path. Similarly, by
move~\ref{move:predecessors}, extend the assigned
edge from $v$ to $*$ backwards along the second path.
At each step we retain every alternative and continue
only along the chosen path. The resulting legs at $i$
have the required durations, since
\[
           b+(b-s)=\ell-s,\qquad
           (b+s)+b=\ell+s.
\]

Since we have assigned distinct edges to the different
bouquets, we may carry out these extensions independently
for each of them. Moreover, as we have only applied
move~\ref{move:successors} to edges leaving $*$ and
move~\ref{move:predecessors} to edges entering $*$,
we have retained all the paths in the lists
$\mathcal L_i$ needed to carry out the prescribed
separations later.
\end{proof}

We now turn the paths in our lists into loops. To expand from
an exterior vertex $i$, apply move~\ref{move:successors} to
each edge of duration at most $N$ from $i$ to a different
exterior vertex. Continue along every branch until it returns
to $i$, reaches $*$ or exceeds duration $N$. A return to $i$
gives a loop and a path reaching $*$ gives an extra leg. Each
step increases the duration, so the process terminates. Only
row $i$ changes and all existing legs remain in place.

\begin{lemma}\label{lem:realize-bouquets}
By moves~\ref{move:successors} and~\ref{move:out}, we may
realize the $n$ paired bouquets of Lemma~\ref{lem:match-bouquets} as the lists of loops of duration at most $N$ at $n$ exterior vertices on either side, each with the pair of legs prescribed in Lemma~\ref{lem:provide-legs}. Moreover, every edge joining distinct exterior vertices has duration greater than $N$.
\end{lemma}

\begin{proof}
Recall that $\mathcal L_i$ consists of the first returns to $i$ of duration at most $N$ which avoid both $*$ and all exterior vertices preceding $i$ in our ordering. Having prepared the legs, we may now carry out the prescribed separations in the marked graphs. We first turn the paths in each of the lists $\mathcal L_i$ into loops at $i$.

To this end, we expand by move~\ref{move:successors} from each of the original exterior vertices in the order used to define the lists $\mathcal L_i$, starting with $v$. Recall that in expanding from $i$, we group each edge of duration at most $N$ from $i$ to a different exterior vertex with all its successors, continuing along each branch until it returns to $i$, reaches $*$ or exceeds duration $N$.

In preparing the legs, we applied move~\ref{move:successors} only to edges leaving $*$ and move~\ref{move:predecessors} only to edges entering $*$. Thus, none of the edges belonging to a path in $\mathcal L_i$ was replaced. Moreover, since expanding
from a vertex changes only the corresponding row of the timed adjacency matrix, none of the expansions from vertices preceding $i$ has affected these paths either. Consequently, when we expand from $i$, each path in $\mathcal L_i$ becomes a single loop at $i$ of the same duration.

Conversely, suppose that, in expanding from $i$, we
reach an exterior vertex preceding $i$. Since we have
already expanded from this vertex, every edge leaving
it for a different exterior vertex has duration greater
than $N$. Hence, we cannot return to $i$ within $N$
units of time without visiting $*$. It follows that
the loops of duration at most $N$ obtained at $i$
are precisely those corresponding to the paths in
$\mathcal L_i$.

Having expanded from every original exterior vertex,
we have thus realized all the initial bouquets
$\mathcal L_i$, and every edge joining distinct
exterior vertices has duration greater than $N$.
Moreover, since we have only grouped edges joining
distinct exterior vertices with their successors,
all the designated legs are still in place.

We now carry out the separations prescribed in
Lemmas~\ref{lem:many-loops} and~\ref{lem:match-bouquets}.
Consider one such separation at a vertex $i$, writing
$G$ for the list of loops to be separated and $L$ for
those to be left at $i$, as in
equation \eqref{eq:bouquet-separation}.

By move~\ref{move:out}, we out-split $i$, assigning
to the new vertex $w$ precisely the exits belonging
to $G$ and the exit to $*$ prepared for this bouquet
in Lemma~\ref{lem:provide-legs}. We retain at $i$ all
other exits, including those to $*$ prepared for the
subsequent separations and for the bouquet ultimately
remaining at $i$. In particular, both $i$ and $w$
have an exit to $*$, even if $G$ is empty.

Since out-splitting duplicates entrances, both $i$
and $w$ receive a copy of every entrance from $*$ to
$i$. We designate at $w$ the copy of the entrance
prepared for $G$, retaining at $i$ all the entrances
required for the remaining bouquets.

Observe that each loop at $i$ was both an entrance
and an exit. Consequently, each loop of $L$ now gives
an edge from $i$ to each of $i$ and $w$, while each
loop of $G$ gives an edge from $w$ to each of $i$
and $w$. Omitting the legs and edges of duration
greater than $N$, we obtain
\[
\begin{tikzpicture}[>=stealth,baseline=(current bounding box.center),
  line width=.5pt, every node/.style={inner sep=1.8pt}]
 \node (v) at (0,0) {$i$};
 \node (i) at (4.1,0) {$i$};
 \node (w) at (6.65,0) {$w$};
 \draw[->] (v) to[out=135,in=225,looseness=7]
       node[left] {$L+G$} (v);
 \draw[->] (.5,0) -- node[above=3pt]
       {\small split by exits} (3.1,0);
 \draw[->] (i) to[out=135,in=225,looseness=7]
       node[left] {$L$} (i);
 \draw[->] (i) to[bend left=28]
       node[above] {$L$} (w);
 \draw[->,teal!65!black,line width=.85pt]
       (w) to[bend left=28] node[below] {$G$} (i);
 \draw[->,teal!65!black,line width=.85pt]
       (w) to[out=45,in=-45,looseness=7]
       node[right] {$G$} (w);
\end{tikzpicture}
\]

Observe that, following the out-splitting, the only edges of duration at most $N$ joining distinct exterior vertices are those between $i$ and $w$. Consequently, apart from the loops of $L$ at $i$, every first return to $i$ in the exterior of duration at most $N$ must begin with an edge of $L$ from $i$ to $w$, followed by some number of loops of $G$ at $w$ and finally
an edge of $G$ from $w$ back to $i$. We now apply move~\ref{move:successors} to each edge from $i$ to $w$ arising from a loop of $L$, grouping it with each of its successors at $w$. We continue along every branch until it returns to $i$, reaches $*$ or exceeds duration $N$. Throughout this procedure
we leave untouched the copy of each loop of $L$ whose
initial and terminal vertices are both $i$.

Thus, for each $a\geq1$, every word of the form $LG^a$
of duration at most $N$ becomes a single loop at $i$,
where the first $a-1$ edges of $G$ are loops at $w$
and the last edge of $G$ returns us to $i$. Together
with the original loops of $L$, this gives precisely
the first list in equation \eqref{eq:bouquet-separation}.

We next expand from $w$ by move~\ref{move:successors}.
Since we have already expanded from $i$, every edge
from $i$ to $w$ now has duration greater than $N$.
Consequently, a path leaving $w$ for $i$ cannot
return to $w$ in the exterior within $N$ units of
time. Thus, the loops of duration at most $N$ at
$w$ are precisely those of $G$.

We have therefore realized the prescribed separation of $G$ while retaining all the designated legs. Moreover, every edge joining distinct exterior vertices again has duration greater than $N$, so we may repeat the same procedure for each subsequent separation, always out-splitting the vertex $i$ carrying the remaining loops. Carrying out all the prescribed separations on both sides gives the $n$ paired bouquets of Lemma~\ref{lem:match-bouquets}, each at its own vertex with its designated pair of legs.
\end{proof}

As the final bouquet $G$ of Lemma~\ref{lem:match-bouquets} and the prescribed delays vary, we keep all earlier choices of loops and their pairings fixed, including the pairing at $v_A,v_B$ before separating $G$.

Observe that the applications of moves~\ref{move:successors} and~\ref{move:predecessors} in preparing the legs have no effect on paths avoiding $*$. Moreover, in carrying out the prescribed separations, the copy of a vertex visited by such a path under move~\ref{move:out} is determined by the exterior edge along which the path leaves that vertex. Similarly, when applying move~\ref{move:successors}, the grouping of edges along such a path is determined entirely by its exterior edges. Thus, irrespective of our choice of legs, the recodings of paths avoiding $*$ agree up to the separation of the final bouquet $G$.

At this point the loops at corresponding exterior vertices agree through duration $N$, and every edge joining distinct exterior vertices has duration greater than $N$. It remains to deal with the edges incident to $*$.

We will extend the undesignated legs leaving $*$ by
move~\ref{move:successors} and those entering $*$ by
move~\ref{move:predecessors}, leaving all designated
legs untouched. By extending sufficiently far, we will
ensure that, after applying move~\ref{move:cut} at each
exterior vertex the prescribed number of times, the
designated legs have duration $\ell$, while all other
legs have duration greater than $N+\ell$.

We will introduce two new vertices $x$ and $y$ by applying the inverse of move~\ref{move:eliminate} twice. To this end, consider the direct loops at $*$ of duration $2\ell+j$ for $j\geq0$.

For $j>0$, we factor a common initial edge of duration
$\ell$ from $*$ to $x$ and a common final edge of
duration $\ell$ from $y$ to $*$ out of each such loop,
leaving an edge from $x$ to $y$ of duration $j$.
Thus, each such loop is replaced by a path of the form
\[
 \begin{tikzcd}[column sep=3.2em,ampersand replacement=\&]
  *\arrow[r,"\ell"] \& x\arrow[r,"j"]
    \& y\arrow[r,"\ell"] \& *
 \end{tikzcd}
\]
For $j=0$, we choose two distinct loops of duration
$2\ell$ and factor the same initial edge out of the
first and the same final edge out of the second.
This provides $x$ with an exit to $*$ and $y$ with
an entrance from $*$, both of duration $\ell$.

Consequently, to ensure agreement of the edges from
$x$ to $y$ through duration $N$, we must compare the
direct loops at the two marks through duration
$2\ell+N$. Counting $x$ and $y$ gives $d=n+2$ exterior vertices.
We will also use the inverse of move~\ref{move:eliminate}
to insert $d+3$ further vertices at the midpoints of
$d+3$ additional direct loops of duration $2\ell$,
bringing the total number of exterior vertices to
$m=2d+3$.

Each of these $d+3$ vertices will have a unique
entrance from $*$ and a unique exit to $*$, both of
duration $\ell$, and no incident exterior edges.
In particular, all $d+3$ represent the same row class
$t^\ell[*]$.

We can now see how large we must take $b$. The $n$
pairs of designated legs already account for $n$
first returns of duration $2\ell$, and we require
$d+5$ additional direct loops of this duration to
introduce the new vertices. Since $n+d+5=m$, we
choose $b$ satisfying the lower bounds of
Lemma~\ref{lem:provide-legs} and sufficiently large
that, with $\ell=2b$, for every $j\geq\ell$ we have
\begin{equation}\label{eq:leg-choice}
       [t^{2\ell}]H\geq m,\qquad
       [t^j]T\geq\alpha^{-j}.
\end{equation}
This is possible by equation \eqref{eq:growth}, since
$\mu>1$ and $\alpha\lambda>1$. We fix this choice of
$\ell$ independently of $N$.

\begin{lemma}\label{lem:direct-loops}
In the marked graphs obtained in
Lemma~\ref{lem:realize-bouquets}, we may apply
moves~\ref{move:successors} and~\ref{move:predecessors},
followed by the prescribed number of applications of
move~\ref{move:cut} at each exterior vertex, so that
the designated legs have duration $\ell$, all other
legs have duration greater than $N+\ell$, and the
exterior timed adjacency matrices still agree through
degree $N$.

Moreover, the two marks will then have the same number
of direct loops of each duration through $2\ell+N$,
with at least $d+5$ direct loops of duration $2\ell$.
\end{lemma}

\begin{proof}
Recall that every edge joining distinct exterior
vertices already has duration greater than $N$.
However, the prescribed applications of
move~\ref{move:cut} may shorten such an edge by as
many as $J-1$ units. Similarly, an undesignated leg
may be shortened by as much as $J-1$ units, and
subsequently by a further $\ell$ units when we
introduce $x$ and $y$ by the inverse of
move~\ref{move:eliminate}. For convenience, we use
the same bound $N+\ell+J$ in extending both types
of edges.

At each exterior vertex $i$ in turn, we apply
move~\ref{move:successors} to every edge from $i$
to a different exterior vertex of duration at most
$N+\ell+J$, grouping it with each of its successors.
We continue along every branch until it returns to
$i$, reaches $*$ or exceeds duration $N+\ell+J$.
Since every edge being extended already has duration
greater than $N$, every new loop at $i$ has duration
greater than $N$ as well. Any new edge from $i$ to
$*$ obtained in this way is an undesignated leg.

We next apply move~\ref{move:successors} to each
undesignated leg leaving $*$ of duration at most
$N+\ell+J$, continuing along every branch until it
returns to $*$ or exceeds duration $N+\ell+J$.
Similarly, we apply move~\ref{move:predecessors}
backwards to each undesignated leg entering $*$,
with the same stopping rule. Throughout these
expansions we retain all the designated legs.

At this point every undesignated leg and every edge joining distinct exterior vertices has duration greater than $N+\ell+J$. We may therefore carry out the prescribed applications of move~\ref{move:cut}. Indeed, fix an exterior vertex $w$ at which we wish to apply move~\ref{move:cut} precisely $s$ times.
Recall that the designated entrance from $*$ and exit to $*$ at $w$ were chosen to have durations $\ell-s$ and $\ell+s$, respectively. After $r$ applications of move~\ref{move:cut} at $w$, their durations are
\[
             \ell-s+r,\qquad \ell+s-r,
\]
respectively. In particular, the designated exit has
duration greater than $\ell$ whenever $r<s$, and both
designated legs have duration $\ell$ when $r=s$.

On the other hand, any other nonloop edge can only
be shortened by applications of move~\ref{move:cut}
at its initial vertex, and these number at most $J-1$.
Thus, throughout the procedure, its duration remains
greater than
\[
              N+\ell+J-(J-1)>N+\ell.
\]
Consequently, every prescribed application of
move~\ref{move:cut} is permissible. Since moving a
cut leaves loop durations unchanged, the exterior
timed adjacency matrices still agree through degree
$N$.

It remains to count the direct loops at $*$. Since
we have neither grouped edges across $*$ nor moved
the cut at $*$, all the preceding moves preserve the
times of visits to $*$. In particular, the two marks
still have the same first-return series $H$.

Every first return to $*$ which visits the exterior
must traverse two legs, each of duration at least
$\ell$. Thus, every first return of duration less
than $2\ell$ is a direct loop. Moreover, if either
of these legs is undesignated, the duration of the
first return is greater than
\[
                      (N+\ell)+\ell=N+2\ell.
\]

Consequently, for $0\leq j\leq N$, every first return
of duration $2\ell+j$ which visits the exterior
consists of a designated leg from $*$ to an exterior
vertex, an exterior walk of duration $j$, and a
designated leg back to $*$. Conversely, each exterior
walk of duration $j$ extends uniquely to such a first
return by adjoining the designated legs at its initial
and terminal vertices.

Denoting by $D_j$ the number of direct loops at $*$
of duration $2\ell+j$, we therefore obtain
\[
 D_j=[t^{2\ell+j}]H
       -\#\{\text{exterior walks of duration }j\}.
\]
Since every edge joining distinct exterior vertices
has duration greater than $N$, each exterior walk
of duration at most $N$ consists entirely of loops
at a single vertex. The pairing of these loops by
duration thus gives a pairing of the exterior walks
of each duration through $N$. It follows that $D_j$
is the same on both sides for every $0\leq j\leq N$.

Finally, for $j=0$ we have precisely one empty walk
at each of the $n$ exterior vertices. Hence, by
equation \eqref{eq:leg-choice} we have $D_0=[t^{2\ell}]H-n\geq m-n=d+5$, as required.
\end{proof}

We can now complete the construction of the marked
graphs by introducing the $d+5$ new vertices at the
midpoints of the direct loops of duration $2\ell$
provided by Lemma~\ref{lem:direct-loops}. Recall that
two of these vertices, denoted by $x$ and $y$, will
also be used to factor the undesignated legs and the
direct loops of duration greater than $2\ell$.

\begin{proposition}\label{lem:prepare}
Fix $d=n+2\geq4$, $m=2d+3$ and $\ell=2b$ as above,
satisfying equation \eqref{eq:leg-choice}. For all
sufficiently large $N$, we may recode our two marked
graphs, preserving the times of visits to $*$ and
acting independently on successive first returns to
$*$, so that their presentation matrices are of the
form
\begin{equation}\label{eq:uniform}
 P_i=\begin{pmatrix}
       1-a&-t^\ell\mathbf 1^{\mathsf T}\\
       -t^\ell\mathbf 1&I-C_i
     \end{pmatrix},
 \qquad a=[H]_{\leq2\ell}-mt^{2\ell},\qquad i=1,2,
\end{equation}
where $\mathbf 1$ is the column of $m$ ones and
$C_1,C_2$ are the timed adjacency matrices of the
respective exteriors. Moreover, $C_1$ and $C_2$
agree through degree $N$, only the first $d$ exterior
vertices can be incident to exterior edges, and the
transported dimension isomorphism $h'$ admits a lift
satisfying equation \eqref{eq:pointed}.

For any common choice of the bouquet $G$ in
Lemma~\ref{lem:match-bouquets}, we may prescribe the
following changes in the second graph without affecting
the above conclusions.
\begin{enumerate}
\item For each $1\leq j<J$ for which a singleton of
duration $j$ is available, we may apply
move~\ref{move:cut} at the vertex carrying one such
singleton precisely $r_j$ times, where $0\leq r_j<j$.
\item If two singletons of duration $j$ are available,
we may interchange the positions of their vertices
in the ordering.
\item We may apply move~\ref{move:cut} once at the
vertex carrying $G$.
\end{enumerate}
\end{proposition}

\begin{proof}
Fix a common choice of $G$ as in Lemma~\ref{lem:match-bouquets} and prescribe the number of applications of move~\ref{move:cut} at the vertices carrying the singletons and $G$ in the second graph as above.

By Lemma~\ref{lem:provide-legs}, we first prepare the
legs on either side by moves~\ref{move:successors}
and~\ref{move:predecessors}, taking into account the
prescribed changes of cut. We then turn the paths
in the lists $\mathcal L_i$ into loops by
move~\ref{move:successors} and carry out the prescribed
separations by moves~\ref{move:out}
and~\ref{move:successors}, including the final
separation of $G$ on both sides, as in
Lemma~\ref{lem:realize-bouquets}.

By Lemma~\ref{lem:direct-loops}, after extending the
edges joining distinct exterior vertices and the
undesignated legs, we may carry out all the prescribed
applications of move~\ref{move:cut}. Thus, the designated
legs have duration $\ell$, all undesignated legs have
duration greater than $N+\ell$, and the exterior timed
adjacency matrices agree through degree $N$.

We order the $n$ exterior vertices on either side
according to the pairing of their bouquets. Observe
that interchanging the positions of two singletons
of equal duration in the second graph preserves
agreement through degree $N$, since the only exterior
edges of duration at most $N$ incident to these
vertices are their respective loops.

On either side, choose $d+5$ distinct direct loops
at $*$ of duration $2\ell$, which we may do by
Lemma~\ref{lem:direct-loops}. We use the first two
of these loops to introduce $x$ and $y$ by two
successive applications of the inverse of
move~\ref{move:eliminate}.

In the first application, we introduce a single edge
from $*$ to $x$ of duration $\ell$. We change the
initial vertex from $*$ to $x$ and decrease the
duration by $\ell$ for each of the following edges.
\begin{enumerate}
\item The first chosen loop of duration $2\ell$.
\item Every undesignated leg leaving $*$.
\item Every direct loop at $*$ of duration greater
than $2\ell$.
\end{enumerate}

In the second application, we introduce a single edge
from $y$ to $*$ of duration $\ell$. We change the
terminal vertex from $*$ to $y$ and decrease the
duration by $\ell$ for each of the following edges.
\begin{enumerate}
\item The second chosen loop of duration $2\ell$.
\item Every undesignated leg entering $*$ from one
of the original $n$ exterior vertices.
\item Every edge from $x$ to $*$ of duration greater
than $\ell$.
\end{enumerate}

Thus, the first two chosen loops provide $x$ and $y$
with their respective pairs of legs of duration $\ell$.
Moreover, each undesignated leg of duration $q>N+\ell$
from $*$ to $i$ or from $i$ to $*$ gives an exterior
edge of duration $q-\ell>N$ from $x$ to $i$ or from
$i$ to $y$, respectively.

Each direct loop of duration $2\ell+j$, with $j>0$,
is affected by both applications of the inverse move.
The first gives an edge from $x$ to $*$ of duration
$\ell+j$, and the second replaces it by an edge from
$x$ to $y$ of duration $j$. Thus, each such loop is
replaced by a path of the form
\[
 \begin{tikzcd}[column sep=3.2em,ampersand replacement=\&]
  *\arrow[r,"\ell"] \& x\arrow[r,"j"]
    \& y\arrow[r,"\ell"] \& *
 \end{tikzcd}
\]

To verify that both insertions are permissible, observe
that the only edge leaving $y$ is the edge of duration
$\ell$ to $*$, and the only edge entering $x$ is the
edge of duration $\ell$ from $*$. Thus, if we were to
eliminate $y$ and then $x$ by move~\ref{move:eliminate},
we would recover precisely the original graph.

We now apply the inverse of move~\ref{move:eliminate}
separately to each of the remaining $d+3$ chosen
loops, inserting a new vertex halfway along each
loop. Each of these vertices has a unique entrance
from $*$ and a unique exit to $*$, both of duration
$\ell$, and no incident exterior edges.

We have now obtained $n+2+(d+3)=m$ exterior vertices,
each with precisely one leg in each direction of
duration $\ell$. Ordering $x$ and $y$ immediately
after the first $n$ exterior vertices and the
remaining $d+3$ vertices last, we see that only
the first $d=n+2$ vertices can be incident to
exterior edges.

To verify that $C_1$ and $C_2$ agree through degree
$N$, recall that every exterior edge obtained from
an undesignated leg has duration greater than $N$.
Thus, the only new exterior edges of duration at
most $N$ are those from $x$ to $y$. For each
$1\leq j\leq N$, the number of such edges of duration
$j$ is precisely the number of direct loops of
duration $2\ell+j$ at $*$ before introducing $x$
and $y$. These numbers agree on both sides by
Lemma~\ref{lem:direct-loops}.

Observe that the recoding of each first return to $*$
is determined entirely by the edges of that first
return. Indeed, in applying moves~\ref{move:successors}
and~\ref{move:predecessors}, we always stopped upon
reaching $*$, so that we only grouped together edges
belonging to the same first return. Similarly, in
out-splitting an exterior vertex $i$ by
move~\ref{move:out}, the copy of $i$ through which
the recoded path passes is determined by the edge
along which the path leaves $i$. This edge belongs
to the same first return, even when it is the final
edge leading back to $*$.

Moreover, each application of the inverse of
move~\ref{move:eliminate} replaces individual edges
by paths of the same duration, while each application
of move~\ref{move:cut} changes only the times of visits
to the exterior vertex at which it is applied.
Consequently, the recodings preserve the times of
visits to $*$ and act independently on successive
first returns, preserving the position of time zero
within the first return containing it.

In particular, the first-return series at either
mark is still $H$. Since every leg now has duration
$\ell$, every first return of duration less than
$2\ell$ is a direct loop. Of the first returns of
duration $2\ell$, precisely $m$ visit the exterior,
one for each exterior vertex. Finally, all direct
loops of duration greater than $2\ell$ have been
replaced by paths through $x$ and $y$. Hence, the
generating polynomial of the direct loops at $*$ is
\[
\begin{aligned}
 a=[H]_{<2\ell}
       +\bigl([t^{2\ell}]H-m\bigr)t^{2\ell} =[H]_{\leq2\ell}-mt^{2\ell},
\end{aligned}
\]

Now, throughout the construction we have not
split, not eliminated nor delayed the mark, and have
never grouped two edges across it. Thus from
Lemma~\ref{pointed} and the discussion after it
we get that the transported dimension isomorphism $h'$ admits
a lift satisfying equation \eqref{eq:pointed}.
\end{proof}

We can now estimate the number of exterior walks directly
from the common first-return series. Denote $\theta = \alpha\mu$, and recall that $\theta < 1 < \alpha \lambda$.

\begin{proposition}\label{prop:exterior-estimates}
For the presentations of Proposition~\ref{lem:prepare},
the norms of $(I-C_i)^{-1}$ are bounded independently of $N$
and $\|C_1-C_2\|_\alpha=O(\theta^N)$, uniformly over all choices.
\end{proposition}
\begin{proof}
Fix $i = 1,2$ and recall that the $(u,v)$ entry
of $(I-C_i)^{-1}$ is the generating series of walks
in the exterior from $u$ to $v$, which, when $u=v$, includes the empty walk.

By equation \eqref{eq:uniform}, there is precisely
one edge from $*$ to $u$ and precisely one edge from
$v$ to $*$, both of duration $\ell$. Thus, adjoining
these two edges to an exterior walk of duration $j$
from $u$ to $v$ gives a first return to $*$ of
duration $2\ell+j$, whose first and last exterior
vertices are $u$ and $v$, respectively. Conversely,
removing the first and last edges of any such first
return recovers the original exterior walk.

Since $H$ counts all first returns to $*$ and $a$
counts precisely those which do not visit the exterior,
summing over all pairs of exterior vertices $u,v$ gives
\[
 H-a
   =t^{2\ell}\sum_{u,v}\bigl((I-C_i)^{-1}\bigr)_{uv}
   =t^{2\ell}\mathbf 1^{\mathsf T}(I-C_i)^{-1}\mathbf 1, \ \ \text{so that}
\]
\begin{equation}\label{eq:walkcount}
        \mathbf 1^{\mathsf T}(I-C_i)^{-1}\mathbf 1
                   = t^{-2\ell}(H-a).
\end{equation}
Taking coefficients in this equation,
we obtain, for each $j\geq0$ and $i = 1,2$ that,
\[
 \sum_{u,v}[t^j]\bigl((I-C_i)^{-1}\bigr)_{uv}
    =[t^{j+2\ell}](H-a)
    \leq [t^{j+2\ell}]H.
\]
Thus, the total number of exterior walks of duration $j$ is bounded by the number of first returns to $*$ of duration $j+2\ell$. By equation \eqref{eq:growth}, there is a constant $c>0$ such that $[t^j]H\leq c\mu^j$ for every $j\geq0$. Since all the coefficients of $(I-C_i)^{-1}$ are nonnegative, recalling that $\theta=\alpha\mu<1$, we obtain
\[
\begin{aligned}
 \|(I-C_i)^{-1}\|_{\alpha}
 =\sum_{j\geq0}\alpha^j
     \sum_{u,v}[t^j]\bigl((I-C_i)^{-1}\bigr)_{uv}
 \leq\sum_{j\geq0}\alpha^j c\mu^{j+2\ell}
 =c\mu^{2\ell}\sum_{j\geq0}\theta^j
   < \infty.
\end{aligned}
\]

To estimate the norm of $C_1-C_2$, observe that
every exterior edge of duration $j$ is itself an
exterior walk of duration $j$. Consequently,
\[
 \sum_{u,v}[t^j](C_i)_{uv}
 \leq\sum_{u,v}[t^j]\bigl((I-C_i)^{-1}\bigr)_{uv}
 \leq c\mu^{j+2\ell}.
\]
Since $C_1$ and $C_2$ agree through degree
$N$, we obtain
\[
\begin{aligned}
 \|C_1-C_2\|_{\alpha}
 =\sum_{j>N}\alpha^j
      \sum_{u,v}\left|[t^j](C_1-C_2)_{uv}\right|
 \leq\sum_{j>N}\alpha^j
      \sum_{u,v}[t^j](C_1+C_2)_{uv}
 \leq 2c\mu^{2\ell}\sum_{j>N}\theta^j
   =O(\theta^N).
\end{aligned}
\]
Since $H$, $\mu$, $\alpha$ and $\ell$ are all fixed
independently of $N$ and of the choices made in
Proposition~\ref{lem:prepare}, both estimates are
uniform over these choices.
\end{proof}

Recall that, by equation \eqref{eq:joint-matching},
the vanishing of $\Omega_N(h)$ guarantees
the existence of a matching through $N$ whose
sign-gyration vector agrees with that of $h$.
On the other hand, since the timed adjacency matrices
obtained in Proposition~\ref{lem:prepare} agree through
degree $N$, we already have a natural candidate for
such a matching, namely the one obtained by reading
the same labelled periodic paths in the two graphs.

We will see that, with an appropriate ordering of
the vertices and parallel edges, this particular
matching has zero sign-gyration vector. Our goal is
therefore to use the freedom afforded by the second
assertion of Proposition~\ref{lem:prepare} to arrange
that the sign-gyration vector of the transported
dimension isomorphism $h'$ also vanishes through $N$.

To make sense of the ordering of periodic representatives
in Section~\ref{sec:obstruction}, we first pass from
our timed graphs to ordinary graphs. Recall that we
may do so by subdividing each edge into a path of
edges of duration one. For our purposes, it will be
convenient to allow edges with the same terminal
vertex to share their final segments.

To this end, consider either of the presentations
in equation \eqref{eq:uniform}, which we write as $P=I-\sum_{j=1}^D t^jA_j$ where $(A_j)_{uv}$ is the number of edges of duration $j$ from $u$ to $v$. We take $D$ to be any integer
at least as large as the degrees of both presentations,
allowing some of the matrices $A_j$ to be zero.

For each vertex $v$, write $v_0=v$ and denote by
$D_v$ the largest duration of an edge entering $v$.
By the inverse of move~\ref{move:eliminate}, we
introduce a new vertex $v_1$ and a single edge of
duration one from $v_1$ to $v_0$. For each edge of
duration at least two entering $v_0$, we change its
terminal vertex to $v_1$ and decrease its duration
by one. We repeat this procedure at $v_1,v_2,\ldots$
until all the edges have duration one. In this way, we obtain a path
\[
 v_{D_v-1}\longrightarrow v_{D_v-2}
 \longrightarrow\cdots\longrightarrow v_1
 \longrightarrow v_0
\]
for each vertex $v$, where we introduce no new vertices
if $D_v=1$. We refer to $v_r$ as the vertex at
\emph{level $r$} over $v$, since it takes precisely
$r$ steps to reach $v_0$ from $v_r$.

Thus, each original edge of duration $j$ from $u$
to $v$ gives a distinct labelled edge of duration
one from $u_0$ to $v_{j-1}$, which we call a
\emph{jump}. Traversing the original edge now amounts
to traversing the path
\[
 u_0\longrightarrow v_{j-1}\longrightarrow
 v_{j-2}\longrightarrow\cdots\longrightarrow v_0
\]
of length $j$, with edges of duration one simply giving edges from $u_0$ to $v_0$. We call the edges from $v_r$ to $v_{r-1}$ the \emph{countdown edges}. Since each countdown edge is the unique exit from its initial vertex, we have
\[
              [v_r]=t[v_{r-1}]=\cdots=t^r[v_0].
\]
Consequently, the relation at $u_0$ becomes
\[
\begin{aligned}
 [u_0] =t\sum_v\sum_{j=1}^{D_v}(A_j)_{uv}[v_{j-1}]
 =\sum_v\sum_{j=1}^{D_v}t^j(A_j)_{uv}[v_0],
\end{aligned}
\]
recovering the relations of our original presentation
$P$.

We can now describe the adjacency matrix of the
resulting ordinary graph. To this end, consider the
\emph{companion matrix} of $P$ given by
\[
  T_D(P)=
   \begin{pmatrix}
    A_1&A_2&\cdots&A_D\\
    I&0&\cdots&0\\
      &\ddots&\ddots&\vdots\\
    0&&I&0
   \end{pmatrix}.
\]
Index its rows and columns by the vertices $v_r$,
where $v$ ranges over the original vertices and
$0\leq r<D$, ordering them by increasing level and
retaining the original vertex order within each level. The adjacency matrix of the ordinary
graph constructed above, with the induced ordering
of its vertices, is then obtained from $T_D(P)$ by deleting,
for each $v$, the rows and columns corresponding to
$v_r$ with $D_v\leq r<D$.

Indeed, recall that each edge of duration $j$ from $u$ to $v$ gives a jump from $u_0$ to $v_{j-1}$. Thus, the number of such jumps is precisely $(A_j)_{uv}$, accounting for the first block row of $T_D(P)$. Moreover, for each $1\leq r<D_v$, the only edge leaving $v_r$ is the countdown edge from $v_r$ to $v_{r-1}$, accounting for the identity blocks immediately below the diagonal. Since the vertices introduced over $v$ are precisely $v_0,\ldots,v_{D_v-1}$, the claim follows. We use the same definition of $T_D(P)$ when the coefficient matrices $A_j$ have arbitrary integral entries. Since the graph obtained is essential and presents a mixing shift, its adjacency matrix must be primitive.

To obtain the full companion matrices $T_D(P)$,
we simply adjoin the missing vertices over each $v$
in the order $v_{D_v},\ldots,v_{D-1}$ giving each new vertex $v_r$ a single exit to $v_{r-1}$. Since no jump ends at any of these vertices, each is a source at the time it is introduced, so we may use the first insertion in equation \eqref{eq:insertions}. These insertions preserve all periodic words and their relative order, and hence contribute zero to the sign-gyration vector.

We now see why agreement of the timed adjacency
matrices through degree $N$ gives the desired matching
of periodic points. Indeed, by
Proposition~\ref{lem:prepare}, for each $1\leq j\leq N$
and each pair of vertices $u,v$, the two timed graphs
have the same number of edges of duration $j$ from
$u$ to $v$. We therefore give the corresponding
jumps from $u_0$ to $v_{j-1}$ the same ordered labels
in the two companion graphs.

Observe that a periodic path of least period $n$
which traverses a jump from $u_0$ to $v_{j-1}$ must
then traverse $j-1$ countdown edges before it can
return to level zero. Since the same jump must recur
after $n$ steps, we necessarily have $j\leq n$.
Consequently, every periodic path of least period
at most $N$ in either companion graph can be read,
with precisely the same vertices and edge labels,
in the other companion graph.

Recall that in Section~\ref{sec:obstruction} we
ordered periodic words by comparing their vertex
itineraries first and their edge labels second,
taking the least rotation of each word as its orbit
representative. Thus, the ordered lists of periodic
representatives agree through period $N$. Reading
the same periodic words in the two companion graphs
therefore gives a matching which sends each
representative to the corresponding representative
in the same position, without any rotation. Both
its sign and its gyration vanish at every period
through $N$, and hence so does its sign-gyration
vector.

\begin{proposition}\label{prop:matching-cuts}
Suppose that $\Omega(h)=0$. For all
sufficiently large $N$, we may choose the recodings
in Proposition~\ref{lem:prepare} so that $s_{\leq N}(h')=0$, where the sign-gyration vector of the transported
dimension isomorphism $h'$ is computed with respect
to the above ordering of the companion matrices.
\end{proposition}

\begin{proof}
Fix $N\geq\max\{J,N(A)\}$ sufficiently large for
Proposition~\ref{lem:prepare}. We will first compute
the sign-gyration vector for one particular choice
of recodings, and then use the freedom afforded by
the second assertion of Proposition~\ref{lem:prepare}
to cancel its coordinates.

Throughout the proof we work with the primitive
graphs obtained by retaining only the vertices
$v_0,\ldots,v_{D_v-1}$ over each vertex $v$. We begin by taking $G$ empty on both sides, making no changes of cut and ordering the exterior vertices according to the pairing of their bouquets. Denote by $\varphi_A^0$ and $\varphi_B^0$ the resulting recodings of the original shifts to the two primitive
graphs, including the passage to the marked graphs,
and put
\[
       h_0=(\varphi_B^0)_*h((\varphi_A^0)_*)^{-1}.
\]
By the observation following
Proposition~\ref{prop:sg-additivity} and equation
\eqref{eq:stabilize}, we have $\Omega_N(h_0)=\Omega_N(h)=0$. We now vary the common choice of $G$ and allow the changes of cut and ordering in the second graph described in Proposition~\ref{lem:prepare}. Recall
that the number of applications of move~\ref{move:cut}
at each vertex is prescribed when preparing the legs
in Lemma~\ref{lem:provide-legs}, and that the changes
of cut themselves are carried out in
Lemma~\ref{lem:direct-loops}.

Denote the resulting recodings by $\varphi_A$ and
$\varphi_B$, and consider the conjugacies
\[
       \gamma_A=\varphi_A(\varphi_A^0)^{-1},
       \ \ \ \text{and} \ \ \ 
       \gamma_B=\varphi_B(\varphi_B^0)^{-1}.
\]
Thus, on either side, $\gamma_A$ and $\gamma_B$
describe the change from the original choice of
recodings to the new one.

Recall that for either choice of recodings we may
identify the periodic points of least period at most
$N$ in the two graphs by reading the same labelled
periodic words. Denote the resulting common periodic
sets for the original and new choices by
$\mathcal T^0$ and $\mathcal T$, respectively.
Upon restriction to these sets, we therefore obtain
two shift-equivariant bijections $\gamma_A,\gamma_B\colon \mathcal T^0\longrightarrow\mathcal T$. In particular, $\gamma_B\gamma_A^{-1}$ is a shift-equivariant permutation of $\mathcal T$. Since the transported dimension isomorphism is given by $h'=(\gamma_B)_*h_0(\gamma_A)_*^{-1}$, and the sign-gyration vector of a dimension isomorphism induced by a conjugacy agrees with that of its restriction to the periodic points, additivity
gives
\[
\begin{aligned}
 s_{\leq N}(h')-s_{\leq N}(h_0)
 =s_{\leq N}(\gamma_B)-s_{\leq N}(\gamma_A)
 =s_{\leq N}(\gamma_B\gamma_A^{-1}).
\end{aligned}
\]
Thus, it suffices to understand the effect of our
choices on the permutation $\gamma_B\gamma_A^{-1}$.

We may compute separately the contributions of the periodic orbits visiting $*$ and those avoiding $*$. Indeed, both sets are preserved by $\gamma_B\gamma_A^{-1}$ by design, and both the sum of the rotations and the parity of the permutation of the orbits in equation \eqref{eq:sg-coordinate} are additive over disjoint invariant sets.

Put $\beta=\gamma_B\gamma_A^{-1}$, and consider first the periodic points visiting $*$. We show
that the periodic orbits visiting $*$ contribute
zero to the sign-gyration vector of $\beta$.

Recall that in forming each of $\gamma_A$ and $\gamma_B$, the initial recoding to the marked graph cancels, since we made the same choice of marks throughout. By Proposition~\ref{lem:prepare}, all subsequent recodings act independently on successive first returns to $*$ and preserve their durations. Thus, on periodic points visiting $*$, the action of $\beta$ amounts to permuting first returns of
equal duration. To compute the contribution of this permutation,
we identify $\mathcal T$ with the periodic points of least period at most $N$ in the first of our two new graphs and apply move~\ref{move:successors} to each nonloop edge leaving $*$ of duration at most $N$, continuing along every branch until it returns to $*$ or exceeds duration $N$.

Every first return to $*$ of duration at most $N$
is now a single loop, while all paths avoiding $*$
remain unchanged. Moreover, in the companion graph,
the loops of duration $j$ at $*$ give parallel jumps
from $*_0$ to $*_{j-1}$, followed by the same
$j-1$ countdown edges.

Consequently, the permutation which agrees with $\beta$ on periodic points visiting $*$ and fixes all other periodic points is induced by a permutation of parallel edges. Since the sign-gyration vector of an equivariant permutation is invariant under conjugation, Lemma~\ref{lem:labels} gives the desired vanishing.

It therefore suffices to compute the contribution of the exterior periodic orbits, which are those that avoid $*$. Recall that the only exterior edges of duration at most $N$ joining distinct vertices are those from $x$ to $y$. Since
$x$ has no exterior entrance and $y$ has no exterior
exit, every exterior periodic orbit of least period
at most $N$ is carried by a single bouquet.

On paths avoiding $*$, the original and new recodings
on either side agree up to the final separation of
$G$. Indeed, the choices of legs have no effect on
these paths, and we have kept all earlier separations
fixed. Moreover, in separating $G$ by moves~\ref{move:out} and~\ref{move:successors}, we choose corresponding loops on both sides and give corresponding labels to the resulting words $LG^a$ in equation \eqref{eq:bouquet-separation}. Thus, the separation of $G$ induces the same change of words under $\gamma_A$ and $\gamma_B$, and hence cancels in $\beta=\gamma_B\gamma_A^{-1}$. We are left with precisely the changes of cut and ordering in items (1)--(3) of Proposition~\ref{lem:prepare}.

Since $\Omega_N(h_0)=0$, we have $s_{\le N}(h_0)\in\mathcal M_N(A)$ by Definition \ref{def:discrepancy}. Thus, by Lemma~\ref{lem:periodic-symmetries},
\[
\begin{aligned}
 s_{\leq N}(h_0)
 &=\sum_{\substack{2\leq j<J\\a_j(A)\geq1}}
                  r_j\rho_j
   +\sum_{\substack{1\leq j<J\\a_j(A)\geq2}}
                  \varepsilon_j\iota_j
   +\sum_{j=J}^N w_j\rho_j,
\end{aligned}
\]
where $0\leq r_j<j$, $\varepsilon_j\in\{0,1\}$ and $w_j\in\Z/j$. Indeed, every generator $\rho_j$ or $\iota_j$ with $j\geq J$ is supported entirely on the coordinates from $J$ through $N$, so we may collect all their contributions in the last sum. We will use items (1), (2) and (3) of Proposition~\ref{lem:prepare} to cancel the first, second and third sums, respectively.

By Lemmas~\ref{lem:markers} and~\ref{lem:many-loops},
we have at least $\min\{2,a_j(A)\}$ singletons of
duration $j$ whenever $j<J$. For each term in the
first sum, prescribe $r_j$ applications of
move~\ref{move:cut} at the vertex carrying one such
singleton in the second graph. Since each application
delays every visit to this vertex by one unit, the
resulting action on its unique orbit is
$\sigma^{-r_j}$, contributing $-r_j\rho_j$.

For each term in the second sum with $\varepsilon_j=1$, interchange the positions of two singletons of duration $j$ in the ordering of the second graph. Since the orbit corresponding to a singleton visits level zero precisely once in each period, its least rotation begins at this visit. Thus, the interchange preserves the chosen origins and contributes $\iota_j=-\iota_j$, where the last equality follows directly from equation \eqref{eq:sdef}.

It remains to cancel the third sum. To this end,
we prescribe a single application of move~\ref{move:cut}
at the vertex carrying $G$ in the second graph.
This acts by $\sigma^{-1}$ on every periodic orbit
carried by $G$, fixing each orbit as a set and
rotating it by one step backwards.

Denote by $a_j(G)$ the number of orbits of least period $j$ carried by $G$. Since all its loops have duration at least $J$, we have $a_j(G)=0$ for $j<J$. Thus, by equation \eqref{eq:sg-coordinate}, the contribution of this single application of move~\ref{move:cut} is $-\sum_{j=J}^N a_j(G)\rho_j$. Combining the three contributions, we obtain
\[
          s_{\leq N}(h')
             =\sum_{j=J}^N\bigl(w_j-a_j(G)\bigr)\rho_j.
\]
We need therefore only choose $G$ so that for $J\leq j\leq N$ we have $ a_j(G)\equiv w_j\pmod j$.

We choose the loops of $G$ in order of increasing
duration. Suppose we have already chosen the loops
of duration less than $j$, and denote by $c_j$ the
number of orbits of least period $j$ obtained by
concatenating these previous loops. In particular, $c_J=0$.

Each additional loop of duration $j$ contributes
precisely one orbit of least period $j$, since its
subdivision is a directed cycle of length $j$.
Moreover, such a loop cannot occur together with
another loop in a path of duration $j$. Thus, upon
adding $g_j$ loops of duration $j$, we obtain
\[
                       a_j(G)=c_j+g_j,
\]
without affecting the number of orbits of any
smaller least period.

We therefore choose the unique integer $g_j$ satisfying
\[
              0\leq g_j<j,\qquad
              g_j\equiv w_j-c_j\pmod j.
\]
Proceeding in this way from $J$ through $N$ gives
the desired numbers $g_j$, which we may prescribe
by Lemma~\ref{lem:match-bouquets}. Consequently,
$s_{\leq N}(h')=0$, as required.
\end{proof}

\section{Lifting the prescribed map}\label{sec:frame}
\runningtitle{Lifting the prescribed map}

We now use the agreement of the two timed adjacency
matrices through degree $N$ to obtain a lift of our
prescribed dimension isomorphism by invertible polynomial
matrices which are close to the identity. Recall that, with the mark listed first the presentations obtained in Proposition~\ref{lem:prepare} are
\[
 P_1=\begin{pmatrix}
       1-a&-t^{\ell}\mathbf1^{\mathsf T}\\
       -t^{\ell}\mathbf1&I-C_1
     \end{pmatrix},
 \qquad
 P_2=\begin{pmatrix}
       1-a&-t^{\ell}\mathbf1^{\mathsf T}\\
       -t^{\ell}\mathbf1&I-C_2
     \end{pmatrix},
\]
where $\mathbf1$ denotes the column of $m=2d+3$ ones.
We continue to denote by $h\colon D(P_1)\to D(P_2)$
the dimension isomorphism obtained after recoding.

By Proposition~\ref{lem:prepare}, we already know that
$h$ admits a polynomial lift satisfying
equation \eqref{eq:pointed}. Recall also that, by
Lemma~\ref{lem:maps}, given any lift $P_1X=YP_2$
of $h$, we may replace $X$ and $Y$ by $X+TP_2$ and $Y+P_1T$, respectively, for any polynomial matrix $T$.

We will first use this freedom to obtain a lift of
$h$ of the form $P_1\overline X=\overline YP_2$ where $\overline X=1\oplus X$ and $\overline Y=1\oplus Y$, and $X$ and $Y$ polynomial matrices on the exterior, both close to the identity. Comparing the blocks in this equation, we obtain $(I-C_1)X=Y(I-C_2)$, $\mathbf1^{\mathsf T}X=\mathbf1^{\mathsf T}$ and $Y\mathbf1=\mathbf1$. In particular, the columns of $X$ and the rows of $Y$ must each sum to one.

The advantage of obtaining a lift of this form
is that we can make use of the estimates of
Proposition~\ref{prop:exterior-estimates} on
$(I-C_1)^{-1}$ and $(I-C_2)^{-1}$. Indeed, while
these matrices count only walks avoiding the mark,
the matrices $P_1^{-1}$ and $P_2^{-1}$ count all
walks, and even their marked entries $1+T$ have
infinite $\alpha$-norm by equation \eqref{eq:growth}.

To make both matrices in our lift invertible, we will use the $d+3$ reserved midpoints of Proposition~\ref{lem:prepare}. Recall that each of these vertices has a unique entrance from $*$ and a unique exit to $*$, both of duration $\ell$, and no incident exterior edges. Thus, their generators all represent $t^\ell[\ast]$, so that subtracting the $(d+1)$st midpoint generator from each of the first $d$ gives $d$ representatives of zero, leaving the last two generators untouched. Following the idea of the Fitting--Warfield construction in \cite[proof of Theorem~5.9, p.~88]{BSK}, we will use these differences to modify our lift so that the matrix on relations becomes elementary, while retaining our estimates and the agreement of both matrices with the identity through degree $N$.

\begin{proposition}\label{prop:frame}
For every sufficiently large $N$ there are invertible matrices
$X_0,Y_0$ over $\mathbb{Z}[t]$ of size $m$ such that $P_1\bar X_0=\bar Y_0P_2$ and $h[v]=[v\bar X_0]$. Both $X_0$ and $Y_0$ agree with the identity through degree $N$, and $\max\{\|X_0-I\|_\alpha,\|Y_0-I\|_\alpha\}$ decreases exponentially in $N$.

Moreover, we may arrange that $X_0 = \widehat X \oplus I_2$ and $Y_0 = \widehat Y \oplus I_2$ where $\widehat X$ and $\widehat Y$ have size $m-2$ and $\widehat Y\in\El_{m-2}(\Z[t],(t^N))$. In particular, $[Y_0]_N=0$ in $K_1(\Z[t],(t^N))$.
\end{proposition}

\begin{proof}
We begin by eliminating the $d+3$ reserved midpoints on either side, one at a time, by move~\ref{move:eliminate}. Since each midpoint has just one entrance and one exit, both of duration
$\ell$, we obtain $d+3$ additional direct loops of duration $2\ell$ at $*$. Writing $e$ for the column of $d$ ones and $p=1-a-(d+3)t^{2\ell}$, we are left with
\[
       P=\begin{pmatrix}p&-t^{\ell}e^{\mathsf T}\\-t^{\ell}e&A\end{pmatrix},
       \qquad
       Q=\begin{pmatrix}p&-t^{\ell}e^{\mathsf T}\\-t^{\ell}e&B\end{pmatrix},
\]
where $A\oplus I_{d+3}=I-C_1$ and
$B\oplus I_{d+3}=I-C_2$.

We suppress $\alpha$ in the notation for the norm.
By Proposition~\ref{prop:exterior-estimates}, the
norms of $A^{-1},B^{-1}$ are bounded independently
of $N$, and the same holds for $A,B$ since every
edge is a walk. Moreover, both $A-B$ and $A^{-1}-B^{-1}=A^{-1}(B-A)B^{-1}$ vanish through degree $N$ and have norm
$O(\theta^N)$, where $\theta=\alpha\mu<1$.

Since we applied move~\ref{move:eliminate} only to
exterior vertices, by Lemma~\ref{pointed} and the
discussion following it, the resulting isomorphism
admits a polynomial lift of the form
\[
 P\begin{pmatrix}1&0\\x&X\end{pmatrix}
   =\begin{pmatrix}1&y\\0&Y\end{pmatrix}Q.
\]
Taking $T=0\oplus K$ in Lemma~\ref{lem:maps},
we may make the replacements
\begin{equation}\label{eq:change-pointed-lift}
\begin{aligned}
 x&\longmapsto x-t^{\ell}Ke,
 & X&\longmapsto X+KB,\\
 y&\longmapsto y-t^{\ell}e^{\mathsf T}K,
 & Y&\longmapsto Y+AK
\end{aligned}
\end{equation}
for any polynomial matrix $K$, without changing
the induced map.

To obtain $X+KB=I$ we would have to take $K=F$, where $F=(I-X)B^{-1}$. Let us see what correction is needed to ensure that $x$ and $y$ both vanish. Comparing the four blocks of the lifting equation
gives $AX=YB$, $e^{\mathsf T}x=ye$,
\[
 \begin{aligned}
 y=t^{\ell}e^{\mathsf T}(I-X)B^{-1}
      =t^{\ell}e^{\mathsf T}F, \ \ \text{and} \ \
 x=t^{\ell}A^{-1}(I-Y)e
  =t^{\ell}Fe+t^{\ell}(A^{-1}-B^{-1})e.
 \end{aligned}
\]
Thus, taking $K=F$ in equation \eqref{eq:change-pointed-lift} would eliminate $y$, but would replace $x$ by $t^\ell u$, where
$u=(A^{-1}-B^{-1})e$. To eliminate this remaining term without reintroducing $y$, observe that since $e^{\mathsf T}x=ye$, the preceding identities give $t^\ell e^{\mathsf T}u=e^{\mathsf T}x-ye=0$. We may therefore add $u$ to the first column of $F$
without changing any of its column sums. More precisely, letting $e_1$ denote the first coordinate column and putting $F_0=F+ue_1^{\mathsf T}$, we obtain $t^\ell F_0e=t^\ell Fe+t^\ell u=x$ and $t^\ell e^{\mathsf T}F_0=t^\ell e^{\mathsf T}F=y$ at the same time. We would therefore like to take $K=F_0$ in equation \eqref{eq:change-pointed-lift}. The only
remaining issue is that $F_0$ need not be polynomial.
However, since its entries belong to $\mathcal A_\alpha$,
we may approximate $F_0$ arbitrarily well by truncating
its entries, and since $x$ and $y$ are polynomial,
any sufficiently large truncation of $F_0$ will still
satisfy the same equations.

We explain how to obtain these approximations so that they satisfy the same equations. Choose $q>N$ greater than the degrees of $x,y$
and sufficiently large that
$\|[F_0]_{\geq q}\|<\theta^N$. Since $x,y$ are
polynomial, taking $K=[F_0]_{<q}$ gives $t^{\ell} Ke=[x]_{<q+\ell}=x$ and $t^{\ell}e^{\mathsf T}K=[y]_{<q+\ell}=y$. Thus, applying equation \eqref{eq:change-pointed-lift}
with this choice of $K$ eliminates both off-diagonal
blocks. Moreover,
              \[
 K-F=(A^{-1}-B^{-1})e e_1^{\mathsf T}-[F_0]_{\geq q}
\]
vanishes through degree $N$ and has norm
$O(\theta^N)$, since both terms on the right do.
As $FB=I-X$ and $AF=AB^{-1}-Y$, we have
\[
 \begin{aligned}
 X+KB-I&=(K-F)B, \ \ \text{and} \ \ Y+AK-I&=(A-B)B^{-1}+A(K-F),
 \end{aligned}
\]
so that the same holds for both matrices on the
left by previous estimates.

Writing $X,Y$ for the resulting matrices, we have
obtained a polynomial lift $P\bar X=\bar YQ$ with
\begin{equation}\label{eq:two-sums}
 AX=YB,\qquad e^{\mathsf T}X=e^{\mathsf T},
 \qquad Ye=e,
\end{equation}
where both $X-I$ and $Y-I$ vanish through degree
$N$ and have norm $O(\theta^N)$.

By Lemma~\ref{pointed}, we may apply the same
argument to the inverse isomorphism, obtaining a
lift $Q\bar X'=\bar Y'P$ with the same properties.
Since the composition of these lifts induces the
identity on $D(P)$, Lemma~\ref{lem:maps} gives
a polynomial matrix $T$ with
\[
 TP=0\oplus(XX'-I),\qquad
 PT=0\oplus(YY'-I).
\]
As $P$ is invertible over $\Q(t)$, the first
equality forces the marked row of $T$ to vanish
and the second forces its marked column to vanish.
Writing $T=0\oplus J$, we therefore obtain
\begin{equation}\label{eq:inverse-lift}
 XX'-I=JA,\qquad YY'-I=AJ,\qquad
 Je=0,\qquad e^{\mathsf T}J=0.
\end{equation}
In particular, $J=A^{-1}(YY'-I) = A^{-1}\bigl((Y-I)Y'+(Y'-I)\bigr)$ also vanishes through degree $N$ and has norm
$O(\theta^N)$.

We now restore the $d+3$ reserved midpoints by applying the inverse of move~\ref{move:eliminate} to each of the direct loops of duration $2\ell$ obtained at the beginning of the proof. Since each restored generator represents $t^{\ell}[\ast]$, extending $X$ and $Y$ by the identity on these generators gives a lift of our original isomorphism $h$.

Following the idea of \cite[proof of Theorem~5.9,
p.~88]{BSK}, we will use the first $d+1$ midpoint
generators to obtain an invertible lift, leaving
the last two untouched. To this end, put
\[
 U=\begin{pmatrix}I_d\\-e^{\mathsf T}\end{pmatrix},
 \qquad V=\begin{pmatrix}I_d&0\end{pmatrix},
 \qquad f=\binom e1.
\]
Thus, the columns of $U$ record the differences obtained by subtracting the last of these $d+1$ generators from each of the preceding $d$, and we have $VU=I_d$, $f^{\mathsf T}U=0$ and $Vf=e$. Recall that by equation \eqref{eq:change-pointed-lift}, we may replace $X\oplus I_{d+1}$ and $Y\oplus I_{d+1}$
by
\[
 \begin{aligned}
 \widehat X&=(X\oplus I_{d+1})+K(B\oplus I_{d+1}),\\
 \widehat Y&=(Y\oplus I_{d+1})+(A\oplus I_{d+1})K
 \end{aligned}
\]
without changing the induced isomorphism. Moreover,
the off-diagonal blocks at the mark will remain
zero provided that the rows and columns of $K$
sum to zero.

We would like to choose $K$ so that $\widehat Y$
is elementary and has $Y$ as its upper left block.
To this end, putting $D=U(I-Y)$, and take
\[
                 K=\begin{pmatrix}
                       0&JV\\
                       D&DY'V
                     \end{pmatrix}.
\]
Observe that $De=0$ and $f^{\mathsf T}D=0$, since
$Ye=e$ and $f^{\mathsf T}U=0$. Thus, using $Vf=e$,
$Y'e=e$ and equation \eqref{eq:inverse-lift},
we obtain
\[
 \begin{aligned}
 K\binom ef
    =\binom{Je}{De+DY'e}=0, \ \ \ \text{and} \ \ \ 
 (e^{\mathsf T},f^{\mathsf T})K
    =(0,e^{\mathsf T}JV)=0.
 \end{aligned}
\]
Consequently, the matrices
\[
 \widehat X=
 \begin{pmatrix}
       X&JV\\
       DB&I_{d+1}+DY'V
 \end{pmatrix},
 \qquad
 \widehat Y=
 \begin{pmatrix}
       Y&AJV\\
       D&I_{d+1}+DY'V
 \end{pmatrix}
\]
give, upon extending by the identity on the last
two midpoints, a lift $P_1\bar X_0=\bar Y_0P_2$
of our prescribed isomorphism $h$, where $X_0=\widehat X\oplus I_2$ and $Y_0=\widehat Y\oplus I_2$.

To see why we chose $K$ in this way, recall that
$AJ=YY'-I$ by equation \eqref{eq:inverse-lift}.
Thus, subtracting the first block column of
$\widehat Y$ multiplied on the right by $Y'V$
from the second gives
\[
 \widehat Y
 \begin{pmatrix}I&-Y'V\\0&I\end{pmatrix}
 =
 \begin{pmatrix}
     Y&(YY'-I)V-YY'V\\
     D&I_{d+1}
 \end{pmatrix}
 =
 \begin{pmatrix}Y&-V\\D&I_{d+1}\end{pmatrix}.
\]
Moreover, since $VD=VU(I-Y)=I-Y$, we have
\[
 \begin{pmatrix}I&V\\0&I\end{pmatrix}
 \begin{pmatrix}Y&-V\\D&I\end{pmatrix}
 =
 \begin{pmatrix}I&0\\D&I\end{pmatrix}.
\]
Combining these two equalities and writing
$Y'V=V+(Y'-I)V$, we obtain
\[
 \widehat Y
 =\begin{pmatrix}I&-V\\0&I\end{pmatrix}
  \begin{pmatrix}I&0\\D&I\end{pmatrix}
  \begin{pmatrix}I&V\\0&I\end{pmatrix}
  \begin{pmatrix}I&(Y'-I)V\\0&I\end{pmatrix}.
\]
Since both $D=U(I-Y)$ and $(Y'-I)V$ have entries
in the ideal $(t^{N+1})$, the second and fourth factors are
products of elementary matrices with parameters
in the ideal $(t^{N+1})$. As the first and third factors
are inverses of one another, it follows from the
definition of the relative elementary group that $\widehat Y\in \El_{m-2}(\Z[t],(t^N))$, so in particular we get $[Y_0]_N=0$.
\end{proof}

\section{What short orbits detect in a factorization}\label{sec:detect}
\runningtitle{What short orbits detect in a factorization}

In Proposition~\ref{prop:frame} we obtained a lift
$P_1\bar X_0=\bar Y_0P_2$ of the prescribed dimension
isomorphism. Both $X_0$ and $Y_0$ agree with the identity
through degree $N$, but so far we have obtained $[Y_0]_N=0$. How can we use our choice of cuts in Proposition~\ref{prop:matching-cuts} to show that $[X_0]_N=0$ as well?

Recall from Section~\ref{sec:prelim} that a polynomial unit
$U\equiv I\bmod t^N$ determines a class
$[U]_N\in K_1(\Z[t],(t^N))$. Its vanishing means that, after
adjoining an identity summand, we can write $U$ as a product
of conjugates of elementary additions with parameters in
$(t^N)$. The conjugating matrices may themselves involve terms
of low degree. We will deal with the degrees of the individual
additions and the size of the partial products in
Section~\ref{sec:small}.

To compare the two classes, consider any two square matrices
$P,Q$ of the same size over $\Z[t]$ with $P(0)=Q(0)=I$.
Given polynomial units $X,Y$ with $PX=YQ$, we can pass from
$P$ to $Q$ by following the two arrows below, the second one
backwards.
\[
      P\xrightarrow{\ \text{right multiplication by }X\ }
      PX=YQ
      \xleftarrow{\ \text{left multiplication by }Y\ }Q .
\]
The first arrow takes $[v]$ to $[vX]$. The second fixes row
classes, since multiplying $Q$ on the left by a unit leaves
its row module unchanged. Thus the composite induces $h_X$
given by $h_X[v]=[vX]$. Since we traverse the second arrow
backwards, its contribution to the sign-gyration vector is
subtracted from that of the first.

Suppose that $X,Y\equiv I\bmod t^N$, where $N\ge2$. We will see that, for periods strictly less than $N$, the contribution of each arrow depends only on $X$ and $Y$. The restriction on the period arises because the first coefficient in which a multiplier can differ from the identity has degree $N$. In Proposition~\ref{prop:frame} we have one more degree of agreement, so we can also use the orbits of exact period $N$. It is this extra information that will allow us to conclude that $[X_0]_N=[Y_0]_N$.

For a module isomorphism $h\colon D(P)\to D(Q)$ we compute
$s_{\le m}(h)$ using the companion matrices $T_D(P)$ and
$T_D(Q)$, where $D\ge1$ is at least as large as both degrees.
As in the discussion preceding
Proposition~\ref{prop:matching-cuts}, we order the vertices
by increasing level, retaining the original order within each
level. The coefficient matrices may have negative entries, so we will need to use the integral paths of Section~\ref{sec:edge-invariant}.

Suppose we multiply $P$ by a polynomial unit $U$. Our first
step will be to put the companions of $P$ and $U$ on the
diagonal of a block triangular matrix. The following observation
allows us to compute the contributions of the two blocks
separately.

\begin{lemma}\label{lem:sg-triangular}
Suppose the integral factors $R,S$ of an elementary equivalence
have compatible $2\times 2$ upper triangular \emph{block} forms, with the vertices of each block consecutive and the blocks in the same order on both sides. Then, for every $j\ge2$ we have along the diagonal block factors,
\[
 \operatorname{sgc}_j(R,S)
       =\operatorname{sgc}_j(R_{11},S_{11}) + \operatorname{sgc}_j(R_{22},S_{22}).
\]
The same holds for lower triangular block factors.
\end{lemma}

\begin{proof}
Recall we denoted $L$ as the least positive multiple of $[m!(2m)!]$ greater than twice the absolute value of every 
entry of $R$ and $S$. By equation~\eqref{eq:nonnegative-edge} with $m=j$, we may replace $R,S$ by $\widetilde R,\widetilde S$. We use the same integer $L$ for the full matrices and their diagonal blocks. Since the substitution preserves zeros, both matrices are
still block upper triangular.

Along an alternating path in the bipartite graph the block
index can only increase or stay the same. On a closed path
it must therefore be constant. Even a path of two edges whose
endpoints belong to the same block must stay in that block.
Thus the ordering of the two-edge paths between these endpoints
is exactly the ordering obtained from the diagonal factors.

For each least period, the ordered list of orbit representatives
is consequently the concatenation of the lists for the
diagonal blocks. The bipartite code determined by $\widetilde R,\widetilde S$ acts separately on these lists, so both the sums of the phases and the parities of the permutations add. The result follows from equation~\eqref{eq:sg-coordinate}. For lower triangular factors the block index is nonincreasing and the same argument applies.
\end{proof}

To isolate the contribution of the polynomial unit $U$, we first take $P=I$. For fixed $N\ge2$ and a polynomial unit $U$ with $U(0)=I$, put
\begin{equation}\label{eq:cal-comparisons}
 \psi_N(U)=s_{\le N-1}\bigl(D(I)\longrightarrow D(U)\bigr)
          \in V_{N-1}.
\end{equation}
Both modules are zero, so there is only one isomorphism
between them. Why might its sign-gyration vector be nonzero?
Recall from equation~\eqref{eq:edge-sum} that we sum the
contributions of the edges of an integral path between
\emph{specified presentations}. Although the modules agree,
the companion matrices at the two ends can be different.

We record two changes of presentation which contribute zero.
Increasing the depth $D$ of a companion matrix by one amounts to adjoining a block column of zeros and a block row of the form $(0,\ldots,0,I,0)$. In particular, the new vertices are all sources. Adjoining an identity summand to the polynomial presentation adds a disjoint chain of countdown vertices. In either case we can insert one vertex at a time by equation~\eqref{eq:insertions}, preserving the relative order of the old vertices. The old rows acquire zeros in the new column positions.

Indeed, after the substitution in equation~\eqref{eq:nonnegative-edge}, the zero and identity blocks in the insertion are unchanged. The new vertex still lies on no closed path, and on the old vertices the code is the identity. Thus, every such insertion has zero sign-gyration vector. By additivity we may use different
depths at the two ends of a path and increase either depth
when necessary. In particular, $\psi_N(U\oplus I)=\psi_N(U)$.

Recall how to read a row in the companion matrix of a polynomial
presentation $P=I-\sum_{i=1}^b t^iA_i$. The countdown
relations identify a row $w$ at level $a$ with $t^a[w]$ at
level zero. Substituting into the relations at level zero
gives precisely the rows of $P$. Thus, even for integral
coefficients of either sign, the identification is
\[
 D(I-tT_b(P))\longrightarrow D(P),\qquad
 [(w_0,\ldots,w_{b-1})]\longmapsto
 \left[\sum_{a=0}^{b-1}t^aw_a\right].
\]
Conversely, the map
\[
 D(P)\longrightarrow D(I-tT_b(P)),\qquad
 [w]\longmapsto[(w,0,\ldots,0)]
\]
is well defined by the relations at level zero, and the
countdown relations ensure that it is the inverse of the
preceding map. We moreover have that $\det (I -tT_b(P)) = \det P$.

Now let $B=T_b(U)$ with $b\ge\max\{1,\deg U\}$ and let $r$
be its size. We have $\det(I-tB)=\det U=1$,
where the last equality follows since $U$ is a polynomial
unit with $U(0)=I$. Hence the characteristic polynomial of
$B$ is $\det(xI-B) = x^r\det(I-x^{-1}B) = x^r$.

Since $\Z$ is a principal ideal domain, we may apply
\cite[Theorem~2.4.6]{BS} with all $r$ factors equal to $x$ to write $B$ as an upper triangular matrix, where each diagonal block has size one and entry zero. Reversing the order of the basis if necessary, we obtain
$S\in\GL_r(\Z)$ for which $SBS^{-1}$ is strictly lower
triangular. Since $D(I)$ and $D(U)$ are both zero, any integral path
from the companion of $I$ to $B$ implements the unique
isomorphism between them. We may therefore compute
$\psi_N(U)$ along the path
\begin{equation}\label{eq:nilpotent-route}
 T_b(I)\xrightarrow{\ \text{delete sources}\ }[0]
 \xrightarrow{\ \text{insert sources}\ }SBS^{-1}
 \xrightarrow{\ (S,BS^{-1})\ }B,
\end{equation}
where $[0]$ denotes the one-by-one zero matrix. Indeed,
both $T_b(I)$ and $SBS^{-1}$ are strictly lower triangular,
so each can be obtained from $[0]$ by adjoining its
vertices in order, with each new vertex being a source
at the time of its insertion. As we have seen, inserting
or deleting sources contributes nothing to the
sign-gyration vector. Thus, by equation \eqref{eq:edge-sum},
we need only compute the contribution of the final
change of basis, whence
\[
 \psi_N(U)=
 \bigl(\operatorname{sgc}_j(S,BS^{-1})\bigr)_{2\le j<N}.
\]

We now return to an arbitrary $P$. Right and left
multiplication by $U$ induce different formulas on rows.
The point of the next lemma is that the two contributions
to the sign-gyration vector agree through period $N-1$.

\begin{lemma}\label{lem:jet}
Let $U$ be a polynomial unit with $U\equiv I\bmod t^N$ and let
$P$ be a matrix of the same size over $\Z[t]$ with $P(0)=I$.
Then
\begin{equation}\label{eq:one-sided-comparison}
 s_{\le N-1}(P\longrightarrow PU)=
 s_{\le N-1}(P\longrightarrow UP)=\psi_N(U),
\end{equation}
where the first map multiplies rows by $U$ and the second
fixes them.
\end{lemma}

\begin{proof}
We first describe a change of basis for the companion matrix of a
product of two linear polynomial matrices. For two linear factors $(I-tA)(I-tB)$, the companion
at depth two is the middle matrix on the left in the identity
\[
 \begin{pmatrix}I&-B\\0&I\end{pmatrix}
 \begin{pmatrix}A+B&-AB\\ I&0\end{pmatrix}
 \begin{pmatrix}I&B\\0&I\end{pmatrix}
     =\begin{pmatrix}A&0\\ I&B\end{pmatrix}.
\]
Thus, the change of basis uses the second factor, and the
diagonal blocks occur in the order of multiplication of the two factors. For arbitrary degrees write
\[
 F=I-\sum_{i=1}^p F_it^i,\qquad
 G=I-\sum_{\ell=1}^q G_\ell t^\ell,
\]
where $p,q\ge1$ are any upper bounds for the respective
degrees. We allow trailing zero coefficients. Denote
$T=T_{p+q}(FG)$. We let $H=(H_{ab})_{a,b=0}^{p+q-1}$ be the block matrix given by
\[
 H_{ab}=
 \begin{cases}
 I,&a=b,\\
 -G_{b-a},&0\leq a<p \text{ and } 1\leq b-a\leq q,\\
 0,&\text{otherwise}.
 \end{cases}
\]
Thus, the first $p$ block rows of $H$ are successive
translates of the coefficient row $(I,-G_1,\ldots,-G_q)$
of $G$, while the remaining $q$ block rows agree with
those of the identity matrix. In particular, $H$ is block
upper triangular with identity diagonal blocks and is
therefore invertible over $\Z$.

Just as we had in the case where the factors were linear polynomial matrices, it is straightforward to verify that this change of basis brings the companion matrices of $F$ and $G$ to the diagonal. More precisely,
\begin{equation}\label{eq:companion-product}
 HTH^{-1}=\begin{pmatrix}T_p(F)&0\\ J&T_q(G)\end{pmatrix},
\end{equation}
where $J$ is the $q\times p$ block matrix whose only
nonzero block is $J_{0,p-1}=I$.

Now take $(F,G)=(P,U)$ or $(U,P)$ and put $M=HTH^{-1}$.
Fix $a\geq\max\{1,\deg P\}$ and $b\geq\max\{1,\deg U\}$,
and put $A=T_a(P)$ and $B=T_b(U)$. Applying equation
\eqref{eq:companion-product} to the products $PU$ and
$UP$, we obtain respectively
\[
 M=HTH^{-1}=\begin{pmatrix}A&0\\J&B\end{pmatrix}
 \qquad\text{or}\qquad
 M=HTH^{-1}=\begin{pmatrix}B&0\\J&A\end{pmatrix},
\]
with $T=T_{a+b}(PU)$ or $T=T_{a+b}(UP)$, respectively.
We construct a path from $A$ to $M$ contributing $\psi_N(U)$
and then use the edge $(H,TH^{-1})$ from $M$ to $T$.

Choose $S$ as in equation~\eqref{eq:nilpotent-route} and
let $D=I\oplus S$ in the first case and $D=S\oplus I$ in
the second. The two possibilities for $DMD^{-1}$ are
\[
 \begin{pmatrix}A&0\\SJ&SBS^{-1}\end{pmatrix},
 \qquad
 \begin{pmatrix}SBS^{-1}&0\\JS^{-1}&A\end{pmatrix}.
\]
In the first matrix, insert the vertices of $SBS^{-1}$ in
increasing order. Each new vertex is a source when inserted,
since its column is zero in the part constructed so far.
In the second matrix, insert them in decreasing order.
Each new vertex is then a sink, since its row is zero in
the part constructed so far. In equation~\eqref{eq:insertions}
we listed each new vertex last. Here we insert its row and
column in the indicated positions, keeping the relative order
of the old vertices. This leaves the ordering of the periodic
words unchanged.

By equation~\eqref{eq:insertions}, these steps take an old
row $w$ to $(w,0)$ or $(0,w)$, respectively, and contribute
zero. The edge
\[
          DMD^{-1}\xrightarrow{\ (D,MD^{-1})\ }M
\]
fixes the embedded rows. Its diagonal pairs are $(I,A)$ and $(S,BS^{-1})$ in one order or the other. The first pair gives the identity and the second contributes $\psi_N(U)$ by equation~\eqref{eq:nilpotent-route}. Thus, Lemma~\ref{lem:sg-triangular} gives the asserted contribution for the path from $A$ to $M$.

\smallskip

The edge $(H,TH^{-1})$ acts on rows by right multiplication
by $H$. It suffices to follow a row $w$ at level zero of $A$,
since the classes at this level generate the module over $\Z[t]$.

If $(F,G)=(P,U)$, we inserted the row $w$ at level zero of $M$.
Multiplication by $H$ leaves $w$ at level zero and places
$-wG_\ell$ at level $\ell$ for $1\le\ell\le q$.
In the module for $T_{a+b}(PU)$ the resulting class is
\[
             [w]-\sum_{\ell=1}^q t^\ell[wG_\ell]=[wU].
\]
If $(F,G)=(U,P)$, the first $p$ levels belong to the companion of $U$. Thus, the old row $w$ at level zero of $A$ now occurs at level $p$ of $M$. Multiplication by $H$ fixes it, and its class in the module of $T_{a+b}(UP)$ is $t^p[w]$. We want the
class $[w]$. We therefore precede the path by $p$ copies
of the shift edge $(A,I)$ at $A$, each of which acts by
$t^{-1}$.

The difficulty in the second case is that the $b$ forward shift edges we have prepended may themselves contribute to the sign-gyration vector. To account for this contribution, we repeat the construction with $I$ in place of $U$, replacing $T_b(U)$ by $T_b(I)$ and prepending the same $b$ forward shift edges in the second case. Since $PI=IP=P$, in either case we obtain a path from $T_a(P)$ to $T_{a+b}(P)$ inducing the identity on $D(P)$. On the other hand, we can pass from $T_a(P)$ to $T_{a+b}(P)$ simply by adjoining $b$ levels of sources, which also induces the identity on $D(P)$ and contributes nothing to the sign-gyration vector. By Lemma~\ref{lem:integral-prescribed} and equation~\eqref{eq:edge-sum}, any two paths between these companion matrices inducing the same dimension isomorphism have the same sign-gyration vector. Thus, in either case, the total contribution of the path constructed with $I$ in place of $U$ is zero.

We now subtract the sign-gyration vector of the comparison
path from that of the original path. The contributions of
the shift edges cancel, while those of the paths inserting
the new block give $\psi_N(U)-\psi_N(I)=\psi_N(U)$.
Thus, writing $R=TH^{-1}$ and denoting by $H_0,R_0$ and
$T_0$ the corresponding matrices obtained upon replacing
$U$ by $I$, it remains to show that
\[
 \operatorname{sgc}_j(H,R)=\operatorname{sgc}_j(H_0,R_0)
 \ \ \ \text{for} \ \ \ 2\leq j<N.
\]

The idea is that replacing $U$ by $I$ can only affect
pairs of edges which ascend at least $N-1$ levels,
whereas a pair of edges can descend at most one level.
Thus, no such change can be detected by a periodic orbit
of period less than $N$. To make this precise, for each $k\in\Z$ put
\[
 \mathcal F_k=\{X=(X_{rs}):X_{rs}=0
                         \text{ whenever }s-r<k\}.
\]
Observe that $\mathcal F_k\mathcal F_\ell\subseteq\mathcal F_{k+\ell}$, since a nonzero summand $X_{ru}Y_{us}$ in the product
requires $s-r=(u-r)+(s-u)\geq k+\ell$. By the definitions of $H$ and $T$, and the assumption that $U\equiv I\bmod t^N$, we have
\[
 \begin{array}{lll}
 H,H_0\in\mathcal F_0,
 &\qquad& H-H_0\in\mathcal F_N,\\
 T,T_0\in\mathcal F_{-1},
 && T-T_0\in\mathcal F_{N-1}.
 \end{array}
\]
Indeed, the coefficient of degree $i$ in $G$ occurs on
the $i$-th superdiagonal of $H$, while the coefficient
of degree $i$ in $FG$ occurs in position $(0,i-1)$ of
$T$. In either case the coefficients of degree less
than $N$ are unchanged.

Since $H$ and $H_0$ are block upper triangular with
identity diagonal blocks, their inverses belong to
$\mathcal F_0$. Hence $H^{-1}-H_0^{-1} =H^{-1}(H_0-H)H_0^{-1}\in\mathcal F_N$. It follows that $R,R_0\in\mathcal F_{-1}$ and
\[
 R-R_0
 =(T-T_0)H^{-1}+T_0(H^{-1}-H_0^{-1})
 \in\mathcal F_{N-1}.
\]

We now apply equation \eqref{eq:nonnegative-edge} to both pairs
of factors with a common choice of $L$. Since this
substitution preserves zeros and equalities between
entries, all the preceding support and agreement
conditions remain valid.

Consider a two-edge path from level $r$ to level $s$
through an intermediate level $u$, first along an
$H$-edge and then along an $R$-edge. We have $u-r\geq0$ and $s-u\geq-1$, so that $s-r\geq-1$. Moreover, if either of the two
blocks involved differs from its counterpart in the
comparison path, then $u-r\geq N$ or $s-u\geq N-1$, and consequently $s-r\geq N-1$. The same conclusions
hold with the order of the two factors reversed.

Suppose now that this pair belongs to a closed path of $j$ alternating pairs. Since each of the remaining $j-1$ pairs can descend at most one level, we have $s-r\leq j-1$. Thus, if $j<N$, every two-edge path between these same endpoints uses only unchanged blocks. In particular, the two bipartite graphs give exactly the same ordered lists of two-edge paths between these endpoints, and hence the same edge labels.

It follows that the two bipartite codes agree on
all periodic words of least period less than $N$,
with the same orderings and distinguished
representatives. Their sign-gyration numbers therefore
agree in all these periods, proving equation
\eqref{eq:one-sided-comparison}.
\end{proof}

Let us return to the two arrows at the beginning of the
section. By Lemma~\ref{lem:jet}, we now know that if $PX=YQ$ and
$X,Y\equiv I\bmod t^N$, then $s_{\le N-1}(h_X)=\psi_N(X)-\psi_N(Y)$. Recall that $V_m=\bigoplus_{j=2}^m\Z/j$ and $V_1=0$.
We will show that the assignment $[U]_N\mapsto\psi_N(U)$
defines a homomorphism
$\theta_N\colon K_1(\Z[t],(t^N))\to V_{N-1}$.
If $s_{\le N-1}(h_X)=0$, this merely places $[X]_N-[Y]_N$ in
$\ker\theta_N$. This is where we use the extra degree of
agreement in Proposition~\ref{prop:frame} to get more.

Let $\pi_N\colon V_N\to V_{N-1}$ remove the last coordinate.
The inclusion $(t^{N+1})\subseteq(t^N)$ gives a homomorphism
\[
 r_N\colon K_1(\Z[t],(t^{N+1}))\longrightarrow K_1(\Z[t],(t^N)),
 \ \ \ \text{given by} \ \ \  [U]_{N+1}\longmapsto[U]_N .
\]
Indeed, $\El(\Z[t],(t^{N+1}))\subseteq\El(\Z[t],(t^N))$ by
the definition of the relative elementary group. In applying
$r_N$, we keep the polynomial matrix $U$ itself. Likewise, since $\pi_N$ discards the coordinate corresponding to period $N$, it follows directly from the definition of $\psi_N$ in equation
\eqref{eq:cal-comparisons} that $\pi_N(\psi_{N+1}(U))=\psi_N(U)$.

\begin{lemma}\label{lem:cal}
For each $N\ge2$ there is a surjective homomorphism
$\theta_N\colon K_1(\Z[t],(t^N))\to V_{N-1}$ with kernel
of order $N$ such that the following diagram commutes.
\[
\begin{tikzcd}[column sep=3.8em,row sep=1.8em,ampersand replacement=\&]
 K_1(\Z[t],(t^{N+1}))\arrow[r,"\theta_{N+1}"]\arrow[d,"r_N"']
    \& V_N\arrow[d,"\pi_N"]\\
 K_1(\Z[t],(t^N))\arrow[r,"\theta_N"']
    \& V_{N-1}
\end{tikzcd}
\]
In fact, for each $2\le j<N$ there exists a polynomial unit $U_j$ of size four, congruent to the identity modulo $t^N$, such that $\theta_N([U_j]_N)=\rho_j$. We may arrange that each row of $U_j$ and $U_j^{-1}$ has at most two nonzero entries whose coefficients have absolute value at most $8$. 

Let $P,Q$ be square matrices of the same size over $\Z[t]$
with $P(0)=Q(0)=I$. If $PX=YQ$ and $X,Y$ are polynomial
units congruent to $I$ modulo $t^N$, then
\[
 \theta_N([X]_N-[Y]_N)=s_{\le N-1}(h_X),\ \ \ \text{where} \ \ \ 
 h_X\colon D(P)\longrightarrow D(Q) \ \ \text{is given by} \ \  [v]\longmapsto[vX].
\]
Thus, if $X,Y$ are congruent to $I$ modulo $t^{N+1}$
and $s_{\le N}(h_X)=0$, then $[X]_N=[Y]_N$.
\end{lemma}

\begin{proof}

Let $V$ and $U$ be polynomial units of the same size with
$V(0)=I$ and $U\equiv I\bmod t^N$. In computing $\psi_N(VU)$
we may pass first from $I$ to $V$ and then from $V$ to $VU$.
The first path contributes $\psi_N(V)$ by definition and the
second contributes $\psi_N(U)$ by Lemma~\ref{lem:jet}. Using
left multiplication in the second step gives the same
calculation for $UV$. Thus,
\[
            \psi_N(VU)=\psi_N(UV)=\psi_N(V)+\psi_N(U).
\]
In particular, $\psi_N$ is a homomorphism on the group of units
congruent to $I$ modulo $t^N$. We next show that $\psi_N(U)$ is invariant under conjugation by an arbitrary polynomial unit $W$. Writing $W=DV$ for $D=W(0)$ and $V=D^{-1}W$, we see that it suffices to establish invariance under conjugation by polynomial units whose constant term is the identity and by invertible integer matrices.

For the former, observe that $VUV^{-1}\equiv I\bmod t^N$.
Thus, writing $VU=(VUV^{-1})V$ and applying the preceding
identity twice, we obtain
\[
 \psi_N(V)+\psi_N(U)
 =\psi_N(VU)
 =\psi_N(VUV^{-1})+\psi_N(V),
\]
so that $\psi_N(VUV^{-1})=\psi_N(U)$. It remains to establish invariance under conjugation by $D\in\GL_d(\Z)$. For this, take
$B=T_b(U)$ and let $\Delta$ be the block diagonal matrix
acting by $D$ at each of the $b$ levels. Then
\[
 T_b(DUD^{-1})=\Delta B\Delta^{-1}
     \xrightarrow{\ (\Delta,B\Delta^{-1})\ } B .
\]
After the substitution in equation~\eqref{eq:nonnegative-edge},
the first factor still preserves levels. The second factor
takes each positive level down by one. From level zero it
can only jump to levels at least $N-1$, since $U\equiv I\bmod t^N$.
A closed alternating path must make a jump, and each jump
requires at least $N-1$ countdowns before the next one.
Thus this edge contributes zero through period $N-1$.
Appending it to a path computing $\psi_N(DUD^{-1})$ gives
$\psi_N(DUD^{-1})=\psi_N(U)$.

It remains to check the elementary generators. In the
companion of $E_{ij}(t^N f)$, where $i\ne j$ and $f\in\Z[t]$,
every jump starts over $i$ and ends over $j$. Countdown
edges stay over $j$, so there is no way to return to the
start of the jump. The graph of nonzero entries is therefore
acyclic. Successively deleting sources and sinks gives
$\psi_N(E_{ij}(t^N f))=0$. By conjugation invariance and
additivity, $\psi_N$ vanishes on the relative elementary group.
Since adjoining an identity summand does not change $\psi_N$,
we obtain a homomorphism
\[
 \theta_N\colon K_1(\Z[t],(t^N))\longrightarrow V_{N-1},
 \ \ \ \text{given by} \ \ \  \theta_N([U]_N)=\psi_N(U).
\]
The formula in the discussion preceding the Lemma now yields
\[
       s_{\le N-1}(h_X)=\psi_N(X)-\psi_N(Y)
                       =\theta_N([X]_N-[Y]_N).
\]

If $U\equiv I\bmod t^{N+1}$, we can use the same integral path from $I$ to $U$ in equation~\eqref{eq:cal-comparisons}
for both cutoffs. Passing from period $N$ to period $N-1$
simply drops the last coordinate. Hence
\[
 \theta_N\bigl(r_N([U]_{N+1})\bigr)
       =\psi_N(U)
       =\pi_N\bigl(\psi_{N+1}(U)\bigr)
       =\pi_N\bigl(\theta_{N+1}([U]_{N+1})\bigr),
\]
and the diagram commutes.

Next, we show that $\theta_N$ is surjective. To obtain the generator $\rho_j$ of the $j$th summand of $V_{N-1}$, we will lift forward rotation on a single cycle of length $j$ to two polynomial units which are both congruent to the identity modulo $t^N$.

Fix $2\le j<N$ and write $p=1-t^j$. A single loop of
duration $j$ gives the presentation $(p)$. Adjoining a
generator killed by its own relation gives
$P_j=\diag(p,1)$, with
\[
               D(P_j)\cong\Z[t]/(p),\qquad
               [(v_1,v_2)]\longmapsto v_1\bmod p .
\]
Since $t^j=1$ in this quotient, forward rotation acts by
$t^{-1}=t^{j-1}$. Thus we want the first row of $X$ to
represent $t^{j-1}$ on the first generator. The second
generator gives us room to make both determinants one.

Fix $2\leq j<N$ and let $L=j\left\lceil\frac{2N}{j}\right\rceil$
be the smallest multiple of $j$ which is at least $2N$. Put
\[
             a=1+t^L(t^{j-1}-1),\qquad b=1+t^L(t-1).
\]
Then $a,b\equiv1\bmod t^{2N}$. On the other hand,
$t^L\equiv1\bmod p$, so $a\equiv t^{j-1}$ and $b\equiv t \bmod p$. Consequently $ab-1$ is divisible by both
$t^{2N}$ and $p$. These generate two ideals whose sum is $\mathbb{Z}[t]$ since $t$ is invertible modulo $p$. We may therefore put
\[
 c=\frac{ab-1}{pt^{2N}}\in\Z[t],\qquad
 X=\begin{pmatrix} a&t^N\\ pct^N&b\end{pmatrix},\qquad
 Y=\begin{pmatrix} a&pt^N\\ ct^N&b\end{pmatrix}.
\]
and we get that
\[
 P_jX=\begin{pmatrix}pa&pt^N\\pct^N&b\end{pmatrix}=YP_j,
 \qquad \det X=\det Y=ab-pct^{2N}=1 .
\]
while both $X$ and $Y$ are congruent to $I$ modulo $t^N$.
Multiplication by $X$ sends the class of $(1,0)$ to that
of $(a,t^N)$, which corresponds to $t^{j-1}$ modulo $p$.
Thus, $h_X$ is the map induced by the forward shift on the
companion matrix of $P_j$.

The extra generator gives only a disjoint countdown chain,
so this shift has a single periodic orbit, of least period $j$.
It rotates that orbit by one step and permutes no orbits.
In particular all the signs in equation~\eqref{eq:sg-coordinate}
vanish, including those which could affect the coordinates
at multiples of $j$. Putting $U_j=X\oplus Y^{-1}$, we therefore obtain $\theta_N([U_j]_N)=\theta_N([X]_N-[Y]_N)=\rho_j$. Since the $\rho_j$ for $2\le j<N$ generate $V_{N-1}$, this proves surjectivity of $\theta_N$.

To obtain the asserted uniform bound on the entries of $U_j$ and $U_j^{-1}$, observe that expanding the product in the definition of $a$ and $b$ and canceling the constant term gives $\sum_{n\ge0}|[t^n](ab-1)|\le8$. Since $pc=\frac{ab-1}{t^{2N}}$ and $c= pcp^{-1} = pc\sum_{q\ge0}t^{qj}$,
every coefficient of $pc$ and of $c$ has absolute value at most eight. The same therefore holds for the entries of $X$ and $Y$, and hence also for their inverses, since both are two-by-two matrices of
determinant one. Finally, both $U_j$ and $U_j^{-1}$ are block diagonal with blocks of size two, so each row has at most two nonzero entries.

We now compute the order of $\ker \theta_N$. Apply the relative exact sequence \cite[Theorem~III.5.7.1]{W} to the ideal
$(t^N)$ of $\Z[t]$. The part we need from it is
\[
 K_2(\Z[t])\longrightarrow K_2(\Z[t]/(t^N))
 \longrightarrow K_1(\Z[t],(t^N))
 \longrightarrow K_1(\Z[t])\longrightarrow K_1(\Z[t]/(t^N)).
\]
Since $\Z$ is regular and Noetherian, homotopy invariance
\cite[Theorem~V.6.3]{W} gives, for $i=1,2$, an isomorphism
$K_i(\Z)\to K_i(\Z[t])$ induced by the inclusion of constants, where its inverse is evaluation at zero.

For $i=1$, evaluation at zero factors through reduction
modulo $t^N$. Thus, the rightmost arrow in the exact sequence
is injective. By exactness, the map from $K_2(\Z[t]/(t^N))$
to $K_1(\Z[t],(t^N))$ is surjective, with kernel the image
of $K_2(\Z[t])$. For $i=2$, the same homotopy invariance
shows that this image is precisely the copy of $K_2(\Z)$
given by constants. Evaluation at zero splits the inclusion
of this copy, so
\[
 \begin{aligned}
 K_1(\Z[t],(t^N))
 &\cong K_2(\Z[t]/(t^N))/K_2(\Z)
 &\cong\ker\bigl(K_2(\Z[t]/(t^N))\longrightarrow K_2(\Z)\bigr).
 \end{aligned}
\]
By the computation of Geller and Roberts
\cite[Section~7, Theorem~4, p.~272]{RG}
(see also \cite[Theorem~5.4.3]{BS}), the last group is
isomorphic to $\bigoplus_{j=2}^N\Z/j$. We use only its order.
Since $\theta_N$ is onto, it follows that
\[
        |\ker\theta_N|=\frac{|K_1(\Z[t],(t^N))|}{|V_{N-1}|}
                       =\frac{N!}{(N-1)!}=N .
\]

Finally, suppose now that $X,Y\equiv I\bmod t^{N+1}$ and
$s_{\le N}(h_X)=0$. Applying the formula for the two
multipliers at level $N+1$ gives
\[
            x=[X]_{N+1}-[Y]_{N+1}\in\ker\theta_{N+1}.
\]
By compatibility, $\theta_N(r_Nx)=\pi_N(\theta_{N+1}(x))=0$.
Thus, $x$ belongs to a group of order $N+1$ and $r_Nx$
belongs to one of order $N$. In particular,
\[
            (N+1)r_Nx=r_N((N+1)x)=0,\ \ \text{and} \ \  Nr_Nx=0.
\]
Subtracting gives $[X]_N-[Y]_N=r_Nx=0$.
\end{proof}

Suppose now that $\Omega(h)=0$. For each
sufficiently large $N$, Proposition~\ref{prop:matching-cuts}
allows us to choose the cuts so that the transported map has
zero sign-gyration vector through period $N$. By
Proposition~\ref{prop:frame}, the full multipliers
$\bar X_0=1\oplus X_0$ and $\bar Y_0=1\oplus Y_0$ agree with
the identity modulo $t^{N+1}$. Applying Lemma~\ref{lem:cal}
and using the invariance of stable classes under adjoining
the marked coordinate, we have obtain $ [X_0]_N=[\bar X_0]_N=[\bar Y_0]_N=[Y_0]_N=0$.

\section{Positive moves through the mark}\label{sec:positive}\label{sec:reservoir}
\runningtitle{Positive moves through the mark}

We now turn to the realization of elementary operations on the
exterior. Each of the moves~\ref{move:successors}
and~\ref{move:predecessors} requires an edge of a given duration
between two prescribed vertices. In the absence of such an edge,
we may still obtain one by grouping the edges of a path through
the mark. Thus, interchanging the roles of the mark and the
exterior in equation \eqref{eq:first-return-prelim}, we are led to
consider first returns to the exterior.

Let $P$ be the presentation matrix of a timed graph of the block
form as in equation \eqref{eq:uniform}. Thus, writing $p=1-a$,
we have
\[
 P=\begin{pmatrix}
       p&-t^\ell \mathbf1^{\mathsf T}\\
       -t^\ell \mathbf1&I-C
    \end{pmatrix},
\]
where $C$ is the timed adjacency matrix of the exterior and
$\mathbf1$ is the column of $m$ ones. A first return to the
exterior is either an exterior edge or an arrival at the mark,
followed by a word in the direct loops at the mark and a
departure to the exterior. Since the generating function for
these words, including the empty word, is
$B=p^{-1}=1+a+a^2+\cdots$, the matrix of first returns to the
exterior is
\[
                       D=C+t^{2\ell} B\mathbf1\mathbf1^{\mathsf T}.
\]
The advantage of having arranged for all the legs to have duration $\ell$ is now apparent. For \emph{every} ordered pair of exterior vertices, the number of first returns of duration $j\ge2\ell$ passing through the mark is $[t^{j-2\ell}]B$. We would like to make sufficiently many of these paths available as single edges before carrying out any of the additions. For an integer $L>\ell$, put
\[
        u=[t^{\ell} B]_{<L},\qquad w=t^{\ell}-pu,\qquad
        R=\begin{pmatrix}1&u\mathbf1^{\mathsf T}\\0&I\end{pmatrix}.
\]

\begin{lemma}\label{lem:expand-departures}
For each $L>\ell$, a finite sequence of applications of
move~\ref{move:predecessors} takes the graph of $P$ to a graph
with presentation matrix
\begin{equation}\label{eq:expand}
 P^\#=PR=
 \begin{pmatrix}
 p&-w\mathbf1^{\mathsf T}\\
 -t^\ell \mathbf1&I-C- t^\ell u\mathbf1\mathbf1^{\mathsf T}
 \end{pmatrix}.
\end{equation}
The induced map $D(P)\to D(P^\#)$ is given by $[v]\mapsto[vR]$.
For any two exterior vertices $i,j$, the new edges from $i$ to
$j$ are in duration-preserving bijection with paths from
$i$ to $j$ of duration less than $L+\ell$ whose set of
interior vertices are the mark $\ast$ itself.
\end{lemma}

\begin{proof}
Recall that initially, for each exterior vertex $j$, there
is precisely one edge $d_j$ from $*$ to $j$ and one edge
$f_j$ from $j$ to $*$, both of duration $\ell$. We will
repeatedly apply move~\ref{move:predecessors} to the
departures from the mark, beginning with the edges $d_j$.

To see how this works in each inductive step, suppose that $e$ is a departure from $*$ to $j$ of duration $q$. Its predecessors are
precisely the direct loops at $*$ and the edges $f_i$,
where $i$ ranges over the exterior vertices. Applying
move~\ref{move:predecessors} to $e$ removes it and
replaces it with:
\begin{enumerate}
 \item A departure $ge$ from $*$ to $j$ of duration $s+q$
 for each direct loop $g$ at $*$ of duration $s$.
 \item An exterior edge $f_i e$ from $i$ to $j$ of
 duration $\ell+q$ for each exterior vertex $i$.
\end{enumerate}
Crucially, all the predecessors of $e$ are retained.
Thus, we can repeat the same operation on each of the
new departures. We proceed in increasing order of duration until no
departure of duration less than $L$ remains at $\ast$. This
procedure terminates since each application produces
only finitely many departures, all of strictly greater
duration than the one being replaced.

Fix an exterior vertex $j$. We claim that the departures
to $j$ to which we apply move~\ref{move:predecessors}
are precisely the paths $\omega d_j$ of duration less
than $L$, where $\omega$ is a possibly empty word in
the direct loops at $*$. Indeed, the empty word gives
the original departure $d_j$. For a nonempty word
$\omega=g\omega'$, the departure $g\omega'd_j$ is
created precisely when we apply the move to the shorter
departure $\omega'd_j$. By induction, each such path
occurs exactly once.

Since $B=1+a+a^2+\cdots$ counts words in the direct loops at the mark, the generating polynomial of the departures to $j$ to which we apply the move is $u=[t^\ell B]_{<L}$ (compare \cite[p.~778, (3.1)--(3.2)]{KOR}). Moreover, for each exterior vertex $i$, the application of the move to $\omega d_j$ produces exactly one new edge from $i$ to $j$, corresponding to the path $f_i\omega d_j$. Since $f_i$ has duration $\ell$, this gives the asserted duration-preserving bijection, with generating polynomial $t^\ell u=[t^{2\ell}B]_{<L+\ell}$.

By equation~\eqref{eq:positive}, applying
move~\ref{move:predecessors} to a departure from $*$
to $j$ of duration $q$ acts on the presentation and on
row classes by right multiplication by $I+t^qe_{*j}$.
Since $e_{*j}e_{*k}=0$ for all exterior vertices $j,k$,
the product of these elementary matrices is
\[
 I+u\sum_j e_{*j}
 =\begin{pmatrix}
 1&u\mathbf1^{\mathsf T}\\
 0&I
 \end{pmatrix}
 =R.
\]
Multiplying out gives equation~\eqref{eq:expand}.
\end{proof}

We next estimate how many edges the expansion provides. Fix $0<\alpha<1$ and write $B_j=[t^j]B$. For the graphs of Proposition~\ref{lem:prepare}, every return to the mark of duration less than $2\ell$ consists entirely of direct loops, since leaving the mark and returning requires two legs. Hence, by equation \eqref{eq:first-return-prelim} we have $[B]_{<2\ell}=[(1-H)^{-1}]_{<2\ell}=[1+T]_{<2\ell}$ so that from equation \eqref{eq:leg-choice} we get that $B_j\ge\alpha^{-j}$ for $\ell\le j<2\ell$. Then, note that for $j\ge\ell$ and $i\geq 0$,
\begin{equation}\label{eq:renew}
 B_{i+j}\ge B_iB_j \ \ \text{and} \ \ 
 B_j\ge\alpha^{-j}.
\end{equation}
Indeed, concatenating two words of durations $i$ and $j$ gives
a word of duration $i+j$ from which we recover the two words
by cutting at time $i$. For $j\ge2\ell$, the second inequality
now follows by induction, since $B_j\ge B_\ell B_{j-\ell} \ge\alpha^{-\ell}\alpha^{-(j-\ell)}$. 

To use this estimate for $B_j$ at every stage, we would like our column operations on the exterior to leave the term $t^{\ell} u\mathbf1\mathbf1^{\mathsf T}$ in equation \eqref{eq:expand} unchanged. This holds if the columns of each right multiplier sum to one. The sum of the entries in column $z$ of $I+t^be_{xz}$ is $1+t^b$, so we subtract $t^be_{yz}$ to restore this sum to one. The following allows us to carry out these two operations together.

\begin{lemma}\label{lem:paired-addition}
Let $P_0$ and $P_1$ be presentation matrices of timed graphs
on the same vertex set. Suppose that $P_1=P_0(I+F)$ where $F=t^b(e_x-e_y)e_z^{\mathsf T}$ for distinct vertices $x,y,z$ and $b\ge1$. Then the graphs admit a common presentation obtained by applying
move~\ref{move:predecessors} once to each graph. The resulting
conjugacy from the first shift to the second induces the map $D(P_0)\longrightarrow D(P_1)$ given by $[v]\longmapsto[v(I+F)]$.
\end{lemma}

\begin{proof}
We first verify that the edges needed
to perform these move~\ref{move:predecessors} are present. Write $P_i=I-M_i$ for $i=0,1$. Since $P_1=P_0(I+F)$
and $P_0(0)=I$, we have
\[
 [t^b](M_1-M_0)=-[t^b](P_0F)=-e_{xz}+e_{yz}.
\]
In particular we get that $[t^b](M_0)_{xz}=1+[t^b](M_1)_{xz}\geq1$ and $[t^b](M_1)_{yz}=1+[t^b](M_0)_{yz}\geq1$. Thus, we may choose an edge $e$ from $x$ to $z$ in the first graph and an edge $f$ from $y$ to $z$ in the second, both of duration $b$.

We now apply move~\ref{move:predecessors} to $e$ in the first graph and to $f$ in the second. In both cases the predecessors themselves are retained. By equation \eqref{eq:positive}, the corresponding right multipliers are respectively $E_x=I+t^be_{xz}$ and $E_y=I+t^be_{yz}$. Since $Fe_{yz}=0$, we have $(I+F)E_y=I+F+t^be_{yz}=E_x$ so that $P_1E_y=P_0E_x$. We have therefore obtained the two solid arrows in the following commutative diagram.
\[
\begin{tikzcd}[column sep=2.4em,row sep=2.2em,
               ampersand replacement=\&]
 P_0 \arrow[rr,dashed,"I+F"] \arrow[dr,"E_x"']
     \& \& P_1 \arrow[dl,"E_y"] \\
     \& P_0E_x=P_1E_y \&
\end{tikzcd}
\]

Since the resulting graphs have the same timed adjacency
matrix, we can identify them by matching edges of the
same duration with the same initial and terminal vertices.
Such an identification fixes the vertex classes.

To realize the dashed arrow, we therefore apply
move~\ref{move:predecessors} to $e$, perform the
identification, and then undo the application of
move~\ref{move:predecessors} to $f$. By equation 
\eqref{eq:positive}, the resulting conjugacy acts on
row classes by
\[
 [v]\longmapsto[vE_xE_y^{-1}]
             =[v(I+F)].\qedhere
\]
\end{proof}

Finally, it remains to ensure that each partial product gives a timed graph presentation. In Section~\ref{sec:mixproof} we will expand both graphs as in Lemma~\ref{lem:expand-departures} and perform column operations on the first, and row operations on the second. By transposing the second presentation \emph{after} the expansion we can treat both cases at once. As before, we write $\bar V=1\oplus V$ for the extension of an exterior matrix $V$ to the marked coordinate.

\begin{lemma}\label{lem:positive}\label{lem:reserve-tolerance}
Let $P$ be a timed graph presentation of the block form in equation
\eqref{eq:uniform} with exterior adjacency matrix $C$, and
suppose that $B=(1-a)^{-1}$ satisfies equation \eqref{eq:renew}.
Put $V_0=I$ and $V_i=(I+F_1)\cdots(I+F_i)$ for $1\le i\le s$,
where each $F_i$ is of the form $t^b(e_x-e_y)e_z^{\mathsf T}$ for $b\geq 1$ and distinct exterior vertices $x,y,z$. Suppose that
\[
    (1+\|C\|_\alpha)\max_{0\le i\le s}\|V_i-I\|_\alpha
        <\alpha^{3\ell}.
\]
Then, for every sufficiently large $L$ and either choice of
$S=P^\#$ or $S=(P^\#)^{\mathsf T}$, the successive right
multiplications by $\overline{I+F_i}$ can be carried out by
move~\ref{move:predecessors} and its inverse. For $0\le i\le s$,
the conjugacy up to the $i$-th stage induces the map $D(S)\longrightarrow D(S\bar V_i)$ given by $[v]\longmapsto[v\bar V_i]$.
\end{lemma}

\begin{proof}
Write $C'$ for $C$ or $C^{\mathsf T}$, according to the choice of
$S$. Since $\mathbf1^{\mathsf T}F_i=0$ for each $i$, we have
$\mathbf1^{\mathsf T}V_i=\mathbf1^{\mathsf T}$. The upper
right block of $S$ is either $-w\mathbf1^{\mathsf T}$ or $-t^{\ell} \mathbf1^{\mathsf T}$, so right multiplication by $\bar V_i = 1 \oplus V_i$ leaves it unchanged. It also fixes the first column. Thus, the edges incident to the mark in $S\bar V_i$ are the same as in $S$. By Lemma~\ref{lem:expand-departures}, the exterior adjacency matrix for $S\bar V_i$ is
\[
 \begin{aligned}
  I-(I-C'-t^{\ell} u\mathbf1\mathbf1^{\mathsf T})V_i
        &= C'+t^{\ell} u\mathbf1\mathbf1^{\mathsf T}+E_i,\\
   \text{where} \ \ \ E_i&=(C'-I)(V_i-I).
 \end{aligned}
\]
Here we used $\mathbf1\mathbf1^{\mathsf T}V_i
=\mathbf1\mathbf1^{\mathsf T}$. In particular, only the middle
term on the right depends on $L$. Thus, we may choose $L>\ell$
larger than the degrees of all nonzero entries of the $E_i$
for both choices of $C'$.

Using Definition~\ref{def:weighted-norm} and invariance of the
norm under transposition, we obtain
\[
 \begin{aligned}
 \|E_i\|_\alpha
 &\le\|C'(V_i-I)\|_\alpha+\|V_i-I\|_\alpha\\
 &\le(1+\|C\|_\alpha)\|V_i-I\|_\alpha<\alpha^{3\ell}.
 \end{aligned}
\]
Any nonzero integer coefficient of degree $q<3\ell$ would
contribute at least $\alpha^q>\alpha^{3\ell}$ to this norm, so that there are no non-zero coefficients of such degrees. Now, for $3\ell\leq q<L$, we have $q-2\ell\geq\ell$, so by equation~\eqref{eq:renew},
\[
 \begin{aligned}
 \big|[t^q](E_i)_{jk}\big|
 \leq\alpha^{-q}\|E_i\|_\alpha
 <\alpha^{3\ell-q}
 \leq\alpha^{2\ell-q}
 \leq B_{q-2\ell}
 =[t^q](t^\ell u).
 \end{aligned}
\]
$[t^q](t^\ell u)$ is precisely the number of new exterior edges of duration $q$ from $j$ to $k$ obtained in the expansion. Thus, even if $[t^q](E_i)_{jk}$ is negative, there are sufficiently
many such edges to absorb this contribution. In degrees at least
$L$ the matrix $E_i$ vanishes by our choice of $L$. Thus, every
coefficient of the exterior adjacency matrix is nonnegative.
Since $S(0)=I$ and $V_i(0)=I$, its constant term is zero.

Consequently, each $S\bar V_i$ is a timed graph presentation.
Applying Lemma~\ref{lem:paired-addition} to
$S\bar V_{i-1}$ and $S\bar V_i=S\bar V_{i-1}(\overline{I+F_i})$
gives the required moves at step $i$. Composing the maps on
row classes through this step gives $[v]\mapsto[v\bar V_i]$.
\end{proof}

\section{Small elementary paths}\label{sec:small}\label{sec:control}
\runningtitle{Small elementary paths}

Fix $0<\alpha<1$. To use the positive moves of Section~\ref{sec:positive}, we need a factorization for which every partial product $V_i$ as in Lemma~\ref{lem:positive} stays close to the identity. Suppose that $Z$ is a polynomial unit of size $d\geq4$
with $Z\equiv I\bmod t^{8k}$ and $[Z]_{8k}=0$.
As we explain below, stability and a theorem of Tits
\cite[Proposition~2]{Tits} (see also
\cite[Lemma~2.2]{Iw}) allow us to factor $Z$ into
elementary matrices of the form $I+fe_{ij}$, where
$i\neq j$ and $f\in t^{4k}\Z[t]$. Splitting each
polynomial into signed monomials, with repetitions,
we obtain a factorization
\[
 Z=F_1\cdots F_l,\qquad
 F_i=I\pm t^{b_i}e_{x_i y_i},\qquad b_i\geq4k.
\]
Although each factor satisfies
$\|F_i-I\|_\alpha=\alpha^{b_i}\leq\alpha^{4k}$,
we have no control over the number of factors, and
hence no guarantee that their partial products remain
close to the identity.

Passing to real coefficients, we may consider the continuous path $[0,1]\longrightarrow\GL_d(\mathbb R[t])$ given by $s\longmapsto Z(st)=F_1(st)\cdots F_l(st)$, joining $I$ to $Z$. Since the substitution $t\mapsto st$ multiplies each coefficient of degree $b$ by $s^b$, we have for every $s\in [0,1]$ that $\|Z(st)-I\|_\alpha\leq\|Z-I\|_\alpha$. Write $\|\cdot\|$ for the sum of the $\alpha$-norms of the entries, allowing real coefficients. Expanding a finite product gives
\begin{equation}\label{eq:sub-mult}
  1+\left\|\prod_\nu(I+M_\nu)-I\right\|
  \le\prod_\nu(1+\|M_\nu\|).
\end{equation}
If $S=\sum_\nu\|M_\nu\|<1$, terms of order at least two have
total norm at most $\sum_{j\ge2}S^j=S^2/(1-S)$. For a unit
$I+M$ with $\|M\|<1$, the geometric series gives
$\|(I+M)^{-1}-I\|\le\|M\|/(1-\|M\|)$.

In the course of approximating our path by integral polynomial units, we will encounter matrices of the form $I+vz$, where $v$ is a column and $z$ is a row satisfying $zv=0$. Although these matrices need not be elementary, adjoining a single coordinate allows us to write
\begin{equation}\label{eq:spare-commutator}
 (I+vz)\oplus1=
 \begin{pmatrix}I&v\\0&1\end{pmatrix}
   \begin{pmatrix}I&0\\z&1\end{pmatrix}
   \begin{pmatrix}I&-v\\0&1\end{pmatrix}
   \begin{pmatrix}I&0\\-z&1\end{pmatrix},
\end{equation}
where the last equality follows from $zv=0$. Thus, to ensure that the $V_i$ remain close to the identity, we will need to control the norms of $v$ and $z$ separately.

The following lemma makes this observation quantitative.
The advantage of writing each rank-one perturbation as a
commutator is that, at any stage of the resulting
factorization, at most one commutator has yet to be
completed. Thus, we need to control the norms of the
individual columns and rows only for this last commutator.

\begin{lemma}\label{lem:rank-one-path}
Let $D=(I+v_1z_1)\cdots(I+v_lz_l)$, where each $v_\nu$ is a column and $z_\nu$ is a row of length $d$ with entries in $t\Z[t]$ satisfying $z_\nu v_\nu=0$ and $\|v_\nu\|,\|z_\nu\|\leq\rho$. Then $D\oplus1$ admits a factorization into elementary matrices of the form $I\pm t^be_{pq}$, with $p\ne q$ and $b$ among the degrees of the monomials occurring in the entries of the $v_\nu$ and $z_\nu$, such that every partial product $U$ of this factorization satisfies $\|U-I\|\leq e^S(1+\rho)^4-1$ where $S=\sum_{\nu=1}^l\|v_\nu z_\nu\|$.
\end{lemma}

\begin{proof}
For each $1\leq\nu\leq l$, put $A_\nu=\begin{pmatrix}I&v_\nu\\0&1\end{pmatrix}$ and $B_\nu=\begin{pmatrix}I&0\\z_\nu&1\end{pmatrix}$. Since $z_\nu v_\nu=0$, the preceding observation gives $D\oplus1=[A_1,B_1]\cdots[A_l,B_l]$.

We first explain how to factor each of the matrices $A_\nu^{\pm1}$ and $B_\nu^{\pm1}$ into elementary matrices of the required form. For instance, writing $v_\nu=\sum_{i=1}^m\varepsilon_i t^{b_i}e_{p_i}$ for $\varepsilon_i\in\{-1,1\}$, by splitting each coefficient into signed units without cancellation, we obtain
\[
 A_\nu=\prod_{i=1}^m
       (I+\varepsilon_i t^{b_i}e_{p_i,d+1}).
\]
Indeed, the matrix units appearing in this product
have pairwise zero products. Consequently, for every
$1\leq j\leq m$,
\[
 \left\|\prod_{i=1}^j
 (I+\varepsilon_i t^{b_i}e_{p_i,d+1})-I\right\|
 \leq\sum_{i=1}^j\alpha^{b_i}
 \leq\|v_\nu\|\leq\rho.
\]
The same argument applies to $A_\nu^{-1}$ and
$B_\nu^{\pm1}$. Now let $U$ be a partial product of the resulting
elementary factorization of $D\oplus1$. We may write
\[
 U=\left(\prod_{\nu=1}^j(I+v_\nu z_\nu)\oplus1\right)W,
\]
where $W$ is either the identity or a partial product
of the elementary factorization of the next commutator.
By the preceding argument, $W$ is a product of at most
four matrices, each at distance at most $\rho$ from
the identity. Applying our estimate for finite products,
we obtain
\[
 \begin{aligned}
 1+\|U-I\|
 \leq\prod_{\nu=1}^j(1+\|v_\nu z_\nu\|)(1+\rho)^4
 \leq e^S(1+\rho)^4,
 \end{aligned}
\]
as desired.
\end{proof}

We next approximate a real polynomial matrix $I+M$ by an
integral product $D$ as in Lemma~\ref{lem:rank-one-path}.
The hypothesis $t^{4k}\mid M$ makes the rounding error small
and allows us to divide each monomial between the column and
the row so that both are divisible by $t^{2k}$.

\begin{lemma}\label{lem:integral-approximation}
Fix an integer $d\ge1$ and put $\delta=\alpha^{3k}$.
For every sufficiently large integer $k$ and every
$d\times d$ matrix $M$ over $\mathbb R[t]$ satisfying
\[
     \det(I+M)=1,\ \ \ t^{4k}\mid M,\ \ \ \text{and} \ \ \  \|M\|\le2\delta,
\]
there is a finite product $D=\prod_\nu(I+v_\nu z_\nu)$ in
$\operatorname{SL}_d(\Z[t])$ such that
\begin{equation}\label{eq:round-relative}
     \|D^{-1}(I+M)-I\|<\delta.
\end{equation}
The columns $v_\nu$ and rows $z_\nu$ have entries in
$t^{2k}\Z[t]$ and satisfy
\begin{equation}\label{eq:approximation-bounds}
    z_\nu v_\nu=0,\ \ \ 
    \|v_\nu\|,\|z_\nu\|\le2\alpha^{2k},\ \ \ \text{and} \ \ \ 
    \sum_\nu\|v_\nu z_\nu\|\le18\delta.
\end{equation}
\end{lemma}
\begin{proof}
Rounding the coefficients of $I+M$ may destroy invertibility.
We first approximate $M$ by an integral matrix $N$ which will
be the linear term $\sum_\nu v_\nu z_\nu$ in the product for
$D$. Since $\tr(v_\nu z_\nu)=z_\nu v_\nu=0$, we will need to arrange that $\tr N=0$.

We first observe that the assumption $\det(I+M)=1$
forces $\| \tr M \|$ to be quadratically small.
Indeed, expanding the determinant by multilinearity
in the columns gives
\[
 1=\det(I+M)=1+\tr M+
 \sum_{j=2}^d\sum_{\substack{J\subseteq\{1,\ldots,d\}\\
                            |J|=j}}\det M_{J,J},
\]
where $M_{J,J}$ denotes the principal submatrix of $M$
indexed by $J$. Here, the term $\det M_{J,J}$ is obtained
by choosing the columns indexed by $J$ from $M$ and
expanding along the remaining columns of $I$.

For each $1\leq i\leq d$, put
$r_i=\sum_{k=1}^d\|M_{ik}\|$, so that
$\|M\|=\sum_{i=1}^d r_i$. By the Leibniz formula
and submultiplicativity of the norm,
\[
 \sum_{|J|=j}\|\det M_{J,J}\|
 \leq \sum_{|J|=j}\sum_{\sigma\in\operatorname{Sym}(J)}
       \prod_{i\in J}\|M_{i,\sigma(i)}\| \leq \sum_{|J|=j}\prod_{i\in J}r_i
 \leq\left(\sum_{i=1}^d r_i\right)^j
 =\|M\|^j.
\]
Thus, since $\|M\|\leq2\delta$, for $2\delta<1$ we obtain
\[
 \|\tr M\|\leq\sum_{j=2}^d\|M\|^j
 \leq\frac{4\delta^2}{1-2\delta}
 =O(\delta^2).
\]

Now, for $(p,q)\ne(d,d)$, obtain $N_{pq}$ by rounding the coefficients of $M_{pq}$ to nearest integers. Put $N_{dd}=-\sum_{i<d}N_{ii}$. Then $\tr N=0$, $t^{4k}\mid N$, and
\[
     N_{dd}-M_{dd}=-\tr M-\sum_{i<d}(N_{ii}-M_{ii}).
\]
Each rounding error is at most $1/2$. In the following estimate, only diagonal errors contribute twice, through the correction in the last entry. Hence since $t^{4k}\mid M$,
\[
     \|N-M\|\le\|\tr M\|+d^2\sum_{b\ge4k}\alpha^b
     =\|\tr M\|+\frac{d^2\alpha^{4k}}{1-\alpha}=o(\delta),
\]
since $d$ is fixed and $\alpha^{4k}/\delta=\alpha^k\to0$. In particular, since $\|M \| \leq 2 \delta$, for lage $k$ we have $\|N\|\le3\delta$.

Write the diagonal part of $N$ as $\sum_{i<d}N_{ii}(e_{ii}-e_{dd})$
and use $e_{ii}-e_{dd}=(e_i+e_d)(e_i^{\mathsf T}-e_d^{\mathsf T}) +e_{id}-e_{di}$. Since for $p\ne q$ we have $e_{pq}=e_pe_q^{\mathsf T}$ and $e_q^{\mathsf T}e_p=0$, we get $(e_i^{\mathsf T}-e_d^{\mathsf T})(e_i+e_d)=0$, so we have expressed $N$ as a sum of matrices of the form $fvz$, where $f\in t^{4k}\Z[t]$, $v$ is an integral
column and $z$ is an integral row satisfying $zv=0$.
Moreover, in each case $\|v\|,\|z\|\leq2$. Split the coefficients into signed monomials $\pm t^b$ without cancellation, allowing repetitions. Multiply the column by $t^{2k}$ and the row by $\pm t^{b-2k}$ to obtain $N=\sum_\nu v_\nu z_\nu$.
Since $b\ge4k$, both exponents are at least $2k$ and both norms are at most $2\alpha^{2k}$. The three terms in the identity $e_{ii}-e_{dd}=(e_i+e_d)(e_i^{\mathsf T}-e_d^{\mathsf T}) +e_{id}-e_{di}$ have norms $4,1,1$, respectively. Thus, each diagonal summand
$N_{ii}(e_{ii}-e_{dd})$ contributes at most
$6\|N_{ii}\|$ to the sum of the norms of the resulting
rank-one matrices, while each off-diagonal summand
$N_{pq}e_{pq}$ contributes $\|N_{pq}\|$. Consequently,
\[
 \begin{aligned}
 S=\sum_\nu\|v_\nu z_\nu\|
 \leq\sum_{p\ne q}\|N_{pq}\|
       +6\sum_{i=1}^{d-1}\|N_{ii}\|
 \leq6\|N\|\leq18\delta.
 \end{aligned}
\]
Form $D=\prod_\nu(I+v_\nu z_\nu)$ in any order. Each factor
has determinant one by equation \eqref{eq:spare-commutator} and inverse $I-v_\nu z_\nu$ since $(v_\nu z_\nu)^2=0$. The linear terms
sum to $N$, so for $18\delta<1$ we have
\[
     \|D-I-M\|
 \leq\|D-I-N\|+\|N-M\|
 \leq\frac{S^2}{1-S}+\|N-M\|
 =O(\delta^2)+o(\delta)=o(\delta).
\]
Now, since $\|M\|\leq2\delta$, we have $\|D-I\|\leq\|D-I-M\|+\|M\|=O(\delta)$. Hence, by the geometric series estimate yields $\|D^{-1}-I\| \leq\frac{\|D-I\|}{1-\|D-I\|}=O(\delta)$. Writing $D^{-1}=I+(D^{-1}-I)$, we get
\[
 \begin{aligned}
 \|D^{-1}(I+M)-I\|
 =\|D^{-1}(I+M-D)\|
 \leq(1+\|D^{-1}-I\|)\|I+M-D\|
 =o(\delta),
 \end{aligned}
\]
uniformly in $M$, thereby proving equation \eqref{eq:round-relative}.
\end{proof}

We return to the path $Z(st)$. Lemma~\ref{lem:integral-approximation}
brings the relative error below $\delta$ after each multiplication
by $F_i(st)$. Lemma~\ref{lem:rank-one-path} lets us pass between
two approximations valid at the same $s$. The resulting bound
must be independent of how often we change approximations.

\begin{lemma}\label{lem:small}\label{lem:growingcontrol}
Fix $0<\alpha<1$ and an integer $d\ge4$.
Suppose that $Z=Z(k)\in\GL_d(\Z[t])$ for $k\ge1$, satisfies
\[
     Z\equiv I\bmod t^{8k},\qquad [Z]_{8k}=0,\qquad
     \|Z-I\|_\alpha\longrightarrow0\quad\text{as }k\to\infty.
\]
For each sufficiently large $k$, there is a factorization $Z\oplus1=(I+E_1)\cdots(I+E_r)$, where $r=r(k)$ depends on $k$, and each increment is of the form $E_i=\pm t^b e_{pq}$ for $b\geq 1$ and $p\neq q$, such that
\[
     \max_{0\le i\le r}
     \|(I+E_1)\cdots(I+E_i)-I\|_\alpha
     \longrightarrow0\quad\text{as }k\to\infty.
\]
\end{lemma}
\begin{proof}
Since $\Z[t]$ is Noetherian of Krull dimension two
\cite[1.2 and 10.13(b)]{Eis}, the Bass stable rank satisfies $\operatorname{sr}(t^{8k}\Z[t])\le\operatorname{sr}(\Z[t])
  \le\dim(\Z[t])+1=3$ by \cite[7.1(c) and 9.5]{VS}. Since $d\ge4$, relative stability \cite[7.2(c)]{VS} gives $Z\in\El_d(\Z[t],(t^{8k}))$
from $[Z]_{8k}=0$. As $d\ge3$ and $(t^{8k})=(t^{4k})^2$,
Tits' theorem \cite[2]{Tits}, in the form proved in
\cite[3]{Nica}, gives
\[
  \El_d(\Z[t],(t^{8k}))
  \subseteq\big\langle E_{pq}(f):p\ne q,\ f\in(t^{4k})\big\rangle.
\]
Using $E_{pq}(f+g)=E_{pq}(f)E_{pq}(g)$, split each parameter
into signed monomials with repetitions. This gives
$Z=F_1\cdots F_l$ with each $F_i$ of the form
$I\pm t^b e_{pq}$ for $b\ge4k$ and $p\ne q$.

Put $\delta=\alpha^{3k}$ and $P_i=F_1\cdots F_i$, with $P_0=I$.
Since rounding need not vary continuously with $s$, we fix
the approximations and let $s$ vary. Consider all lists
\[
     Q_0=I,\qquad Q_i=Q_{i-1}D_i\ \ \ \text{for} \ \ \ 1\le i\le l,
\]
where each $D_i$ is a product of factors $I+v_\nu z_\nu$
satisfying equation \eqref{eq:approximation-bounds} with both vectors divisible by $t^{2k}$ over $\Z[t]$. Each $D_i$ has determinant one and is congruent to $I$ modulo $t^{4k}$, as are $Q_i$ and
$Q_i^{-1}$. Associate to each list the set of $s\in[0,1]$
for which the relative errors satisfy
\[
       \|Q_i^{-1}P_i(st)-I\|<\delta\ \ \ \text{for} \ \ \ 0\le i\le l.
\]
This set is relatively open since the finitely many coefficients
depend continuously on $s$.

To see that these sets cover $[0,1]$, fix $s$ and start with
$Q_0=P_0=I$. Suppose we have chosen $Q_0,\ldots,Q_{i-1}$
satisfying the inequalities through $i-1$. The matrix
\[
      Q_{i-1}^{-1}P_i(st)
      =\big(Q_{i-1}^{-1}P_{i-1}(st)\big)F_i(st)
\]
has determinant one and is congruent to $I \bmod t^{4k}$.
Since $\|F_i(st)-I\|=(s\alpha)^b\le\alpha^{4k}$, we get
\[
     \|Q_{i-1}^{-1}P_i(st)-I\|
     \le(1+\delta)(1+\alpha^{4k})-1<2\delta
\]
for large $k$. Lemma~\ref{lem:integral-approximation} therefore
gives $D_i$ with
\[
     \|Q_i^{-1}P_i(st)-I\|
     =\|D_i^{-1}Q_{i-1}^{-1}P_i(st)-I\|<\delta.
\]

Taking empty products gives $Q_i=I$ at $s=0$. At $s=1$ we
can take $Q_i=P_i$, since $\|F_i-I\|\le\alpha^{4k}<18\delta$ and
\[
     I\pm t^b e_{pq}=I+(t^{2k}e_p)(\pm t^{b-2k}e_q^{\mathsf T})
     \ \ \ \text{where} \ \ \ b\ge4k,\ p\ne q.
\]
We claim that the two sets corresponding to the approximations at $s=0$ and $s=1$ can be joined by a finite chain of members of our open cover, with each two consecutive members having nonempty intersection. Indeed, let $A$ be the union of all members of the cover which can be joined to the first set at $s=0$ by such a chain.
Clearly, $A$ is open. Moreover, any member of the cover intersecting $A$ can be appended to an existing chain, and is therefore contained in $A$. Hence the complement of $A$ is the union of the remaining members of the cover, and is also open. Since $A$ is nonempty, the connectedness of $[0,1]$ implies that $A=[0,1]$.

Writing the resulting finite chain of approximations as $Q_0^{(j)},\ldots,Q_l^{(j)}$ for $0\leq j\leq m$, we have $Q_l^{(0)}=I$ and $Q_l^{(m)}=Z$, so that $Z=\prod_{j=1}^m \bigl(Q_l^{(j-1)}\bigr)^{-1}Q_l^{(j)}$. The partial products of this factorization are precisely the matrices $Q_l^{(j)}$, each of which approximates $Z(st)$ for some $s\in[0,1]$, and hence remains close to the identity. It remains to show that, upon adjoining an identity summand, we can refine each factor into elementary additions while retaining control of all the resulting partial products. To this end, fix two consecutive approximations $Q_0,\ldots,Q_l$ and $Q'_0,\ldots,Q'_l$, and choose $s\in[0,1]$ at which both approximations are valid. Write
\[
 H_i=Q_i^{-1}Q'_i
    =\big(Q_i^{-1}P_i(st)\big)\big((Q'_i)^{-1}P_i(st)\big)^{-1}.
\]
Both matrices in parentheses are within $\delta$ of $I$ regardless
of the size of $P_i(st)$. Thus
\[
 \|H_i^{\pm1}-I\|\le\frac{1+\delta}{1-\delta}-1<3\delta .
\]
Recall that $H_i=Q_i^{-1}Q'_i$, so that $H_0=I$ and
$Q_lH_l=Q'_l$. Thus, to pass from $Q_l\oplus1$ to
$Q'_l\oplus1$, it suffices to factor $H_l\oplus1$ into
elementary additions. To this end, write $H_l=W_1\cdots W_l$ where $W_i=H_{i-1}^{-1}H_i$. Since $Q_i=Q_{i-1}D_i$ and $Q'_i=Q'_{i-1}D'_i$, we have
\[
 H_i=D_i^{-1}H_{i-1}D'_i,
 \qquad\text{and hence}\qquad
 W_i=(H_{i-1}^{-1}D_i^{-1}H_{i-1})D'_i.
\]
The advantage of this expression is that we already
have factorizations of $D_i$ and $D'_i$ into matrices
of the form $I+vz$ to which Lemma~\ref{lem:rank-one-path}
applies. We claim that the same is true of $W_i$,
with only a slight change in the estimates.

Indeed, since $zv=0$, we have $(I+vz)^{-1}=I-vz$, so
that inverting $D_i$ simply reverses the order of its
factors and negates each increment. Moreover, we have
\[
 H_{i-1}^{-1}(I-vz)H_{i-1}
 =I-(H_{i-1}^{-1}v)(zH_{i-1}),
 \ \ \ \text{where} \ \ \ 
 (zH_{i-1})(H_{i-1}^{-1}v)=zv=0.
\]
Since $H_{i-1}$ and its inverse are integral polynomial
matrices, the entries of the new column and row remain
divisible by $t^{2k}$. Furthermore, using
$\|H_{i-1}^{\pm1}-I\|<3\delta$, we obtain
\[
 \begin{aligned}
 \|H_{i-1}^{-1}v\|\leq(1+3\delta)\|v\|, \ \ \ 
 \|zH_{i-1}\|\leq(1+3\delta)\|z\|, \ \ \text{and} \ \
 \|H_{i-1}^{-1}vzH_{i-1}\|
 \leq(1+3\delta)^2\|vz\|.
 \end{aligned}
\]
Combining these estimates with those for the factors
of $D'_i$, we may apply Lemma~\ref{lem:rank-one-path}
to $W_i$ with $\rho=2(1+3\delta)\alpha^{2k}$ and $S\leq18\delta\big((1+3\delta)^2+1\big)$. We thus obtain a factorization of $W_i\oplus1$ into
elementary matrices of the form $I\pm t^be_{pq}$,
with $b\geq2k$, such that every partial product $V$
of this factorization satisfies $1+\|V-I\|\leq e^S(1+\rho)^4$.

It remains to control the partial products obtained
by concatenating these factorizations. The crucial
observation is that we need not accumulate the preceding
estimates over all $i$. Indeed, upon completing the
factorizations of $W_1\oplus1,\ldots,W_{i-1}\oplus1$,
we arrive precisely at
\[
 (Q_lW_1\cdots W_{i-1})\oplus1
       =(Q_lH_{i-1})\oplus1,
\]
whose distance from the identity we can estimate
directly. Since $P_l=Z$, we have
\[
 Q_lH_{i-1}
 =Z(st)\big(Q_l^{-1}Z(st)\big)^{-1}H_{i-1}.
\]
Using $\|Q_l^{-1}Z(st)-I\|<\delta$, together with
$\|Z(st)-I\|\leq\|Z-I\|$, we obtain
\[
 1+\|Q_lH_{i-1}-I\|
 \leq(1+\|Z-I\|)\frac{1+3\delta}{1-\delta}.
\]
Thus, every partial product $U$ encountered
during the factorization of $W_i\oplus1$ has the form $U=\big((Q_lH_{i-1})\oplus1\big)V$ where $V$ is as in the previous paragraph, and therefore satisfies
\[
 1+\|U-I\|
 \leq(1+\|Z-I\|)\frac{1+3\delta}{1-\delta}
          e^S(1+\rho)^4.
\]
Since $S=O(\delta)$ and $\rho=O(\alpha^{2k})$, it follows that $\|U-I\|\leq\|Z-I\|+O(\alpha^{2k})\longrightarrow0$. This estimate is uniform both in $i$ and in the choice of the two consecutive approximations.

We have thus constructed an elementary path from
$Q_l\oplus1$ to $Q'_l\oplus1$ with the required control
on all partial products. Concatenating these paths along
the finite chain of approximations joining the constant
list $Q_i=I$ to the list $Q_i=P_i$ gives the desired
factorization of $Z\oplus1$.
\end{proof}

\section{Realizing the prescribed action}\label{sec:mixproof}
\runningtitle{Realizing the prescribed action}

Suppose that $P$ and $Q$ are as in equation \eqref{eq:uniform} and that $X$ and $Y$ are polynomial units satisfying $P\bar X=\bar YQ$,
where $\bar X=1\oplus X$ and $\bar Y=1\oplus Y$. Since $\bar Y$
is invertible, right multiplication by $\bar X$ carries the row
module of $P$ onto that of $Q$. Thus, we have an isomorphism
\[
          D(P)\longrightarrow D(Q),\qquad [w]\longmapsto[w\bar X].
\]
We would like to pass from $P$ to $Q$ by graph moves in such a
way that the resulting conjugacy induces this isomorphism.

Since the upper right and lower left blocks of both $P$ and $Q$ are
$-t^\ell\mathbf1^{\mathsf T}$ and $-t^\ell\mathbf1$,
respectively. Comparing these blocks in the equality
$P\bar X=\bar YQ$, we obtain $-t^\ell\mathbf1^{\mathsf T}X=-t^\ell\mathbf1^{\mathsf T}$ and $-t^\ell\mathbf1=-t^\ell Y\mathbf1$. Thus, cancelling $-t^\ell$ gives $\mathbf1^{\mathsf T}X=\mathbf1^{\mathsf T}$ and $Y\mathbf1=\mathbf1$. In other words, the entries in each column of $X$ and in each row of $Y$ sum to one. Our aim is to factor each of these matrices into elementary operations of the form required in Lemma~\ref{lem:positive}, while keeping all partial products sufficiently close to the identity.

The difficulty is that the elementary additions provided by Lemma~\ref{lem:small} do not preserve column sums. Indeed, adding $t^b$ times column $i$ of the identity matrix to column $j$ changes the sum of the entries in column $j$ to $1+t^b$. We can compensate for this by subtracting $t^b$ times a third column from column $j$. The point is to do so at each step without changing the product of all the factors. This is why we left two midpoints unused in Section~\ref{sec:frame}. One supplies the extra coordinate in Lemma~\ref{lem:small}, and we use the other to make these corrections. We deal with $Y$ by applying the same argument to $Y^{\mathsf T}$.

\begin{lemma}\label{lem:realize-lift}
Fix $0<\alpha<1$, $M>0$, and integers $m\ge6$ and $\ell\ge1$.
There exist an integer $N_0\ge2$ and $\varepsilon>0$ with the
following property. For any two timed graphs $G_1$ and $G_2$ with presentation matrices
\[
 P=\begin{pmatrix}
        1-a&-t^\ell\mathbf1^{\mathsf T}\\
        -t^\ell\mathbf1&I-C_1
     \end{pmatrix},\qquad Q=\begin{pmatrix}
        1-a&-t^\ell\mathbf1^{\mathsf T}\\
        -t^\ell\mathbf1&I-C_2
     \end{pmatrix},
\]
such that $[t^j](1-a)^{-1}\ge\alpha^{-j}$ for $\ell\le j<2\ell$ and $\max_{i=1,2}\|C_i\|_\alpha\le M$, suppose that $N\ge N_0$ and that $X,Y\in\GL_m(\Z[t])$ of the form $X=\widehat X\oplus I_2$ and $Y=\widehat Y\oplus I_2$ satisfy
\[
 \begin{gathered}
 P\bar X=\bar YQ,\qquad X\equiv Y\equiv I\bmod t^N,\\
 [X]_N=[Y]_N=0,\qquad
 \max\{\|X-I\|_\alpha,\|Y-I\|_\alpha\}<\varepsilon.
 \end{gathered}
\]
Then, there is a finite sequence of moves~\ref{move:successors},
\ref{move:predecessors}, and their inverses taking $G_1$ to $G_2$
such that the associated conjugacy $\psi\colon X_{G_1}\to X_{G_2}$
induces the map $\psi_*\colon D(P)\longrightarrow D(Q)$ given by $[w]\longmapsto[w\bar X]$.
\end{lemma}

\begin{proof}
To meet the norm bound in Lemma~\ref{lem:positive} for either graph, it suffices to keep the distance of each partial product from the identity strictly below $\alpha^{3\ell}/(1+M)$. We allow half of this bound for the correction of the column sums and put $\eta=\frac{\alpha^{3\ell}}{2(1+M)}$.

We claim that there is an integer $k\ge1$ such that whenever
$W\in\GL_{m-2}(\Z[t])$ satisfies
\[
   W\equiv I\bmod t^{8k},\qquad [W]_{8k}=0,\qquad
   \|W-I\|_\alpha<1/k,
\]
there is a factorization of $W\oplus1$ as in Lemma~\ref{lem:small}
for which $\|U-I\|_\alpha<\eta$ for every partial product $U$ in the factorization of $W$. Suppose towards a contradiction that no such $k$ exists.
Then, for each $k\ge1$, we may choose
$W_k\in\GL_{m-2}(\Z[t])$ satisfying the equations for $W$ as above,
such that for every factorization $W_k\oplus1=(I+E_1)\cdots(I+E_r)$ with $E_i=\pm t^{b_i}e_{p_iq_i}$ where $b_i\ge1$ and $p_i\ne q_i$, we have
\[
    \max_{0\le j\le r}
    \|(I+E_1)\cdots(I+E_j)-I\|_\alpha\ge\eta.
\]
However, since $m-2\ge4$ and
$\|W_k-I\|_\alpha<1/k\longrightarrow0$, the sequence
$(W_k)_{k\ge1}$ satisfies all the hypotheses of
Lemma~\ref{lem:small}. Thus, for all sufficiently large $k$,
we may choose factorizations of the above form for which
the displayed maximum tends to zero as $k\to\infty$.
Since $\eta>0$ is fixed, this contradicts the choice of
the $W_k$. This proves the claim.

Henceforth, we fix $k$ satisfying the claim and put $N_0=8k$ and
$\varepsilon=1/k$. Let $Z$ denote either $X$ or $Y^{\mathsf T}$, and write $Z=Z'\oplus I_2$, which is afforded by assumption. We have seen in the discussion preceding the Lemma that $\mathbf1^{\mathsf T}X=\mathbf1^{\mathsf T}$ and $Y\mathbf1=\mathbf1$. Thus, in either case, $\mathbf1^{\mathsf T}Z=\mathbf1^{\mathsf T}$.
Since adjoining an identity summand preserves the stable class,
we have $[\widehat{X}]_N=[\widehat{Y}]_N=0$, and $[Z']_N=0$ also when $Z'=(\widehat{Y})^{\mathsf T}$, since transposition preserves the relative elementary group.

Since $N\ge8k$, the inclusion $(t^N)\subseteq(t^{8k})$ gives
$[Z']_{8k}=0$. Moreover, $Z'\equiv I\bmod t^{8k}$ and
$\|Z'-I\|_\alpha=\|Z-I\|_\alpha<1/k$. Applying the claim we proved above to $Z'$, we obtain a factorization in $\GL_{m-1}(\Z[t])$ given by $Z'\oplus1=(I+E_1)\cdots(I+E_s)$ for $E_i=\pm t^{b_i}e_{p_iq_i}$ where $b_i\ge1$ and $1\le p_i,q_i\le m-1$ with
$p_i\ne q_i$, such that every partial product $U$
satisfies $\|U-I\|_\alpha<\eta$. Since $Z=Z'\oplus I_2$, we still have one coordinate at our disposal, which we will use to correct the column sums.

Let $v$ be the row of $m-1$ ones. Given a partial product $U$,
there is a unique way to choose a row $z$ so that the columns of
$\left(\begin{smallmatrix}U&0\\z&1\end{smallmatrix}\right)$
sum to one. Indeed, this amounts to solving $vU+z=v$. We are thus led to
define $F_v\colon\GL_{m-1}(\Z[t])\to\GL_m(\Z[t])$ by
\begin{equation}\label{eq:fill}
 F_v(U)=\begin{pmatrix}U&0\\v(I-U)&1\end{pmatrix}
       =\begin{pmatrix}I&0\\-v&1\end{pmatrix}
         (U\oplus1)\begin{pmatrix}I&0\\v&1\end{pmatrix}.
\end{equation}
The second equality in \eqref{eq:fill} shows that $F_v$ is a
homomorphism. Moreover, $\mathbf1^{\mathsf T}Z=\mathbf1^{\mathsf T}$
gives $v(Z'\oplus1)=v$, so the correction vanishes at the endpoint.
Consequently,
\[
 F_v(I+E_1)\cdots F_v(I+E_s)=F_v(Z'\oplus1)=Z.
\]
For $p,q<m$ with $p\ne q$ we have
\[
 F_v(I\pm t^b e_{pq})
   =\begin{pmatrix}I\pm t^b e_{pq}&0\\
                    \mp t^b e_q^{\mathsf T}&1\end{pmatrix}
   =I\pm t^b(e_p-e_m)e_q^{\mathsf T}.
\]
Interchanging $p$ and $m$ in the difference for the negative sign
gives precisely the form required in Lemma~\ref{lem:positive}. It remains to verify the norm bound on the partial products
and the estimates in equation~\eqref{eq:renew} in order to
apply Lemma~\ref{lem:positive}.

For the norm bound, each partial product in this factorization of $Z$ is of the form $V=F_v(U)$ for the corresponding partial product $U$ above, and in particular $\mathbf1^{\mathsf T} V=\mathbf1^{\mathsf T}$. The entries of $v(I-U)$ are the negatives of the column sums
of $U-I$. Hence, by the triangle inequality,
\[
 \|V-I\|_\alpha
    =\|U-I\|_\alpha+\|v(I-U)\|_\alpha
    \le 2\|U-I\|_\alpha<2\eta.
\]
It follows that for $i=1,2$ and either factorization we have
\[
 (1+\|C_i\|_\alpha)\max_V\|V-I\|_\alpha
       <2(1+M)\eta=\alpha^{3\ell}.
\]

To verify equation~\eqref{eq:renew}, write $B_j=[t^j](1-a)^{-1}$. Since concatenating two words in the direct loops at the mark of durations $i$ and $j$ gives a word of duration $i+j$ from which we can recover both words by cutting at time $i$, we have $B_{i+j}\ge B_iB_j$. Now, for each $j\ge\ell$, write $j=q\ell+r$ with $q\ge0$
and $\ell\le r<2\ell$. By our hypothesis we obtain $B_j\ge B_\ell^q B_r \ge \alpha^{-q\ell}\alpha^{-r} =\alpha^{-j}$. Having verified all the hypotheses of Lemma~\ref{lem:positive}, we may pass from factorizations to graph moves.

Thus, by Lemma~\ref{lem:positive} there exists a sufficiently large $L$ which applies to both factorizations of $X$ and $Y^{\mathsf T}$. More explicitly, we may take $L>\ell$ larger than the degrees of all nonzero entries of
\[
       (C_1-I)(V-I)\qquad\text{and}\qquad
       (C_2^{\mathsf T}-I)(V-I),
\]
where $V$ ranges over the partial products for $X$ and
$Y^{\mathsf T}$, respectively. Since $a$ and $\ell$ are the
same for the two graphs, expanding the departures from the mark
as in equation \eqref{eq:expand} gives $P^\#=PR$ and $Q^\#=QR$ with
\[
 R=\begin{pmatrix}1&u\mathbf1^{\mathsf T}\\0&I\end{pmatrix},
 \qquad u=\big[t^\ell(1-a)^{-1}\big]_{<L}.
\]

Applying Lemma~\ref{lem:positive} to the factorization of $X$
gives a sequence of moves taking $P^\#$ to $P^\#\bar X$.
For the second graph we apply Lemma~\ref{lem:positive} to the factorization of $Y^{\mathsf T}$ starting at $(Q^\#)^{\mathsf T}$. The resulting presentation is then $(Q^\#)^{\mathsf T}\bar Y^{\mathsf T} =(\bar YQ^\#)^{\mathsf T}$. Since transposing the presentation matrix amounts to reversing all the edges of the graph, each application of move~\ref{move:predecessors} becomes an application of move~\ref{move:successors}. The same holds for the inverse moves. Thus, transposing back, we obtain a sequence of left
multiplications taking $Q^\#$ to $\bar YQ^\#$ by move~\ref{move:successors} and its inverse.

Since $\mathbf1^{\mathsf T}X=\mathbf1^{\mathsf T}$, we have
$R\bar X=\bar X R$, and consequently
\[
      P^\#\bar X=PR\bar X=P\bar X R=\bar YQR=\bar YQ^\#.
\]
For each ordered pair of vertices, we may therefore match the
edges of each duration in the two resulting graphs. This gives
the path
\[
 \begin{tikzcd}[column sep=2.4em,ampersand replacement=\&]
 P\arrow[r,"R"]\& P^\#\arrow[r,"\bar X"]\&
 P^\#\bar X=\bar YQ^\#\& Q^\#\arrow[l,"\bar Y"']\&
 Q\arrow[l,"R"']
 \end{tikzcd}
\]
in which the arrow labelled $\bar Y$ acts on the left. The moves and their inverses are time-preserving recodings of the subdivided graphs. Following the path from $P$ to $Q$ gives a conjugacy $\psi\colon X_{G_1}\to X_{G_2}$. To compute $\psi_*$, observe that the identification of the two timed graphs with common presentation matrix $P^\#\bar X=\bar YQ^\#$ merely relabels edges with the
same initial vertex, terminal vertex and duration, and
hence fixes the vertex classes. By equation~\eqref{eq:positive},
the left multiplications arising from move~\ref{move:successors} and their inverses also fix the vertex classes. The first two arrows act on rows by right multiplication by $R$ and $\bar X$, respectively, while traversing the last arrow backwards acts by right multiplication by $R^{-1}$. Since $R\bar X=\bar X R$,
we obtain
\[
     \psi_*[w]=[wR\bar X R^{-1}]=[w\bar X].\qedhere
\]
\end{proof}

It remains to choose the recodings of $X_A$ and $X_B$ so that
the lift of the transported dimension isomorphism satisfies the
hypotheses of Lemma~\ref{lem:realize-lift}. Proposition~\ref{prop:frame}
already gives the vanishing of the class of the change of
relations. We use the freedom in the choice of cuts to obtain
the corresponding assertion for the change of generators.

\begin{proof}[Proof of $(iii) \implies (i)$ in Theorem~\ref{thm:mixing}]  Suppose that $\Omega(h)=0$. If either shift consists of a single point, so does the other, since the shifts have the same periodic orbit counts. In this case the only order automorphism of $\Z$ is the identity, which is realized by the empty chain. Otherwise, choose the marks as in
Lemma~\ref{lem:markers} with $L_0=3$. As in
Section~\ref{sec:separation}, fix $\alpha=\frac12\left(\frac1\lambda+\frac1\mu\right)$ so that $\alpha\mu<1<\alpha\lambda$, where $\lambda$ and $\mu$ are the common Perron eigenvalues of the original shifts and of the exteriors of the marks, respectively.

For each sufficiently large $N$, Proposition~\ref{prop:matching-cuts}
allows us to choose the recodings $\varphi_A\colon X_A\longrightarrow X_{G_1}$ and $\varphi_B\colon X_B\longrightarrow X_{G_2}$ in Proposition~\ref{lem:prepare}, so that, writing $P$ and $Q$ for the respective presentations of $G_1$ and $G_2$, the map
\[
 h'=\varphi_{B*}\circ h\circ\varphi_{A*}^{-1}
          \colon D(P)\longrightarrow D(Q)
\]
satisfies $s_{\le N}(h')=0$ in the common ordering of the
companion matrices.

Although the recodings depend on $N$, the exterior size
$m=2d+3$ with $d\ge4$ and the leg duration $\ell$ were fixed
in Proposition~\ref{lem:prepare} independently of $N$. Moreover, since $a$ and $H$ agree in degrees less than $2\ell$,  equations~\eqref{eq:first-return-prelim} and
\eqref{eq:leg-choice} give $[t^j](1-a)^{-1}=[t^j](1-H)^{-1}
 =[t^j]T\ge\alpha^{-j}$ for $\ell\le j<2\ell$. Moreover, since every exterior edge is an exterior walk, for $i=1,2$ we have
\[
      \|C_i\|_\alpha\le\|(I-C_i)^{-1}\|_\alpha.
\]
By Proposition~\ref{prop:exterior-estimates}, the right-hand
side is bounded independently of $N$ and of the choice of
recodings. We may thus fix a common bound $M$ and choose $N_0$ and
$\varepsilon$ as in Lemma~\ref{lem:realize-lift}, independently of $N$ and of the choice of recodings. It remains to show that, for sufficiently large $N\ge N_0$, we can choose polynomial units $X$ and $Y$ satisfying the remaining hypotheses of that lemma and such that right multiplication by $\bar X$ induces $h'$.

By Proposition~\ref{prop:frame}, there are polynomial units
$X,Y$ of size $m$ which split off $I_2$ on the last two
midpoints and satisfy
\[
 \begin{gathered}
       P\bar X=\bar YQ,\ \ \ h'[w]=[w\bar X],\\
       X\equiv Y\equiv I\bmod t^{N+1},\ \ \ \text{and} \ \ \ [Y]_N=0,
 \end{gathered}
\]
and $\max\{\|X-I\|_\alpha,\|Y-I\|_\alpha\}$ decreases exponentially in $N$. To compare the two classes at level $N$, we use the extra degree of agreement with the identity. Indeed, $P(0)=Q(0)=I$, the multipliers $\bar X$ and $\bar Y$ are congruent to the identity modulo $t^{N+1}$, and recall that the map induced by $\bar X$ satisfies $s_{\le N}(h')=0$. The last assertion of  Lemma~\ref{lem:cal} therefore gives $[\bar X]_N=[\bar Y]_N$. Adjoining the marked coordinate preserves stable classes, so $[X]_N=[\bar X]_N=[\bar Y]_N=[Y]_N=0$. Since both $\|X-I\|_\alpha$ and $\|Y-I\|_\alpha$ tend to zero as $N\to\infty$, we may choose $N\ge N_0$ large enough that both norms are less than $\varepsilon$. We may now finally apply Lemma~\ref{lem:realize-lift} to give a conjugacy $\psi\colon X_{G_1}\to X_{G_2}$ inducing $h'$, so that $\psi_*\circ (\varphi_{A})_* = (\varphi_{B})_* \circ h$. Thus,
\[
  (\varphi_B^{-1}\circ\psi\circ\varphi_A)_*
       =\varphi_{B*}^{-1}\circ h'\circ\varphi_{A*}=h,
\]
and by Corollary~\ref{cor:conj} the conjugacy $\varphi_B^{-1}\circ\psi\circ\varphi_A$ realizes $h$.
\end{proof}

\section{Applications to mixing shifts}\label{sec:examples}
\runningtitle{Applications to mixing shifts}

We first apply Theorem~\ref{thm:mixing} to decide conjugacy for mixing shifts of finite type and to parametrize the strong shift equivalence classes of primitive matrices within a given shift equivalence class. We then characterize, in terms of periodic orbits, those primitive matrices $A$ for which every dimension isomorphism $D_A\to D_B$ is realized, and show that this holds whenever $A$ has size at most two. This applies in particular to full shifts and Baker's examples. Although this characterization
need no longer apply in size three, we show that shift equivalence still implies strong shift equivalence for pairs of primitive $3\times3$ matrices. We conclude with a primitive $4\times 4$ matrix which is shift equivalent but not strong shift equivalent to its transpose.

\subsection{Deciding conjugacy for primitive matrices}\label{sec:primitive-decision}
By the decidability of shift equivalence due to Kim and Roush \cite{KR88}, we can determine whether two primitive matrices $A$ and $B$ admit a dimension isomorphism $h_0\colon D_A\to D_B$. Whenever such an isomorphism exists, we can find one by enumerating
shift equivalences over $\N$. 

Recall from equation~\eqref{eq:obstruction-coset} that
the obstructions of all dimension isomorphisms from
$D_A$ to $D_B$ form the coset $\Omega(h_0)+H(B)$.
Thus, by Theorem~\ref{thm:mixing},
\[
 A\SSE B
 \quad\Longleftrightarrow\quad
 0\in\Omega(h_0)+H(B)
 \quad\Longleftrightarrow\quad
 \Omega(h_0)\in H(B).
\]
By Proposition~\ref{prop:sg-computable}, we can compute both $F(B)$ and $\Omega(h_0)$. It therefore remains to compute the subgroup $H(B)$, which we do by finding finitely many dimension automorphisms of $D_B$ whose obstructions generate $H(B)$. To this end, suppose that $B$ has size $d$ and consider its centralizer over the integers
\[
       \mathcal O\coloneqq\{X\in M_d(\Z):XB=BX\}.
\]
Since $B$ belongs to the center of $\mathcal O$, we may
form the localization $\mathcal O[1/B]\coloneqq\mathcal O[t]/(I-tB)$, where $t$ commutes with the elements of $\mathcal O$.
Here, we formally invert $B$, so that the construction applies
also when $B$ is singular. Every element of $\mathcal O[1/B]$ can be written as $t^qX$ for some $q\geq0$ and $X\in\mathcal O$, and acts on $D_B$ by $[v,n]\longmapsto[vX,n+q]$. In particular, the units of $\mathcal O[1/B]$ induce module automorphisms of $D_B$. Conversely, by Lemma~\ref{lem:stationary}, every module automorphism of $D_B$ is of the form $t^qh_X$, where
there exists $Y\in\mathcal O$ such that $XY=YX=B^{2q}$. Thus, in this case $t^qX$ is a unit of $\mathcal O[1/B]$ with inverse $t^qY$. For $g\in \mathcal O[1/B]^\times$, denote by $u_g$ the corresponding module automorphism and by $\epsilon(g)$ its Perron sign. Since $\epsilon(g)u_g$ is a dimension automorphism, we obtain
the sign-gyration homomorphism $\chi\colon \mathcal O[1/B]^\times\longrightarrow H(B)$ given by $\chi(g)=\Omega(\epsilon(g)u_g)$. Indeed, the Perron sign is multiplicative and the obstruction is additive. The reversal of the order of composition arising from our convention of acting on rows is immaterial since $H(B)$ is abelian. The map $\chi$ is onto since every dimension automorphism is of the form $u_g$ with $\epsilon(g)=1$. For $g=t^qX$ we can compute $\epsilon(g)$ by determining the sign of the algebraic number $c$ for which $Xr_B=c\,r_B$, and hence compute $\chi(g)$ in $F(B)$ by applying
Proposition~\ref{prop:sg-computable} to the polynomial multiplier $\epsilon(g)t^qX$.

The difficulty in computing $H(B)$ is that $B$ need not
be a unit of $\mathcal O$. When it is a unit,
then $\mathcal O[1/B]=\mathcal O$ and $\mathcal O^\times =\{X\in\GL_d(\Z):XB=BX\}$. This is the group of integral points of the algebraic matrix group defined by $XB=BX$, so
\cite[Algorithm~B]{GS} gives a finite generating set for
$\mathcal O^\times$. Since $\chi$ is onto, the images of
these generators under $\chi$ generate $H(B)$. In general, even when $B$ is invertible over $\Q$, the units of $\mathcal O$ together with $B$ need not generate the unit group $\mathcal O[1/B]^{\times}$. 

An \emph{order} in a finite-dimensional $\Q$-algebra $S$
is a unital subring spanned over $\Z$ by a $\Q$-basis of $S$.
We specify an order by such a basis. To compute the unit group
after localization, we first pass to a maximal order, where
we can apply Sch\"onnenbeck's algorithm. We recover the group
we want as the stabilizer of a subset of a finite ring.

\begin{lemma}\label{lem:localized-units}
Let $\Lambda$ be an order in $S=\prod_i M_{n_i}(K_i)$,
where the $K_i$ are number fields, and let $b\in\Lambda$
be central and invertible in $S$. One can compute
$\lambda_1,\ldots,\lambda_s\in\Lambda$ such that
\[
    \Lambda[1/b]^\times
    =\langle b,\lambda_1,\ldots,\lambda_s\rangle.
\]
\end{lemma}

\begin{proof}
Compute a maximal order $\Delta$ containing $\Lambda$
\cite[Proposition~6.1]{BHJ}. For decidability, one can
simply enumerate the orders between $\Lambda$ and its dual
for the nondegenerate pairing $(x,y)\mapsto\tr_\Q(L_{xy})$,
where $L_z$ is left multiplication by $z$ on $S$.
Indeed, the dual contains $\Lambda$ with finite index
and contains every order extending $\Lambda$, since
left multiplication by an element of an order preserves
that order.

By maximality, $\Delta$ contains the central idempotents
of the factors, so $\Delta=\prod_i\Delta_i$ with each
$\Delta_i$ maximal in $M_{n_i}(K_i)$. Write
$b=(\beta_i I_{n_i})_i$ and let $\mathcal P_i$ be the set
of prime ideals of $\mathcal O_{K_i}$ dividing $(\beta_i)$.
To compute generators of $T^\times$ for
$T=\Delta[1/b]=\prod_i\Delta_i[1/\beta_i]$, we apply
Sch\"onnenbeck's algorithm \cite[\S\S4 and~5.1]{Sch} to
the $\mathcal P_i$-unit group of each $\Delta_i$ with
$n_i\ge2$. For $n_i=1$ we apply it to $M_2(\mathcal O_{K_i})$
and take determinants, since $u=\det\diag(u,1)$.

Put $m=[\Delta:\Lambda]$. Then $mT\subseteq \Lambda[1/b] \subseteq T$, and the ring $C=T/mT\cong(\Delta/m\Delta)[1/\bar b]$ is finite and computable. Indeed, in $\Delta/m\Delta$ we divide out by the kernel of multiplication by $\bar b^k$ once these kernels stabilize. Multiplication by $\bar b$ is then injective, and hence bijective.

Let $V$ be the image of $\Lambda$ in $C$. Since $\bar b^{-1}$
is a power of $\bar b$ in $C$, we get that $V$ coincides with the image of $\Lambda[1/b]$. Thus $\Lambda[1/b]$ is the full inverse image of $V$ and, for $g\in T^\times$,
\[
          \bar g V=V\quad\Longleftrightarrow\quad g\Lambda[1/b]=\Lambda[1/b]
          \quad\Longleftrightarrow\quad g\in \Lambda[1/b]^\times.
\]
Let $\mathcal U$ be a finite symmetric generating set for
$T^\times$ computed above. Since $C$ is finite, we can
enumerate the orbit $\mathcal V$ of $V$ under left
multiplication by the images of the elements of $\mathcal U$.
In doing so, we record for each $W\in\mathcal V$ an element
$r_W\in T^\times$ satisfying $\overline{r_W}V=W$.
Indeed, starting with $r_V=1$, whenever we encounter
$\bar u W$ for the first time, we put $r_{\bar u W}=u r_W$.
By Schreier's lemma \cite[Lemma~5]{Lee}, we obtain
\[
 \Lambda[1/b]^\times=\operatorname{Stab}_{T^\times}(V)
 =\big\langle r_{\bar u W}^{-1}u r_W:
     u\in\mathcal U,\ W\in\mathcal V\big\rangle.
\]

Finally, for each generator $g$ obtained above we can find $a\ge0$ such that $b^ag\in\Lambda$ by testing membership in $\Lambda$
for successive values of $a$. Adjoining $b$ to our
generating set allows us to replace each $g$ by $b^ag$
without changing the group generated.
\end{proof}

We return to the homomorphism $\chi$. The rational
centralizer of $B$ need not be semisimple. We will show
that passing to its semisimple quotient loses no information
about $\chi$, allowing us to apply
Lemma~\ref{lem:localized-units}.

\begin{lemma}\label{lem:finite-unit-image}
Given a primitive matrix $B$ over $\N$, one can compute
dimension automorphisms $h_1,\ldots,h_s$ of $D_B$ such that
$H(B)=\big\langle\Omega(h_1),\ldots,\Omega(h_s)\big\rangle$.
\end{lemma}

\begin{proof}
For $B=[1]$ we have $H(B)=0$, so we may take the identity automorphism of $D_B$. Suppose $B\ne[1]$. Since $\chi$ is onto, it suffices to find finitely many units of $\mathcal O[1/B]$ whose images under $\chi$ generate $H(B)$.

Let $E$ be the centralizer of $B$ in $M_d(\Q)$. Since
$XB=BX$ is a homogeneous system of linear equations with
integer coefficients in the entries of $X$, computing the
Smith normal form of its coefficient matrix gives a
$\Z$-basis of $\mathcal O$. This is also a $\Q$-basis of
$E$, since every element of $E$ has a nonzero integer
multiple in $\mathcal O$.

Let $\textup{Jac}(E)$ be the Jacobson radical of $E$.
Applying \cite[Proposition~9.11]{BHJ} to $B$ over $\Q$,
we can explicitly compute the homomorphism
\[
 \rho\colon E\longrightarrow E/\textup{Jac}(E)
          \xrightarrow{\ \cong\ }\prod_i M_{n_i}(K_i),
\]
where the $K_i$ are number fields and $n_i\ge1$.
Since $B$ is central in $E$, each component of $\rho(B)$
is scalar. Let $S$ be the product of the factors on which
this scalar is nonzero, and let $\pi\colon E\to S$ be
$\rho$ followed by the corresponding projection.

Put $\Lambda=\pi(\mathcal O)$ and $b=\pi(B)$. Then
$\Lambda$ is an order in $S$, since it is a unital subring
whose additive group is finitely generated and spans $S$
over $\Q$. To compute a $\Z$-basis of $\Lambda$, fix a $\Q$-basis
of $S$ and let $M$ be the matrix whose rows are the
coordinates of the images under $\pi$ of a $\Z$-basis
of $\mathcal O$. Thus, the integral row span of $M$
is precisely $\Lambda$. Choosing a common denominator
$D\ge1$ for the entries of $M$, we compute the row
Hermite normal form of $DM$. Since integral elementary
row operations preserve the integral row span, the
nonzero rows of this normal form constitute a $\Z$-basis
of $D\Lambda$. Dividing these rows by $D$ gives the
desired $\Z$-basis of $\Lambda$. Since $b$ is
invertible in $S$, we obtain a surjection $\mathcal O[1/B] \longrightarrow \Lambda[1/b]$ given by $t^pZ\longmapsto b^{-p}\pi(Z)$.

Let $J$ be its kernel. We claim that $1+J$ consists of
units on which $\chi$ vanishes. Indeed, let $z=t^pZ\in J$,
so that $\pi(Z)=0$. When $B$ is singular, $\rho(Z)$ may
still be nonzero on the discarded factors, but $\rho(B)$
vanishes there. Thus $\rho(BZ)=0$. Choose
$q>\max\{p,N(B)\}$ and put $X=B^{q-p}Z$. Since $tB=1$
in $\mathcal O[1/B]$ and $q>p$, we have $z=t^qX$ and $X\in\textup{Jac}(E)$. In particular, $X$ is nilpotent since $E$ is finite-dimensional.

The polynomial matrix $U=I+t^qX$ is invertible by the finite geometric series, so its image $1+z$ is a unit of $\mathcal O[1/B]$. Since $X$ commutes with $B$, we have $B(Xr_B)=XBr_B=\lambda_B Xr_B$. By the Perron--Frobenius theorem, the eigenspace of $B$ corresponding to $\lambda_B$ is one-dimensional, so that $Xr_B=cr_B$ for some $c\in\R$. Since $X$ is nilpotent, we have $c=0$. Thus, $(B^q+X)r_B=\lambda_B^q r_B$, and since $1+z=t^q(B^q+X)$, the automorphism $u_{1+z}$ has positive Perron sign.

On $D(I-tB)$ this automorphism is induced by right
multiplication by $U$. Since $U\equiv I\bmod t^q$,
applying Lemma~\ref{lem:cal} to $(I-tB)U=U(I-tB)$
with both multipliers equal to $U$ gives $s_{\le q-1}(u_{1+z})=\theta_q([U]_q-[U]_q)=0$. Restricting to periods through $N(B)$ gives $\chi(1+z)=0$.

Every lift of a unit of $\Lambda[1/b]$ is a unit of $\mathcal O[1/B]$.
Indeed, if $x,y$ lift a unit and its inverse, then
$xy,yx\in1+J$ are invertible, giving $x$ the right inverse
$y(xy)^{-1}$ and the left inverse $(yx)^{-1}y$. Since
the kernel of $\mathcal O[1/B]^\times\to \Lambda[1/b]^\times$ is $1+J$,
the map $\chi$ induces a surjection
$\bar\chi\colon \Lambda[1/b]^\times\to H(B)$. Moreover,
$\bar\chi(b)=\chi(B)=0$ by equation~\eqref{eq:joint-matching},
since the shift given by $(B,I)$ supplies its own
periodic matching.

As $b$ is central and invertible in $S$,
Lemma~\ref{lem:localized-units} gives
$\lambda_1,\ldots,\lambda_s\in\Lambda$ such that
\[
       \Lambda[1/b]^\times
       =\langle b,\lambda_1,\ldots,\lambda_s\rangle.
\]
Solving $\pi(X_i)=\lambda_i$ in the $\Z$-basis of
$\mathcal O$ gives lifts $X_i$ whose images in $\mathcal O[1/B]$ are
units. Computing their Perron signs gives dimension
automorphisms
\[
 h_i=\epsilon(X_i)u_{X_i}\colon D_B\to D_B,\qquad
 [v,n]\longmapsto[\epsilon(X_i)vX_i,n].
\]
Since $\Omega(h_i)=\chi(X_i)=\bar\chi(\lambda_i)$ and
$\bar\chi(b)=0$, their obstructions generate $H(B)$.
\end{proof}

\begin{proof}[Proof of Theorem~\ref{thm:primitive}]
Applying Proposition~\ref{prop:sg-computable} to the identity of $D_B$ gives $F(B)$. Applying it to the dimension automorphisms $h_1,\ldots,h_s$ of Lemma~\ref{lem:finite-unit-image} gives $\Omega(h_1),\ldots,\Omega(h_s)$ in $F(B)$. Since $F(B)$ is finite, we can list the subgroup $H(B)$ generated by these elements.

Given primitive matrices $A$ and $B$, we first decide whether $A\SE B$ by \cite{KR88}. If they are not shift equivalent, they cannot be strongly shift equivalent. Otherwise, by enumerating the lag and the entries of the two matrices implementing a shift equivalence over $\N$, we obtain a dimension isomorphism $h_0\colon D_A\to D_B$. By Proposition~\ref{prop:sg-computable} we can compute $\Omega(h_0)$, and by equation \eqref{eq:intro-coset}
we have
\[
           A\SSE B
       \quad\Longleftrightarrow\quad
           \Omega(h_0)\in H(B).
\]
Since we have computed a generating set for $H(B)$ and $F(B)$ is a finite abelian group, we may enumerate all elements of $H(B)$ and check whether $\Omega(h_0)$ is among them. This completes the decision procedure. In the affirmative case, enumerating chains of elementary strong shift equivalences over $\N$ in order of increasing bounds on their length, matrix sizes and entries eventually produces a chain from $A$ to $B$.
\end{proof}

\begin{proof}[Proof of Corollary~\ref{cor:class-bijection}]
Any other choice of $h_B$ has the form $u\circ h_B$ for some
$u\in\Aut^+(D_A,t)$. Thus, $\Omega(h_B)+H(A)$ is independent of
this choice by additivity. For primitive $B,C$ shift equivalent
to $A$, the dimension isomorphisms from $D_B$ to $D_C$ are
precisely the maps
$h_C^{-1}\circ u\circ h_B$ with $u\in\Aut^+(D_A,t)$.
By Proposition~\ref{prop:sg-additivity}, their obstructions form
the coset
\[
             \Omega(h_B)-\Omega(h_C)+H(A).
\]
By Theorem~\ref{thm:mixing}, this coset contains zero precisely
when $B\SSE C$. Thus $\Theta_A$ is well defined and injective.
Taking $h_A=\mathrm{id}$ gives $\Theta_A([A])=0$.

Next, we show that $\Theta_A$ is surjective. That is, we show that every $f\in F(A)$ occurs as $\Omega(h)$ for some primitive $B$ and some dimension isomorphism $h\colon D_B\to D_A$. For $f=0$ we may take the identity, which also takes care of the one-point shift. Suppose $f\ne0$, put $m=N(A)$ the largest least period missing
from $X_A$, and choose a representative $v=\rho_{j_1}+\cdots+\rho_{j_s}$ of $f$ in $V_m$, allowing repetitions.

Put $r=4s+1$. For each $N>m$, we regard $V_m$ as a
subgroup of $V_{N-1}$ by extending its elements by
zeros. Applying Lemma~\ref{lem:cal}, we may choose
polynomial units $U_{j_i}$ of size four, such that $U_j$ and $U_j^{-1}$ are congruent to the identity modulo $t^N$, and have at most two non-zero entries per row whose coefficients have absolute value at most $8$, and such that
$\theta_N([U_{j_i}]_N)=\rho_{j_i}$. Put $U=\bigoplus_{i=1}^s U_{j_i}^{-1}$ and 
\[
 W=\begin{pmatrix}U&(I-U)\mathbf 1\\0&1\end{pmatrix} = \begin{pmatrix}I&(I-U)\mathbf 1\\0&1\end{pmatrix}
   (U\oplus1).
\]
The additional coordinate ensures that the rows of
$W$ sum to one. Note also that the first factor in the product on the right is a product of elementary matrices with off-diagonal entries in $(t^N)$, we therefore have $\theta_N([W]_N)=\theta_N([U]_N) =-\sum_{i=1}^s\rho_{j_i}=-v$.
Finally, since $U$ is a direct sum of $4 \times 4$ blocks with this property, each row of $U-I$ has at most two nonzero entries, each with coefficients of absolute value at most eight. Thus, every coefficient of $W-I$ has absolute value at most $16$,
independently of $N$.

Since $A\ne[1]$, its Perron value is greater than one.
Apply Lemma~\ref{lem:markers} to $\mathrm{id}_{D_A}$ with
$L_0=3$ and use the first marked graph. In
equation~\eqref{eq:mark-and-v}, the paths from the mark through
the graph of $E$ and back give at least $u_0E^{n-2k}w_0$
first returns of duration $n\ge2k$. This tends to infinity
since $E$ is primitive with Perron value greater than one and
$u_0,w_0$ are nonzero and nonnegative. Choose $N>m$ so that
there are at least $17r+1$ such returns of each duration
$n\ge N$. Take the corresponding $W$ and put
$d=\max\{N,\deg W\}$.

Denote the mark by $p$. Using move~\ref{move:successors}, we repeatedly group each departure $\gamma\colon p\to x$ with $x\ne p$ of duration strictly less than $d$ with its successors. This procedure terminates since there are only finitely many paths of duration less than $d$. Moreover, every first return of duration at most $d$ becomes a single loop at $p$, since each of its proper initial segments has duration less than $d$. Writing the resulting timed adjacency matrix as $\begin{pmatrix}a&u\\z&C\end{pmatrix}$ and denoting $b=17(t^N+\cdots+t^d)$, we have by our choice of $N$ that $[t^n]a\ge17r+1$ for $N\le n\le d$. Thus $a-rb$ is nonnegative and nonzero. Using move~\ref{move:out}, we outsplit $p$ into $p_1,\ldots,p_r,p_0$, partitioning its row as $(a,u)=\sum_{i=1}^r(b,0)+(a-rb,u)$. Since outsplitting duplicates the column corresponding to $p$, the resulting timed adjacency matrix is
\[
 M=\begin{pmatrix}
 b\mathbf 1\mathbf 1^{\T}&b\mathbf 1&0\\
 (a-rb)\mathbf 1^{\T}&a-rb&u\\
 z\mathbf 1^{\T}&z&C
 \end{pmatrix}.
\]
Put $S=\{p_1,\ldots,p_r\}$ and extend $W$ by the identity
on the coordinates corresponding to $p_0$ and the vertices
of the exterior $C$, continuing to denote the resulting
matrix by $W$. Since $W\mathbf 1=\mathbf 1$ and the rows
of $M$ indexed by $S$ are identical, we have $WM=M$. We denote
\[
P:=I-M \ \ \text{and} \ \ Q:=WP=W-M=I-M'
\]
where $M'=M+I-W$. Since $W\equiv I\bmod t^N$ and $\deg W\le d$, the only coefficients that can change are those in entries indexed
by $i,j\in S$ and degrees $N\le n\le d$, for which
\[
       [t^n]M'_{ij}
       =17-[t^n](W-I)_{ij}
       \ge17-16=1.
\]
Thus, $M'$ is nonnegative and has the same coefficient support as
$M$ in every degree.

Since $M$ and $M'$ are timed adjacency matrices with
the same coefficients support in every degree, we may take $D=\deg M=\deg M'$, and the companion matrices $T_D(P)$ and $T_D(Q)$ therefore have the same zero pattern. Successively deleting sources from both matrices, we obtain matrices $B_0$ and $B$, respectively, again with the same zero pattern. These deletions contribute
nothing to the sign-gyration vector.

Since every vertex of the timed graph of $M$ has an
exit and every positive level of its companion has a
countdown edge, $T_D(P)$ has no sinks. As deleting
sources cannot create sinks, $B_0$ is essential.
Moreover, by construction, $X_{B_0}$ is conjugate to
$X_A$ and is therefore mixing. Thus $B_0$ is primitive,
and since $B$ has the same zero pattern as $B_0$, it
is primitive as well.

We next show that $B\SE A$ and identify the obstruction of the corresponding dimension isomorphism. Let $n$ be the common size of $P$ and $Q$. Since $Q=WP$ and $W\in\GL_n(\Z[t])$, we have
\[
 \Z[t]^{1\times n}Q =\Z[t]^{1\times n}WP =\Z[t]^{1\times n}P.
\]
Thus, under the identifications $D_B\cong D(Q)$ and
$D_{B_0}\cong D(P)$, the identity on polynomial rows
induces a module isomorphism $g\colon D_B\longrightarrow D_{B_0}$ given by $[w]_Q\longmapsto[w]_P$. To see that $g$ is a dimension isomorphism, recall that the countdown relations in the companion matrices give $[e_{x_i}^{\T}]=t^i[e_{x_0}^{\T}]$ for every retained vertex $x_i$ at level $i$ over $x$. Since the positive cone is generated over $\N[t]$ by the vertex classes, it is therefore generated by the classes at level zero alone. Consequently, under the above identifications we have,
\[
 \begin{aligned}
 D_B^+=\{[w]_Q:w\in\N[t]^{1\times n}\}, \ \ \text{and} \ \  D_{B_0}^+=\{[w]_P:w\in\N[t]^{1\times n}\},
 \end{aligned}
\]
so that $g(D_B^+)=D_{B_0}^+$.

Now $QI=WP$ is a lift of $g$, with $I$ and $W$ both
congruent to the identity modulo $t^N$. Since deleting
the unused levels of the companion matrices contributes
zero to the sign-gyration vector, Lemma~\ref{lem:cal}
yields
\[
 s_{\le N-1}(g)
 =\theta_N([I]_N-[W]_N)
 =-\theta_N([W]_N)=v.
\]
As $N-1\ge m=N(A)$, projecting onto the first $m$
periods and passing to the quotient gives
$\Omega(g)=f$ by equation~\eqref{eq:stabilize}. Now let $\varphi\colon X_{B_0}\to X_A$ be the conjugacy obtained by reversing the recodings above, and put $h=\varphi_*\circ g$. Then $h\colon D_B\to D_A$ is a dimension isomorphism, so $B\SE A$ by Lemma~\ref{lem:stationary}. Finally, by additivity of $\Omega$ we have $\Omega(h)=\Omega(\varphi_*)+\Omega(g) =0+f=f$. This proves surjectivity of $\Theta_A$.
\end{proof}

\begin{remark}
For a square matrix $A$ over a unital ring $R$, Boyle and
Schmieding \cite[Proposition~4.1 and Theorem~6.5]{BSK}
parametrize the strong shift equivalence classes within the
shift equivalence class of $A$ over $R$ by the quotient
$NK_1(R)/E(A,R)$. Their elementary stabilizer $E(A,R)$ plays
a role analogous to that of $H(A)$ in
Corollary~\ref{cor:class-bijection}.
\end{remark}

\subsection{Matrices of size at most three}

In this subsection we prove Corollary~\ref{cor:all-periods} and apply it to show that whenever one of two primitive matrices has size at most two, shift equivalence implies strong shift equivalence. This includes both the case of full shifts and the examples of Baker \cite{Ba}. We will then see that the same conclusion holds when both matrices have size three, although in that case the equivalent conditions in Corollary~\ref{cor:all-periods} may no longer be satisfied.

\begin{proof}[Proof of Corollary~\ref{cor:all-periods}]
Suppose first that $F(A)=0$. Given a primitive matrix $B$ and a dimension isomorphism $h\colon D_A\to D_B$, we have $F(B)=F(A)=0$, so that $\Omega(h)=0$. Thus, $h$ is realized by Theorem~\ref{thm:mixing}. Conversely, suppose that for every primitive matrix $B$, every dimension isomorphism $D_A\to D_B$ is realized.
Taking $B=A$, we see that every dimension automorphism
of $D_A$ is realized, so that $H(A)=0$ by
Theorem~\ref{thm:mixing}. Moreover, whenever $A\SE B$,
there exists a dimension isomorphism $D_A\to D_B$ by
Krieger's theorem. Since this isomorphism is realized,
we have $A\SSE B$ by Theorem~\ref{thm:mixing}. Thus,
$\mathcal S(A)$ consists of a single element, and
Corollary~\ref{cor:class-bijection} gives $F(A)/H(A)=0$. Since $H(A)=0$, we conclude that $F(A)=0$. The characterization in terms of periodic orbits now follows from Proposition~\ref{prop:vanishing-by-orbits}.
\end{proof}

With the exception of the one-point shift, every mixing
SFT presented by a graph with at most two vertices admits
periodic points of every least period. Thus,  Corollary~\ref{cor:size-two} follows readily from
Corollary~\ref{cor:all-periods}.

\begin{proof}[Proof of Corollary~\ref{cor:size-two}]
Let $h\colon D_A\to D_B$ be a dimension isomorphism.
By passing to $h^{-1}$ if necessary, we may assume that
$A$ has size at most two. If $A=[1]$, then $B$ has Perron
value one, so that $B=[1]$ as well and $h$ is necessarily
the identity. Otherwise, by Corollary~\ref{cor:all-periods}, it suffices to show that $X_A$ admits a point of least period $j$ for
every $j\ge2$.

If $A=[n]$ with $n\ge2$, the periodic repetition of $0^{j-1}1$ gives such a point in the full $n$-shift. Suppose now that $A$ has size two. Since the graph of $A$ is irreducible, there is an edge in each direction between its two vertices. Moreover, one of the vertices must carry a loop, since otherwise every closed walk would have even length. Starting at this vertex, we traverse the two-cycle once and then the loop $j-2$ times. The edge to the other vertex occurs exactly once, so the resulting periodic point
has least period $j$.
\end{proof}

The fact that in Corollary~\ref{cor:size-two} we impose no
restriction on the size of the second matrix is particularly
useful when considering full shifts. Indeed, since the full
$n$-shift admits a presentation by the one-by-one matrix
$[n]$, to determine whether a primitive matrix $A$ of
arbitrary size presents the full $n$-shift, it suffices to
determine whether $A\SE[n]$. As it turns out, this can be
done simply by computing the determinant polynomial of $A$.

\begin{proof}[Proof of Corollary~\ref{cor:full-shift}]
By Corollary~\ref{cor:size-two} we have that $A\SE[n]$ implies $A\SSE[n]$. On the other hand, shift equivalence preserves the
determinant polynomial, and conversely, by Marcus' theorem
\cite[Theorem~7]{Marcus}, if $\det(I-tA)=1-nt$ then
$A\SE[n]$ (see also
\cite[Exercise~2.4.10 and its proof in Exercise~2.11.6]{BS}).
\end{proof}

In Baker's examples we can see
quite explicitly both how the choice of the cuts leads to
equality of the first-return series and why a matching of
the first returns need not, of itself, give a code with a
bounded window.

\begin{example}\label{ex:baker-mark}
Ordering the two vertices as $x,y$, consider the matrices of
Baker \cite{Ba} together with the following intertwiner
\begin{equation}\label{eq:baker-matrices}
 A_k=\begin{pmatrix}1&k+1\\ k&1\end{pmatrix},\qquad
 B_k=\begin{pmatrix}1&k(k+1)\\1&1\end{pmatrix},\qquad
 R=\begin{pmatrix}1&k+1\\1&k\end{pmatrix}.
\end{equation}
For every $k\ge1$ we have $A_kR=RB_k$ and $\det R=-1$.
Since $R$ is strictly positive, $h_R$ is a dimension
isomorphism, and hence is realized by Corollary~\ref{cor:size-two}.

Suppose now that $k\ge2$. Recall the choice of marks in Lemma~\ref{lem:markers}. In order to obtain the same number of returns of each length to the two marks, we would like to exploit the identity
\[
 e_x^{\mathsf T}A_k^{n-1}(Re_x)
    =(e_x^{\mathsf T}R)B_k^{n-1}e_x
             \ \ \ \text{for every }n\ge1.
\]
The left-hand side counts paths of length $n$ from $x$ to itself in the first graph whose last edge belongs to a prescribed collection of entrances into $x$, with multiplicities given by the column $Re_x$. Similarly, the right-hand side counts paths of length $n$
from $x$ to itself in the second graph whose first edge belongs to a prescribed collection of exits from $x$, with multiplicities given by the row $e_x^{\mathsf T}R$. Accordingly, we select the loop at $x$ in both graphs, together with one edge from $y$ to $x$ in the graph of $A_k$ and $k+1$ edges from $x$ to $y$ in that of $B_k$.

We insplit $x$ in the first graph and
outsplit it in the second using moves~\ref{move:in}
and~\ref{move:out}. Denoting the copy corresponding to the
selected edges by $p$ and the other copy by $x'$, we obtain, in the order $p,y,x'$, the adjacency matrices resulting from $A_k$ and $B_k$ by
\[
 \begin{pmatrix}1&k+1&0\\1&1&k-1\\1&k+1&0\end{pmatrix},
 \qquad
 \begin{pmatrix}1&k+1&1\\1&1&1\\0&k^2-1&0\end{pmatrix}.
\]
Since $x'$ has no loop in either graph, we may eliminate it by
move~\ref{move:eliminate}. Writing $w=1+(k-1)t$ and
$f=t+(k^2-1)t^2$, this move yields the two timed graphs $M_1$ and $M_2$, respectively
\[
\begin{tikzcd}[column sep=4.8em,ampersand replacement=\&]
 p \arrow[loop left, "t"] \arrow[r,bend left=18,"(k+1)t"]
 \& y\arrow[loop right,"f"]\arrow[l,bend left=18,"tw"]
\end{tikzcd}
\qquad\qquad
\begin{tikzcd}[column sep=4.8em,ampersand replacement=\&]
 p \arrow[loop left,"t"] \arrow[r,bend left=18,"(k+1)tw"]
 \& y\arrow[loop right,"f"]\arrow[l,bend left=18,"t"]
\end{tikzcd}
\]
For instance, the term $tw$ on the left accounts for the one
direct edge from $y$ to $p$ and the $k-1$ ways of passing
from $y$ to $p$ through $x'$. Apart from the loop at $p$,
every first return to $p$ passes through $y$, where it may
traverse an arbitrary word of loops before returning to $p$.
Thus, both graphs have first-return series given by $H=t+(k+1)t^2w(1-f)^{-1}$. The only difference is that $w$, which occurs on the way back to $p$ in the first graph, occurs on leaving $p$ in the second.

We next identify the map on dimension modules. Writing
$P_i=I-M_i$, we see that $W=\diag(1,w)$ satisfies
$P_1W=WP_2$. To identify the map induced by $W$ in the
original coordinates, recall the isomorphisms $D(P_1)\cong D_{A_k}$ and $D(P_2)\cong D_{B_k}$ are obtained by reversing the graph moves above. Under these identifications, the classes corresponding to $y$ are unchanged, while those corresponding to $p$ are given by
\[
      [p]_1=[e_x^{\mathsf T}],\qquad
      [p]_2=t[e_x^{\mathsf T}R].
\]
Indeed, since we insplit in the first graph,
every continuation from $x$ is allowed from $p$. On the
other hand, since we outsplit in the second graph,
the first edge out of $p$ must be among the selected
edges. Thus, in the original coordinates,
\[
 [p]_2=t\bigl([e_x^{\mathsf T}]+(k+1)[e_y^{\mathsf T}]\bigr)
      =t[e_x^{\mathsf T}R].
\]
Consequently, $W$ induces $t \cdot h_R$, and composing with one
forward shift gives $h_R$. In particular, $W$ induces an
isomorphism even though $\det W=w$ is not a unit in $\Z[t]$.
\end{example}

The difficulty with using the equality of the first-return
series to define a conjugacy is already apparent in the two
graphs above. In order to specify the edge out of $p$ on the
right, we would have to know which of the choices in $w$ is
made upon returning to $p$ on the left. Between these two visits
to $p$ there can be arbitrarily many loops at $y$, and there
are even paths which never visit $p$. As in
Example~\ref{ex:labels}, a conjugacy must make this choice
within a bounded window.

Note that for $k\ge2$ we have
$\det A_k=1-k(k+1)<-2\tr(A_k)$, which is outside the
sufficient ranges in \cite{Ba87,CS}. For $k=2$ a chain due to Baker is given in \cite[Example~7.3.12]{LM}. More recently, Jeandel obtained explicit chains for $k\le 10$ and $k=12$, as well as for
Ashley's eight-state presentation of the full two-shift
\cite[Theorems~2 and~5]{J}.

Let us now turn to primitive matrices of size three.
Already in this case we cannot expect the hypotheses of
Corollary~\ref{cor:all-periods} to hold in general. For
instance, a directed triangle with a loop at one vertex
has a single fixed point and no two-cycle, so that
$F(A)=\Z/2$ by Proposition~\ref{prop:vanishing-by-orbits}.

On the other hand, every path in this graph visits the vertex carrying the loop at least once every three steps. Thus, the difficulty we encountered in Example~\ref{ex:baker-mark} disappears, and we can use a matching of first returns directly to obtain a conjugacy.

\begin{proof}[Proof of Theorem~\ref{thm:three-by-three}]
Suppose first that in one of the graphs, say that of $A$, no
vertex meets every cycle. We will show that every least period $j\geq 3$ occurs in $X_A$, and that there is either a two-cycle or a pair of fixed points. An application of Corollary~\ref{cor:all-periods} would then conclude this case.

If a vertex $v$ carries a loop, then by irreducibility
there is a simple cycle of length $d=2$ or $3$ passing
through $v$. Traversing this cycle once and then the loop
$j-d$ times gives a point of least period $j$ for every
$j\ge3$. Moreover, since $v$ does not meet every cycle,
there is a cycle supported on the remaining two vertices.
This gives either a second fixed point or a two-cycle.

Suppose instead that there are no loops. Since deleting
any vertex leaves a cycle, there must be an edge in each
direction between every pair of vertices. Suppose the vertices are indexed by $\{1,2,3\}$. We may therefore choose the following cycles based at vertex $1$, written in terms of their vertex itineraries, $C=121$, $D=131$ or $E=1231$.
For each $k\ge1$, the concatenations
\[
                     C^{k-1}D,\qquad C^{k-1}E
\]
give points of least periods $2k$ and $2k+1$, respectively,
since each traverses the edge from $3$ to $1$ exactly once.
Thus, whether there are loops or not, in either case Corollary~\ref{cor:all-periods} gives $A\SSE B$.

It remains to consider the case where in each graph we can choose a vertex meeting \emph{every} cycle. Deleting the chosen vertex leaves an acyclic graph, so we may eliminate the other two vertices successively by move~\ref{move:eliminate}. Indeed, eliminating either of these vertices cannot create a loop at the other, since such a loop would correspond to a cycle avoiding the chosen vertex. The resulting timed graphs have a single vertex and one loop for each first return to the chosen vertex, of duration equal to the length of the return.

Denote the two resulting loop polynomials by $f_A$ and
$f_B$, which are precisely the first-return polynomials
at the chosen vertices. Since deleting the chosen vertex
in either graph leaves an acyclic graph, the corresponding
exterior adjacency matrices are nilpotent. Thus, by
equation~\eqref{eq:first-return-prelim}, we have
\[
        1-f_A=\det(I-tA)=\det(I-tB)=1-f_B,
\]
where the middle equality follows from $A\SE B$.

We may therefore identify the two resulting timed graphs by matching their loops of each duration. Since move~\ref{move:eliminate} induces a conjugacy, we obtain a conjugacy from $X_A$ to $X_B$ by performing the eliminations on the first graph, applying the matching and reversing the eliminations on the second graph. Hence $A\SSE B$.
\end{proof}

\subsection{A matrix of size four and its transpose}

By Corollary~\ref{cor:size-two} and Theorem~\ref{thm:three-by-three}, any pair of primitive $n\times n$ matrices giving a counterexample to Williams' conjecture must satisfy $n\ge4$. The following example shows that this bound is sharp, even if we require that one matrix be the transpose of the other. Moreover, we will see that in this example all three strong shift equivalence classes within the shift equivalence class of $A$ admit representatives of
size four.

\begin{example}\label{ex:four-by-four}
The primitive matrices
\[
 A=\begin{pmatrix}
 1&1&0&0\\
 0&1&1&0\\
 0&0&1&1\\
 18&0&0&0
 \end{pmatrix},\qquad
 A_1=\begin{pmatrix}
 1&2&0&0\\
 0&1&1&0\\
 0&0&1&1\\
 9&0&0&0
 \end{pmatrix}\qquad
 A_2=\begin{pmatrix}
 1&1&0&0\\
 0&1&2&0\\
 0&0&1&1\\
 9&0&0&0
 \end{pmatrix}
\]
are pairwise shift equivalent and not strong shift equivalent.
They represent all the strong shift equivalence classes of  primitive matrices shift equivalent to $A$ over $\N$. In fact, both $A_1$ and $A_2$ are not strong shift equivalent to their respective transposes.
\end{example}

\begin{proof}
To compute the classes, put $D_i=\diag(2I_i,I_{4-i})$ and
$A_i=D_iAD_i^{-1}$ for $i=0,1,2$. These graphs are strongly connected and have loops, so the matrices are primitive. Going around the cycle once and repeating a loop gives every least period from four onwards. There are three fixed points and no orbits of least period two or three. Interchanging two fixed points accounts for the period-two coordinate, so $F(A)=\Z/3$ and $\Omega(h)=s_3(h)$ by Lemma~\ref{lem:periodic-symmetries}. To establish that $A_0,A_1,A_2$ are shift equivalent over $\N$, for each $i=0,1$ put
\[
 \Delta_i=D_{i+1}D_i^{-1},\qquad
 R_i=(3I-A_i)\Delta_i^{-1},\qquad
 S_i=3R_i^{-1}-\Delta_i.
\]
Thus, $\Delta_i$ is the identity matrix with its $(i+1)$'st
diagonal entry replaced by $2$, and $A_{i+1}=\Delta_i A_i\Delta_i^{-1}$. Since the $(i+1)$'st column of $3I-A_i$ is even, $R_i$ is integral. Moreover, since $\det(xI-A_i)=x(x-1)^3-18$, we have
\[
 \det R_i=\frac{\det(3I-A_i)}{\det\Delta_i}
         =\frac{3\cdot 2^3-18}{2}=3.
\]
Hence $3R_i^{-1}=\operatorname{adj}(R_i)$ is integral, and so is $S_i$. A direct computation gives
\[
 \begin{aligned}
 R_iS_i=3I-R_i\Delta_i=A_i, \qquad
 S_iR_i=3I-\Delta_i R_i
        =\Delta_i A_i\Delta_i^{-1}=A_{i+1}.
 \end{aligned}
\]

Let $\lambda$ be the common Perron value of $A_0,A_1,A_2$, and choose a right Perron vector $r$ of $A$. Since $A_i=D_iAD_i^{-1}$, the vector $r_i=D_ir$ is a right Perron vector of $A_i$ for each $i=0,1,2$. Moreover, $\lambda(\lambda-1)^3=18$ implies that $\lambda<3$. Thus, for $i=0,1$ we have
\[
 R_i r_{i+1}
   =R_i\Delta_i r_i
   =(3I-A_i)r_i
   =(3-\lambda)r_i>0.
\]
The Perron sign criterion in Section~\ref{sec:prelim}, shows each integral edge $(R_i,S_i)$ induces a dimension isomorphism from $D_{A_i}$ to $D_{A_{i+1}}$, so from Lemma~\ref{lem:stationary} we get that $A_0\SE A_1\SE A_2$ over $\N$.

We claim that for each $i=0,1,2$ and every dimension isomorphism $h_i\colon D_{A_i}\to D_A$, we have $s_3(h_i)=i$ in $\Z/3$. By Lemma~\ref{lem:stationary}, we may write $h_i=t^{q_i}h_{X_i}$ for some $q_i\ge1$ and integral matrices $X_i,Y_i$ satisfying $ A_iX_i=X_iA$ and $Y_iX_i=A^{2q_i}$. In particular, putting $M=\Z^{1\times4}$, we have $MA^{2q_i}\subseteq MX_i$. We first determine the form of $X_i$ modulo nine.
Since $A_i=D_iAD_i^{-1}$, we have
\[
       A(D_i^{-1}X_i)
       =D_i^{-1}A_iX_i
       =(D_i^{-1}X_i)A.
\]
As $2$ is invertible modulo nine, so is $D_i$.
Working over $\Z/9$, write
\[
 A=\begin{pmatrix}J&e_3\\0&0\end{pmatrix},
 \qquad
 D_i^{-1}X_i=
 \begin{pmatrix}B_i&u_i\\v_i&b_i\end{pmatrix},
 \qquad
 J=\begin{pmatrix}
 1&1&0\\
 0&1&1\\
 0&0&1
 \end{pmatrix},
\]
where $e_3=(0,0,1)^{\mathsf T}$. Comparing the lower
left blocks in the commutation relation gives $v_iJ=0$,
so that $v_i=0$ since $J$ is invertible. Comparing the
upper left blocks now gives $JB_i=B_iJ$.

Since $B_i$ commutes with
$J-I=e_{12}+e_{23}$, a comparison of entries gives
\[
 B_i=\begin{pmatrix}
 a_i&c_i&d_i\\
 0&a_i&c_i\\
 0&0&a_i
 \end{pmatrix}
\]
for some $a_i,c_i,d_i\in\Z/9$. Recalling that
$D_i=\diag(2I_i,I_{4-i})$, we conclude that $X_i$
is upper triangular modulo nine and that $(X_i)_{11}(X_i)_{22}(X_i)_{33} \equiv 2^ia_i^3\pmod 9$. Moreover, comparing the leading $3\times3$ blocks in $Y_iX_i=A^{2q_i}$ modulo nine, since $J^{2q_i}$ is invertible, we see that the leading $3\times 3$ block of $X_i$ is invertible, so that $a_i\in(\Z/9)^\times$.

Fix $i\in\{0,1,2\}$. To simplify notation, we write $X=X_i$, $Y=Y_i$ and $q=q_i$ for the remainder of the argument. Following Boyle and Handelman \cite[proof of Proposition~2.4, p.~131]{BH}, take $L_j=MX+MA^j$ for $0\le j\le2q$. These lattices have full rank since $\det A\ne0$. For each $0\leq j\leq 2q$, choose a matrix $T_j\in M_4(\Z)$ whose rows form a $\Z$-basis of $L_j$, so that $L_j=MT_j$. Since $L_0=M$ and $L_{2q}=MX$, we may take $T_0=I$ and $T_{2q}=X$. For $0<j<2q$, we may additionally choose $T_j$ to be upper triangular by taking the row Hermite normal form of
$\left(\begin{smallmatrix}X\\A^j\end{smallmatrix}\right)$ and discarding its zero rows. Since $MXA=MA_iX\subseteq MX$, we have $L_{j-1}A=MXA+MA^j\subseteq MX+MA^j =L_j\subseteq L_{j-1}$. Thus, every row of $T_j$ is an integral linear combination of the rows of $T_{j-1}$, while every row of $T_{j-1}A$ is an integral linear combination of the rows of $T_j$. Consequently, there are integral matrices $U_j,V_j$ satisfying $U_jT_{j-1}=T_j$ and $V_jT_j=T_{j-1}A$. It follows that $U_jV_j=T_jAT_j^{-1}$ and $V_jU_j=T_{j-1}AT_{j-1}^{-1}$. Traversing these edges in decreasing order of $j$ gives
a path from $A_i$ to $A$ inducing $h_X$, since $U_{2q}\cdots U_1  = (T_{2q}T_{2q-1}^{-1})\cdots(T_1T_0^{-1})  = T_{2q}T_0^{-1}=X$.

We claim that, modulo nine, each $T_j$ is upper triangular with invertible leading $3\times3$ block $B_j$. Indeed, upper triangularity follows from our choice of bases for $j<2q$ and from the computation above for $T_{2q}=X$. Moreover, since $MA^j\subseteq L_j$ and $J^j$ is invertible modulo nine, the projection of $L_j$ onto the first three coordinates, followed by reduction modulo nine, is all of $(\Z/9)^3$. Thus, the rows of $B_j$ span $(\Z/9)^3$,
so that $B_j$ is invertible modulo nine.

Taking the first three columns in the identities $U_jT_{j-1}=T_j$ and $V_jT_j=T_{j-1}A$, we obtain 
\[
 U_j\equiv\begin{pmatrix}B_jB_{j-1}^{-1}&*\\0&u_j\end{pmatrix},
 \qquad
 V_j\equiv\begin{pmatrix}B_{j-1}JB_j^{-1}&*\\0&v_j\end{pmatrix}
 \pmod9.
\]
In particular, both $U_j$ and $V_j$ are upper triangular modulo nine. Since the leading $3\times3$ block of their product is $B_jJB_j^{-1}$, its diagonal entries are all equal to one. Moreover,
\[
       3=\tr(U_jV_j)=\tr(A)\equiv 3+u_jv_j\pmod9,
\]
so that $u_jv_j\equiv0\pmod9$. Thus, the products of the corresponding diagonal entries of $U_j$ and $V_j$ are $1,1,1$ and $0$ modulo $9$.

To apply Lemma~\ref{lem:sg-triangular}, we first show that in computing $\operatorname{sgc}_3(U_j,V_j)$ we may replace each entry of $U_j$ and $V_j$ by its least nonnegative residue modulo nine. Since the substitution in equation~\eqref{eq:nonnegative-edge} preserves residues modulo nine, it suffices to establish this for nonnegative matrices. Recall that $\operatorname{sgc}_3$ is the sum, modulo three, of the offsets of the orbits of least period three under the bipartite code. Recall that the bipartite code in  equation~\eqref{eq:code} takes the periodic repetition of the word $x$ to that of the word $y$, where
\[
 \begin{aligned}
 x =\big((e_0,f_0),(e_1,f_1),(e_2,f_2)\big), \ \ \text{and} \ \ 
 y =\big((f_0,e_1),(f_1,e_2),(f_2,e_0)\big).
 \end{aligned}
\]
To compute the contribution of such a word to $\operatorname{sgc}_3$, we need to determine whether $x$ has least period three and is the least of its cyclic rotations, and, if so, how many steps separate $y$ from the least of its cyclic rotations. Both questions can be answered by comparing two-edge paths lexicographically. In particular, whenever we compare two parallel edges, we need only know which of their labels is smaller or whether the two labels coincide.

Thus, for each ordered pair of vertices in the bipartite graph, we may replace the distinct labels $a_1<\cdots<a_b$ of the edges appearing in $x$ by $1,\ldots,b$, respectively. Since $y$ is obtained by regrouping the very same edges, this relabelling preserves all lexicographic comparisons between cyclic rotations of $x$ and likewise
of $y$. Hence it preserves the contribution of $x$ to $\operatorname{sgc}_3$.

Conversely, given a word obtained by this relabelling, we recover all the original words giving rise to it by choosing, for each ordered pair of vertices, an increasing sequence of $b$ labels among the $n$ available parallel edges. There are precisely $\binom nb$ such choices, independently for each ordered pair of vertices. Moreover,
$b\leq3$, since $x$ traverses only three edges from each of the two factors. By Vandermonde's identity,
\[
 \binom{n+9}{b}
 =\sum_{a=0}^b\binom{9}{a}\binom{n}{b-a}
 \equiv\binom nb\pmod3,
\]
Consequently, the number of original words giving rise to any given relabelled word, counted modulo $3$, depends only on the residues of the entries of $U_j$ and $V_j$ modulo $9$. The same therefore holds for $\operatorname{sgc}_3(U_j,V_j)$.

Replacing the entries of $U_j$ and $V_j$ by their least
nonnegative residues modulo nine, we obtain upper
triangular matrices $\widetilde U_j$ and $\widetilde V_j$.
Thus, by repeated application of
Lemma~\ref{lem:sg-triangular}, we have
\[
 \operatorname{sgc}_3(U_j,V_j)
 =\sum_{r=1}^4\operatorname{sgc}_3
 \big((\widetilde U_j)_{rr},(\widetilde V_j)_{rr}\big).
\]
It therefore remains to compute the sign-gyration number
of a pair of nonnegative integers $u,v$, viewed as
one-by-one matrices. We claim that $\operatorname{sgc}_3(u,v) =v\cdot \frac{u^3-u}{3}\pmod3$. Indeed, the elementary equivalence $(u,v)$ gives an automorphism of the full shift on $uv$ symbols. By Lemma~\ref{lem:labels}, we may identify the alphabets on both sides with $\{1,\ldots,u\}\times\{1,\ldots,v\}$ so that the bipartite code in equation~\eqref{eq:code} is given by $\varphi\colon (x_k,y_k)_{k\in\Z} \longmapsto (x_{k+1},y_k)_{k\in\Z}$. Thus, $\varphi$ shifts the first coordinate and leaves the second coordinate unchanged.

Recall that $\operatorname{sgc}_3(u,v)$ is the sum of
the offsets of $\varphi$ on the orbits of least period
three. Since $\varphi$ is an automorphism, we are free
to choose the origins of these orbits, provided we make
the same choices in the domain and codomain.

Suppose first that the second coordinate of a point
$(x,y)$ of least period three is nonconstant. Then $y$
itself has least period three, so there is a unique
point in the orbit of $(x,y)$ for which
$(y_0,y_1,y_2)$ is the least of its cyclic rotations.
Choosing this point as the origin of each such orbit,
we see that $\varphi$ carries origins to origins, since
it leaves the second coordinate unchanged. Hence all
these orbits have offset zero. On the other hand, if $y$ is constant, then $\varphi(x,y)=(\sigma x,y) =\sigma(x,y)$, so each such orbit has offset one. There are $v$ choices
for the constant second coordinate, and for each of them
there are $u^3-u$ nonconstant words of length three in
the first coordinate. Since each orbit of least period
three contains precisely three such words, we obtain
\[
       \operatorname{sgc}_3(u,v)
       =v \cdot \frac{u^3-u}{3}
       =\frac{uv(u^2-1)}{3}\pmod3.
\]

Consequently, if $uv\equiv0\pmod9$, the contribution
is zero. If $uv\equiv1\pmod9$, then $u$ is a unit
modulo nine, so that $u^2\equiv1\pmod3$, and we obtain $\operatorname{sgc}_3(u,v) =\frac{u^2-1}{3}\pmod3$. Thus, we get a homomorphism $\eta\colon(\Z/9)^\times\longrightarrow\Z/3$ given by $u\longmapsto\frac{u^2-1}{3}\pmod3$. 

Since multiplication by $t^q$ is induced by a power of
the shift, we have $\Omega(h)=\Omega(h_X)$. Moreover,
recalling that $F(A)=\Z/3$ and that $\Omega(h_X)=s_3(h_X)$,
equation~\eqref{eq:edge-sum} gives
\[
 \begin{aligned}
 \Omega(h)
 =\sum_{j=1}^{2q}\operatorname{sgc}_3(U_j,V_j)
 =\sum_{j=1}^{2q}
       \eta\left(\prod_{r=1}^3(U_j)_{rr}\right)
 =\eta\left(\prod_{r=1}^3\prod_{j=1}^{2q}(U_j)_{rr}\right)
 =\eta\left(\prod_{r=1}^3 X_{rr}\right)
 =\eta(2^ia^3).
 \end{aligned}
\]
Here we used that $\eta$ is a homomorphism and that,
since the matrices $U_j$ are upper triangular modulo
nine and $U_{2q}\cdots U_1=X$, we have $X_{rr}\equiv\prod_{j=1}^{2q}(U_j)_{rr} \pmod9$. Finally, since $\eta(2)=1$ and $\eta$ takes values
in $\Z/3$, we obtain, as claimed, that $\Omega(h)=\eta(2^ia^3) =i\eta(2)+3\eta(a) =i\pmod3$. Taking $i=0$ gives $H(A)=0$. Thus $F(A)/ H(A)=\Z/3$ and $\Theta_A([A_i])=i$. Necessity in Theorem~\ref{thm:mixing} already separates these three classes. By
Corollary~\ref{cor:class-bijection}, they exhaust the strong
shift equivalence classes of primitive matrices shift
equivalent to $A$. 

Finally, consider the matrix
\[
 C=\begin{pmatrix}
 1&9&0&0\\
 0&1&1&0\\
 0&0&1&2\\
 1&0&0&0
 \end{pmatrix}
\]
and write $e_{ij}$ for the matrix units.
Put $F=C-e_{11}$.
Then $C=(I+e_{14})F$ and $F(I+e_{14})=F+e_{44}$.
Listing the vertices of the latter in the order $2,3,4,1$ gives $A_2$, so $C\SSE A_2$.
Transposing gives $C^{\T}\SSE A_2^{\T}$. 
Interchanging vertices one and three in $A_2^{\T}$ gives $E^{-1}A_1E$ with $E=\diag(1,1,1,9)$. Thus, $A_2^{\T}$ is elementary shift equivalent to $A_1$ by via the nonnegative integral factors $E$ and $E^{-1}A_1$. It follows that $C^{\T} \SSE A_1$ while $C \SSE A_2$, so that $C$ is not strong shift equivalent to its transpose.
\end{proof}

\runningtitle{References}

\end{document}